\pdfoutput=1
\documentclass[11pt]{amsart}
\usepackage{amsmath,amssymb,amsthm,booktabs}
\usepackage{tikz}
\usepackage[margin=1.2in]{geometry}
\usepackage[colorlinks=true,linkcolor=blue,citecolor=blue,urlcolor=blue]{hyperref}
\hypersetup{pdfauthor={Bernd Johannes Wuebben},pdftitle={Fan symmetries and exceptional collections on toric Fano varieties}}
\hypersetup{bookmarksopen=true,bookmarksopenlevel=1}
\newtheorem{theorem}{Theorem}[section]
\newtheorem{proposition}[theorem]{Proposition}
\newtheorem{lemma}[theorem]{Lemma}
\newtheorem{corollary}[theorem]{Corollary}
\theoremstyle{definition}

\newcommand{\C}{\mathbb C}
\newcommand{\Z}{\mathbb Z}
\DeclareMathOperator{\Jac}{Jac}

\title[Fan symmetries and exceptional collections]{Fan symmetries and exceptional collections \\on toric Fano varieties}
\author{Bernd Johannes Wuebben}
\date{November 17, 2026\\This version: December 20, 2026}
\begin{document}

\pdfbookmark[0]{Main argument (Sections \ref{sec:intro}--\ref{sec:squareclasses})}{mainargument}
\begin{abstract}
Every smooth projective complex toric Fano variety $X$ admits a
full exceptional collection in $D^b\mathrm{Coh}(X)$ permuted by
the automorphism group of its fan, with each object linearizable under
its stabilizer. For a finite subgroup $\Gamma$ of the torus
normalizer, a full exceptional collection permuted by $\Gamma$ with stabilizer
linearizations exists precisely when every subgroup of $\Gamma$
linearizes all its invariant line bundles. We deduce the criterion
from the diagonal resolution of Hanlon, Hicks and Lazarev by
taking a determinant of cohomology. On the mirror we separate
coincident critical values in either order, keeping the vanishing
disks fixed. Thus distinct objects over a common value are
orthogonal in every degree.

We also construct a semisimple point of convergent big quantum
cohomology fixed by the fan group. For each admissible lifted phase
a full exceptional collection permuted by this group realizes the
integral Gamma basis of Galkin and Iritani. With compatible signs,
the classes match individual primitive idempotents even when Euler
eigenvalues coincide. The proof compares sheaf classes and periods
on cycles of ample line bundles and uses mutation to vary the phase.
\end{abstract}

\maketitle
\raggedbottom
\section{Introduction}\label{sec:intro}

On $\mathbb P^1\times\mathbb P^1$ consider the full exceptional collection
\[
 \mathcal O,\qquad
 \mathcal O(1,0),\qquad\mathcal O(0,1),
 \qquad \mathcal O(1,1).
\]
The involution exchanging the factors interchanges the middle
terms. Either order is possible. In the two directions the morphism
groups are the cohomology of $\mathcal O(-1,1)$ and $\mathcal O(1,-1)$.
Both vanish in every degree since $H^*(\mathbb P^1,\mathcal O(-1))=0$.

Castravet and Tevelev ask whether a smooth projective toric variety
$X$ admits a full equivariant exceptional collection for every
finite group $\Gamma$ of automorphisms normalizing its dense torus
\cite[Introduction and Definition~2.3]{CT}. The group should permute
the objects up to isomorphism, with its orbits forming the blocks of
a semiorthogonal decomposition of $D^b\mathrm{Coh}(X)$. Each object
should also admit a linearization under its stabilizer.

Keep the four bundles and enlarge the group. Let the involutions
$z\mapsto-z$ and $z\mapsto1/z$ act on both factors simultaneously.
They commute, but their lifts to $\mathcal O(1)$ on the line
anticommute. Now the middle terms have a stabilizer under which
neither can be linearized. All line bundles invariant under the
whole group still admit linearizations. We shall see in
Section~\ref{sec:square} why no change of collection can remedy this.

Write $T_X$ for the dense torus of $X=X_\Sigma$ and $W_\Sigma$ for
the automorphism group of its fan. The normalizer of $T_X$ in
$\mathrm{Aut}(X)$ is $T_X\rtimes W_\Sigma$. The subgroup $W_\Sigma$
fixes the identity of $T_X$, which allows us to lift the fan action.

An object $E$ is exceptional if $\mathrm{RHom}(E,E)=\C$ in degree
zero. An exceptional collection $(E_i)$ satisfies
$\mathrm{RHom}(E_j,E_i)=0$ for $j>i$ and is full if it generates the
derived category. We use inverse pullback for left actions.

\begin{theorem}\label{thm:fan}
Let $X$ be a smooth projective complex toric Fano variety.
There is a full exceptional collection in $D^b\mathrm{Coh}(X)$
permuted by $W_\Sigma$. Each object admits a linearization under its
stabilizer in $W_\Sigma$.

More generally, let $\Gamma\subset T_X\rtimes W_\Sigma$ be finite.
The same collection is permuted by $\Gamma$. A full $\Gamma$-equivariant
exceptional collection exists if and only if, for every $H\leq\Gamma$,
every $H$-invariant line bundle on $X$ admits an $H$-linearization.
When this holds, the given collection can be made $\Gamma$-equivariant.
\end{theorem}

\subsection*{From a line bundle to a complex}
The fibre at the identity lets us normalize the action on an
invariant line bundle. For a complex the fibre can vanish. What
one-dimensional vector space can replace it?

Suppose $H$ fixes the isomorphism class of an exceptional complex
$E$. We use a determinant of cohomology. Its construction requires
only a lift of $[E]$ to $H$-equivariant $K$-theory. Pair this lift
with $E$ and take the alternating determinant of the Ext groups.
The resulting line carries the same scalar obstruction as $E$,
raised to the power $\chi(E,E)=1$. Dividing the chosen maps on $E$ by
the scalars on this line gives the linearization.

The lift of the class comes from the finite set of line bundles
in the Thomsen collection. Erman, Hanlon, Liu and Zheng prove that they give an
invariant full strong exceptional collection in the Cox category
\cite[Theorem~A]{EHLZ}. On $X$ itself they need not be exceptional
as a collection. We use them on $X\times X$, in the resolution of
the diagonal of Hanlon, Hicks and Lazarev \cite{HHL}.

The resolution expresses $[E]$ as an integral combination
of orbit sums of these bundles. A linearization on a stabilizer lifts the
corresponding sum by induction. In particular the criterion in Theorem~\ref{thm:fan}
has a finite form involving just these stabilizers
(Proposition~\ref{prop:finite}). This argument works without the
Fano assumption. The Fano hypothesis enters in constructing the
permuted collection.

\subsection*{How the permutation arises}
A first guess for the indexing set is the set of torus-fixed points.
Already inversion on $\mathbb P^1$ exchanges those points and acts
trivially on $K_0$. The mirror $x+x^{-1}$ gives the desired action
instead. Inversion fixes both critical points $1$ and $-1$.

On the square the mirror is
\[
                    x+x^{-1}+y+y^{-1}.
\]
Its critical points $(1,1)$ and $(-1,-1)$ have values $4$ and $-4$.
The other two, $(1,-1)$ and $(-1,1)$, have the same value $0$ and
are exchanged by the involution interchanging $x$ and $y$. This gives
the permutation of the four bundles with which we began. Which
of the two fixed bundles belongs to $(1,1)$? We return to this
question in Section~\ref{sec:squareclasses}.

The coincidence at zero is forced. A symmetry of a function fixes
every critical point whose value occurs only once. Thus a construction
which first makes all critical values distinct can lose the action
we seek. We make the critical points Morse while preserving the
symmetry. For each value we choose a single path in the plane. Its
vanishing disks, one per critical point over that value, are disjoint
in the total space.

\begin{figure}[htbp]
\centering
\begin{tikzpicture}[x=1cm,y=1cm,line cap=round,line join=round,
                    every node/.style={font=\small}]
\foreach \offset in {0,4.45,8.9}{
 \begin{scope}[xshift=\offset cm]
 \draw[black!55] (0,0) circle (1.43);
 \filldraw[fill=white] (1.43,0) circle (1.85pt);
 \node[right,inner sep=3pt] at (1.43,0) {$R$};
 \end{scope}
}
\draw[thick] (-.60,.03) -- (-.34,.095)
 .. controls (.10,.21) and (.48,.23) .. (24:1) -- (24:1.43);
\fill (-.60,.03) circle (1.65pt);
\node[below] at (-.28,-.08) {$u_s=u_t$};
\node at (0,-1.81) {common path};
\foreach \offset/\lo/\hi in {4.45/s/t,8.9/t/s}{
 \begin{scope}[xshift=\offset cm]
 \draw[thick] (-.60,.25) -- (-.34,.315)
  .. controls (.10,.42) and (.48,.37) .. (36:1) -- (36:1.43);
 \draw[thick] (-.60,-.19) -- (-.34,-.125)
  .. controls (.10,.00) and (.48,.11) .. (12:1) -- (12:1.43);
 \fill (-.60,.25) circle (1.65pt);
 \fill (-.60,-.19) circle (1.65pt);
 \node[above] at (-.60,.25) {$\hi$};
 \node[below] at (-.60,-.19) {$\lo$};
 \node at (0,-1.81) {$HW^*(D_\hi,D_\lo)=0$};
 \end{scope}
}
\end{tikzpicture}
\caption{Three projections of the same pair of disks. The open circle
marks the page. In each separated picture the disk with the higher
end has no morphisms to the one below it.}
\label{fig:commonpaths}
\end{figure}
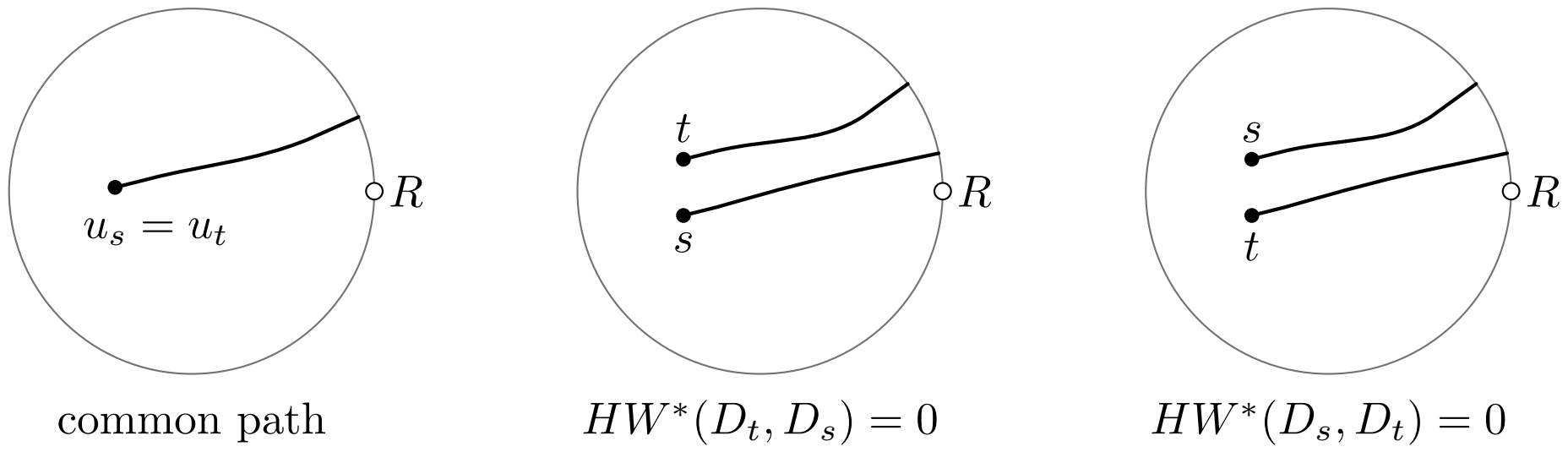

Call the two disks over zero $D_s$ and $D_t$. We change the projection
near them, keeping both disks and the stopped symplectic manifold fixed
(Figure~\ref{fig:commonpaths}). In the order $(D_s,D_t)$ the backward
morphisms from $D_t$ to $D_s$ vanish. In the order $(D_t,D_s)$ the
same calculation gives vanishing from $D_s$ to $D_t$. We can combine
these conclusions precisely because the two calculations concern the
same objects in the same category.

For generation we arrange that each disk is the cocore of a
Weinstein handle. There is a second source of generators, the
linking disks at the fibre where wrapping stops. A product
neighbourhood running out to this fibre allows us to find these
disks before the handles are attached (Figure~\ref{fig:handles}).

We follow the fan action through the geometric comparison of
Fang, Hu, Sun and Zhou \cite{FHSZ}. In the cotangent model the
coherent--constructible correspondence identifies the action on
the disks with toric pullback.

\subsection*{Which classes do the objects represent?}
A full exceptional collection gives an integral basis of $K_0(X)$. The toric Gamma theorem of Galkin and
Iritani \cite[Theorem~6.4]{GI} gives another integral basis from
asymptotic solutions of the quantum connection. At a semisimple
point the normalized asymptotic columns are labelled by the primitive
idempotents. When two
idempotents have the same Euler value, the corresponding solutions
have the same exponential factor. We ask for the individual classes
even in this case.

Theorem~\ref{thm:maincombined} gives a fixed semisimple parameter
at which a permuted collection realizes this basis for every admissible
lifted phase. The collection may depend on the phase. We
use the same disks twice. One equivalence tells us how the group
acts. A second, obtained by comparison with the cycles of ample
line bundles, tells us which class each disk represents. The two
images of a disk need not be isomorphic.

How can we recover the action on the second collection? The
theorem of Bondal and Orlov on autoequivalences reduces the
problem to detecting a permutation in $K$-theory modulo two.
Here the first collection enters again. Changing signs has no
effect modulo two, whereas distinct members of a permutation
basis remain distinct (Proposition~\ref{prop:ordinarymarking}).

\subsection*{Organization of the paper}
The main argument occupies Sections~\ref{sec:intro}--\ref{sec:squareclasses}.
For the question of Castravet and Tevelev one can stop after
Section~\ref{sec:coherenttransport}. Section~\ref{sec:reduction}
reduces Theorem~\ref{thm:fan} to constructing a permuted collection.
Sections~\ref{sec:compactmirror}--\ref{sec:coherenttransport}
construct it without using quantum cohomology.
Appendices~\ref{app:boundary}--\ref{app:handles} supply the geometric
arguments deferred in Sections~\ref{sec:compactmirror}
and~\ref{sec:disks}. The classes already give a permutation basis of the
geometric $K$-group of every form over an arbitrary field,
answering Merkurjev and Panin \cite[after Corollary~7.8]{MP}
in the Fano case (Corollary~\ref{cor:forms}).

Sections~\ref{sec:exist}--\ref{sec:raycalibration} prove
Theorem~\ref{thm:maincombined}. On a first reading one can pass
directly from its statement to Section~\ref{sec:squareclasses}.
There we determine which bundle corresponds to $(1,1)$ and
distinguish the two classes over zero by pairing each with
$\mathcal O(1,0)$.

\subsection*{Further results}
Sections~\ref{sec:example}--\ref{sec:hodgeatoms} may be read
selectively. Neither main theorem depends on them.
Sections~\ref{sec:example}--\ref{sec:surfaces} examine how far the
calculation on the square extends to other mirrors, products and
del Pezzo surfaces.

Section~\ref{sec:fieldmodels} takes up the arithmetic question
left open by Corollary~\ref{cor:forms}. Over which fields can
the objects themselves be defined? Corollary~\ref{cor:fanfield}
gives rational models on the split variety and a decomposition by
Galois orbits on its forms in characteristic zero.

Section~\ref{sec:hodgeatoms} follows the Euler values over a
nonarchimedean base. Where the number of distinct values is maximal,
the full quantum algebra is finite \'etale
(Theorem~\ref{thm:atomcover}).

\subsection*{Acknowledgements}
The author used LLMs during the development of this work for literature exploration, editorial and coding assistance and as an adversarial reader.

\section{From line bundles to exceptional objects}\label{sec:stabilizer}

Let $X$ be smooth, projective and toric over $\C$. We impose the Fano hypothesis only in Section~\ref{sec:reduction}. Let $\Gamma$ be a finite subgroup of the normalizer of its dense
torus. We write $hE=(h^{-1})^*E$.
For $H\leq\Gamma$, an $H$-linearization of $E$ consists of isomorphisms
$\theta_h:hE\to E$ such that $\theta_h\,h(\theta_j)=\theta_{hj}$.
Over $\C$ this gives precisely a lift to $D^b(\mathrm{Coh}^H X)$
by \cite[Theorem~7.3]{Ela}. Invariance of the isomorphism class gives the
maps $\theta_h$ individually. We must arrange the equations between them.

\subsection{The scalar obstruction and the Euler pairing}
Suppose first that $E$ is a line bundle and $H$ fixes a point $x$ of $X$.
Normalize each $\theta_h$ to be the identity on the fibre at $x$.
Then both sides of the required equation agree there. They differ by a
scalar, so they agree everywhere. In particular this works at the identity
of the torus for any group of fan automorphisms.

For a complex the fibre at $x$ could even vanish. To replace the fibre,
we use the following observation. Write $K_0^H(X)$ for the Grothendieck
group of $H$-equivariant coherent sheaves and $\chi$ for the Euler pairing.

\begin{lemma}\label{lem:det}
Let a finite group $H$ act on a smooth projective complex variety and let $E$ be an
exceptional object fixed up to isomorphism by $H$. Suppose $v$ is the
image of a class in $K_0^H(X)$ and $\chi(v,E)=1$. Then $E$ admits an
$H$-linearization.
\end{lemma}
\begin{proof}
The following calculation uses the two arguments of the Euler
pairing differently. The first supplies a linear action.
The second carries precisely the obstruction we want to remove.

Choose the isomorphisms $\theta_h$ arbitrarily. By exceptionality
\[
             \theta_h\, h(\theta_j)=c(h,j)\theta_{hj},
             \qquad c(h,j)\in\C^* .
\]
For an $H$-equivariant sheaf $F$ the induced operators on
$\mathrm{Ext}^i(F,E)$ have this same multiplier. In fact, on a morphism
$u:F\to E[i]$ the operator first applies $h$, then uses the inverse
linearization of $F$ at the source and $\theta_h[i]$ at the target.
On the line
\[
       \lambda(F,E)=\bigotimes_i
           \big(\det\mathrm{Ext}^i(F,E)\big)^{(-1)^i}
\]
the multiplier is therefore $c(h,j)^{\chi(F,E)}$. Negative exponents
denote duals. Write the chosen lift of $v$ as $[F_+]-[F_-]$. On
$\lambda(F_+,E)\otimes\lambda(F_-,E)^\vee$ the multiplier is
$c(h,j)$ itself. If $b_h$ is the scalar by which the operator acts
on this line, then $b_hb_j=c(h,j)b_{hj}$. The maps $b_h^{-1}\theta_h$
give the required linearization.
\end{proof}

The natural choice is $v=[E]$, since $\chi(E,E)=1$. Using this choice
requires a lift of the \emph{class} of $E$ only. We next obtain one from
the diagonal.

\subsection{The diagonal}
Let $N$ be the lattice of one-parameter subgroups of the torus, $M=N^\vee$,
and $\Sigma$ the fan of $X$. For a ray $\rho$ let $v_\rho$ be its primitive
generator and $D_\rho$ its divisor. The \emph{Thomsen collection} $\Theta_X$
is the finite set of isomorphism classes of the line bundles
\[
        L_m=\mathcal O_X\left(\sum_{\rho\in\Sigma(1)}
              \lfloor-\langle m,v_\rho\rangle\rfloor D_\rho\right),
          \qquad m\in M_{\mathbb R}/M .
\]
Changing the lift of $m$ adds a principal divisor. On a bounded
fundamental domain only finitely many coefficients occur. Fan
automorphisms relabel the divisors and translations preserve them,
so $\Gamma$ permutes $\Theta_X$.

\begin{proposition}\label{prop:finite}
For a smooth projective complex toric variety $X$ and a finite
subgroup $\Gamma$ of the torus normalizer, the following
conditions are equivalent.
\begin{enumerate}
\item Each $L\in\Theta_X$ admits a linearization under its stabilizer
$\Gamma_L$.
\item For every $H\leq\Gamma$ the forgetful map
$K_0^H(X)\to K_0(X)^H$ is surjective.
\item For every $H\leq\Gamma$, every $H$-invariant line bundle on $X$
admits an $H$-linearization.
\end{enumerate}
Under these conditions every exceptional object on $X$ admits a
linearization under its stabilizer in $\Gamma$.
\end{proposition}

\begin{proof}
Suppose (1) holds. The resolution of the diagonal of Hanlon, Hicks and
Lazarev \cite[Corollary~B and Remark~1.3]{HHL} gives
\begin{equation}\label{eq:diag}
 [\mathcal O_\Delta]=\sum_{i}\sum_{\sigma\in S_i}(-1)^i
           [A_\sigma\boxtimes B_\sigma]\quad\text{in }K_0(X\times X),
 \qquad A_\sigma,B_\sigma\in\Theta_X .
\end{equation}
The pairs in each degree, counted with multiplicity, are permuted by
the diagonal action. Indeed, for the diagonal lattice inclusion
$N\to N\oplus N$, the cells indexing the summands are the strata of
dimension $i$ on the kernel of addition on the two copies of
$M_{\mathbb R}/M$. At $(m,-m)$ the labels are $L_m,L_{-m}$. The
hyperplanes $\langle m,v_\rho\rangle\in\Z$ and these labels are permuted
together by every fan automorphism
\cite[\S\S3.4--3.5]{HHL}, \cite[Proposition~5.8]{EHLZ}.
The translation part fixes the two line-bundle classes.

Fix $H\leq\Gamma$ and $v\in K_0(X)^H$. Apply the identity functor with
kernel $\mathcal O_\Delta$ to $v$. Tensoring \eqref{eq:diag} with the
pullback of $v$ from the first factor and pushing to the second gives
\[
          v=\sum_{i,\sigma}(-1)^i\chi(X,v\otimes A_\sigma)[B_\sigma].
\]
We have only used an equality in ordinary $K$-theory. In
particular, there was no need to linearize the differentials of
the resolution. The coefficient of a given $[B]$ in this expression, before imposing
any relations among the line bundles, is constant on its $H$-orbit.
Thus $v$ is an integral sum of orbit sums. For each orbit of line bundles restrict a
linearization of $B$ to $H_B=H\cap\Gamma_B$ and induce to $H$. The
underlying bundle is $\bigoplus_{h\in H/H_B}hB$, which lifts exactly
one copy of the orbit sum. This proves (2).

To deduce (3) from (2), lift $[L]$ and take the determinant of the
equivariant virtual class. Its underlying line bundle is $L$.
Equivariant determinants can be computed on finite locally free
resolutions, obtained here using an ample bundle tensored over its
$H$-translates and equivariant evaluation maps. Condition (3) applied
to $H=\Gamma_L$ gives (1). Finally apply Lemma~\ref{lem:det} with
$H=\Gamma_E$ and $v=[E]$.
\end{proof}

For example, on the square the class of the diagonal is the product
of the two classes $[\mathcal O]-[\mathcal O(-1)\boxtimes\mathcal O(-1)]$
from the two projective lines. Apply it to $v=[\mathcal O(1,1)]$.
Writing $L_{ab}=[\mathcal O(a,b)]$, we get
\[
         v=4L_{00}-2(L_{-1,0}+L_{0,-1})+L_{-1,-1}.
\]
Under exchange of the factors the middle parenthesis lifts as a
single induced bundle. The coefficient $-2$ comes from the Euler characteristic on the other
factor. There is no division by the size of the orbit.

\begin{corollary}\label{prop:stabilizers}
For the action of a finite group through fan automorphisms, every
invariant exceptional object admits a linearization. Its linearizations
up to isomorphism form a torsor under the character group.
\end{corollary}
\begin{proof}
Normalization at the torus identity gives condition (3) for every
subgroup of the image. Pull back the resulting linearization to the
given group. Two choices differ by scalars whose multiplication law
is exactly the character identity. Scalar automorphisms of the object
do not identify distinct choices.
\end{proof}

\subsection{What a full collection implies}
\begin{lemma}\label{lem:orbit}
Suppose a finite group $\Gamma$ permutes the isomorphism classes of a
full exceptional collection on a smooth projective complex variety.
The collection can be ordered by orbits, with mutually orthogonal
objects in each orbit. If the objects admit linearizations under their
stabilizers, $K_0^H(X)\to K_0(X)^H$ is surjective for every $H\leq\Gamma$.
\end{lemma}
\begin{proof}
Let $i(E)$ denote the position of an object. A nonzero morphism of
any degree between distinct $E,F$ forces $i(gE)<i(gF)$ for every
$g\in\Gamma$. Averaging over $g$ gives a strict inequality between
the two orbit averages. Ordering by those averages proves the first
assertion, including orthogonality \cite[Lemma~2.2]{CT},
\cite[Lemma~2.12]{BDM}. For the second, the classes are an integral
basis by fullness and triangularity of the Euler pairing. Every
$H$-invariant class is therefore an integral combination of $H$-orbit
sums. Each sum lifts by restriction to the smaller stabilizer and
induction, as in the proof of Proposition~\ref{prop:finite}.
\end{proof}

Thus on a smooth projective toric variety the existence of
\emph{any} full equivariant collection forces condition~(3) of
Proposition~\ref{prop:finite}. Conversely, if (3) holds, we can
linearize the objects of \emph{every} permuted full exceptional
collection under their stabilizers.

For a single orbit $O=\Gamma/H$, induction from a linearized
representative gives an equivariant direct sum with endomorphism
algebra $\C^O$ concentrated in degree zero. Derived Hom from the sum
identifies the block with perfect complexes on the finite $\Gamma$-set
$O$. An equivariant complex on $O$ is determined by its fibre at the
identity coset with its $H$-action. Thus the equivariant block is
$D^b(\mathrm{Rep}_{\C}H)$ \cite[Lemma~2.4]{CT},
\cite[Corollary~3.42]{ESS}. On restriction to $J\leq\Gamma$ the orbit
splits according to $J\backslash\Gamma/H$, with stabilizers
$J\cap gHg^{-1}$.

\subsection{Why the stabilizers matter}\label{sec:square}
On $\mathbb P^1$ let $K$ be the Klein four group generated by
$z\mapsto-z$ and $z\mapsto1/z$. On the space of sections of
$\mathcal O(1)$ the lifts, up to scalars, are
\[
             A=\begin{pmatrix}-1&0\\0&1\end{pmatrix},
       \qquad B=\begin{pmatrix}0&1\\1&0\end{pmatrix}.
\]
They anticommute. No rescaling can make them commute. In particular
$\mathcal O(1)$ is invariant and has no linearization.
Lemma~\ref{lem:orbit} and the determinant in Proposition~\ref{prop:finite}
exclude every full $K$-equivariant exceptional collection. Equivalently,
the commutator on $\mathcal O(k)$ is $(-1)^k$. Every exceptional object
on $\mathbb P^1$ is a shift of a line bundle, and their degrees must
generate $\Z$ in a full collection.

Now let $K$ act diagonally on $\mathbb P^1\times\mathbb P^1$ and add the
factor exchange $\iota$. The resulting group $\Gamma=K\times\langle\iota\rangle$
fixes precisely the line-bundle classes $\mathcal O(k,k)$. All of them
are linearizable. Indeed $A\otimes A$ and $B\otimes B$ commute, square
to the identity and commute with the interchange of the two tensor
factors. These lifts give the linearization on $\mathcal O(1,1)$.

The stabilizer of $\mathcal O(1,0)$ is $K$. A linearization under $K$
would restrict on the diagonal to one on $\mathcal O(1)$, which we have
just excluded. Thus even when \emph{every} line bundle fixed by the
whole group is linearizable, a full equivariant collection can fail to
exist. The two middle objects of the collection in the introduction
detect the obstruction.

\subsection{Reduction to the fan group}\label{sec:reduction}
We can now isolate the geometric assertion needed for
Theorem~\ref{thm:fan}.

\begin{quote}
\itshape
For a smooth projective complex toric Fano variety $X$, the fan
group $W_\Sigma$ permutes the isomorphism classes of a full
exceptional collection in $D^b\mathrm{Coh}(X)$.
\end{quote}

\begin{proof}[Proof of Theorem~\ref{thm:fan} assuming this assertion]
Choose such a collection. Lemma~\ref{lem:orbit} orders it by
$W_\Sigma$-orbits, and Corollary~\ref{prop:stabilizers} gives the
linearizations under the stabilizers. Here we use that every
subgroup of $W_\Sigma$ fixes the identity of the torus.

Why does the normalizer permute the same collection? In fact
every element of $\mathrm{Aut}^0(X)$ fixes every exceptional
object $E$ up to isomorphism. The connected group preserves the
admissible subcategory generated by $E$
\cite[Corollary~3.15]{KaO}. Its only exceptional objects are the
shifts of $E$. Pullback preserves the finite nonempty set of
degrees in which $E$ has nonzero cohomology sheaves, so the shift
is zero.

In particular translations act trivially on the isomorphism
classes. A finite subgroup $\Gamma\subset T_X\rtimes W_\Sigma$
therefore permutes them through its projection to $W_\Sigma$.
We may order the collection anew by $\Gamma$-orbits. The
stabilizers in $\Gamma$, however, may act on the objects with a
scalar obstruction, as on the square. If every subgroup of
$\Gamma$ linearizes its invariant line bundles,
Proposition~\ref{prop:finite} removes all these obstructions.
Conversely a full $\Gamma$-equivariant collection, even a different
one, gives condition~(2) of that proposition by
Lemma~\ref{lem:orbit}, hence condition~(3).
\end{proof}

For a point the structure sheaf suffices. In positive dimension
we have only to construct the permuted collection. The geometry need only tell us which object is the translate of
a given one.

\section{A mirror with the prescribed symmetry}\label{sec:compactmirror}

Let $G$ be a finite group of fan automorphisms
of the smooth projective toric Fano variety $X$. Throughout
Sections~\ref{sec:compactmirror}--\ref{sec:coherenttransport} we
assume $n=\dim X\ge1$. On the mirror torus
$T=\mathrm{Hom}(N,\C^*)$ consider
\[
        W(x)=t\sum_i x^{v_i},\qquad t>0,
        \qquad (gx)^k=x^{g^{-1}k}\quad(k\in N).
\]
Here the $v_i$ are the primitive ray generators. The function $W$
is invariant but can have degenerate critical points, even when $X$ is smooth
\cite[Proposition~B]{OT} (see Section~\ref{sec:example}). We perturb it near its critical
points. A critical point $s$ of the perturbation will give a disk
$D_s$, and the disk will give a perfect complex $C_s$ on $X$.
The property we need of the construction is
\[
        D_{gs}=gD_s,\qquad C_{gs}\simeq (f_{g^{-1}})^*C_s ,
\]
where $f_g$ is the automorphism of $X$ induced by $g$.

There are two places where the behaviour at infinity matters.
To compute morphisms between the disks, we fix a regular fibre far out
on the positive real axis. To read the group action on coherent
sheaves, we must carry \emph{that fibre} to a prescribed subset of a
cotangent bundle. A perturbation that is small near the critical points
can change the fibre at infinity.

Consider $W=t(z+z^{-1})$ on $\C^*$, with $t>0$, and add $\epsilon(z^2+z^{-2})$. Writing $s=z+z^{-1}$ gives the perturbed function $ts+\epsilon(s^2-2)$. Its logarithmic derivative is $(z-z^{-1})(t+2\epsilon s)$. For sufficiently small nonzero $\epsilon$ the critical points at $1$ and $-1$ persist. Two further critical points, reciprocal to each other, leave every compact subset as $\epsilon\to0$. A generic far fibre has four points, whereas a far fibre of $W$ has two. We shall keep the holomorphic perturbation near the chosen critical points and the original function on the end. At the expense of holomorphicity in a compact transition region, this gives a symplectic fibration with precisely the prescribed critical points.

\subsection{An invariant Morse perturbation}
The Fano fan consists of the cones over the faces of
$\Delta=\mathrm{conv}(v_i)$. In particular the vertices of each proper
face are linearly independent. This implies that the critical set of
$W$ is finite. Indeed the estimate of Lemma~\ref{lem:rayest} below
places it in a compact set, and a compact affine variety is finite.
We shall perturb $W$ in a finite-dimensional space of Laurent polynomials
and then cut off the perturbation. To make a point Morse while preserving the symmetry, we must
control the first two derivatives at \emph{all} its translates.
The invariant Morse argument of
Gui, Qin, Shen and Xiong \cite{GQSX} suggests interpolating jets
along an orbit. We include the choice of monomials because we shall
also use them in the toric mirror map.

\begin{lemma}\label{lem:morse}
There is a finite $G$-stable monomial space $P\subset\C[N]$ such that for every invariant Laurent polynomial $f$, a dense Zariski open subset of $P^G$ consists of $v$ for which every critical point of $f+v$ is Morse.
\end{lemma}
\begin{proof}
Choose lattice coordinates and let $P$ contain the translates of all ordinary polynomials of degree at most $3|G|-1$. For an orbit $\{p_1,\dots,p_r\}$ this space surjects onto the sum of the second jet spaces. Indeed, for each $i$ choose affine functions $\ell_{ij}$ vanishing at $p_j$ and equal to one at $p_i$. The product $L_i=\prod_{j\ne i}\ell_{ij}^3$ vanishes to third order at the other points. At $p_i$ multiply it by the quadratic Taylor polynomial of the prescribed jet divided by $L_i$. The resulting degree is at most $3(r-1)+2$. Summing these polynomials interpolates the orbit. Taking invariants now shows that every stabilizer-invariant jet at a single point is realized by $P^G$.

For a subgroup $H_0\subset G$, the locus with stabilizer exactly $H_0$ is open in the fixed subgroup $T^{H_0}$. Its components have dimension $d=\dim(T_pT)^{H_0}$. This counts all translates of the identity component. Logarithms centred at $p$ identify the tangent representation with the complexification of a real lattice representation. Averaging a positive definite real quadratic form and complexifying gives an invariant nonsingular symmetric form. In invariant jet space, vanishing of the differential imposes $d$ conditions. Under these conditions the determinant of the Hessian is a nonzero polynomial in the remaining coefficients, imposing one further condition for degeneracy. The incidence of bad jets over the stratum therefore has dimension at most $\dim P^G-1$. The closures of its parameter images, for the finitely many stabilizers, form a proper closed subset. Away from it the critical scheme is reduced and zero-dimensional, hence finite.
\end{proof}

Choose a finite $G$-stable set $\mathcal A$ containing the rays and the exponents
in $P$. We may enlarge $\mathcal A$ arbitrarily before making our choice.
Write $y^*$ for the central coefficients, equal to one on the rays and
zero elsewhere. For $k$ in a cone let $h(k)$ be the sum of its
coordinates in the primitive generators of the smallest cone containing
it. Smoothness makes these coordinates integral. Set
\[
               F_t(x;y)=\sum_{k\in\mathcal A} y_k t^{h(k)}x^k .
\]
Then $F_t(x;y^*)=W(x)$. For fixed $t>0$ the weights $t^{h(k)}$ amount
to an invertible change of coefficients commuting with $G$. Hence
there are $G$-fixed parameters arbitrarily near $y^*$ for which all
critical points are Morse. We retain only those in small disjoint
neighbourhoods of the critical points of $W$. We call their set $S$
and their values $u_s=F_t(s;y)$. For this part of the proof it suffices
that $S$ is finite and that $u_{gs}=u_s$.

\subsection{An invariant convex potential}
The comparison with the cotangent bundle requires control of the
gradient along whole facets. The same choice will control the ends of
the polytope cycles in Section~\ref{sec:markedpaths}.
For $u\in M_{\mathbb R}$ put $a_i(u)=\langle u,v_i\rangle$.
The largest monomials of $W$ at logarithmic radius $u$ are
those attaining $h_\Delta(u)=\max_i a_i(u)$. Write
$Q^\circ=\{h_\Delta\le1\}$ for the polar polytope.
Write $\operatorname{Star}(v_i)$ for the union of all maximal cones
containing $v_i$.

\begin{lemma}\label{lem:adapted}
There is a smooth $G$-invariant function $\Phi$ on $M_{\mathbb R}$ with
uniform positive lower and finite upper Hessian bounds, equal outside
a ball to a positive function $\phi_\infty$ homogeneous of degree two.
On each facet $\{a_i=1\}$ of $Q^\circ$ one has
$d\phi_\infty\in\operatorname{int}\operatorname{Star}(v_i)$.
In particular, at large radius the smallest cone containing $d\Phi(u)$
contains every maximizing ray.
\end{lemma}
\begin{proof}
Choose a $G$-invariant Euclidean norm. Begin with the two-homogeneous function
\[
 \phi(u)=B(u)^{2/p},\qquad
 B(u)=\sum_i\max(a_i(u),0)^p+\varepsilon\|u\|^p .
\]
Take $p$ large and even, then $\varepsilon>0$ small. On the facet $a_i=1$ of $Q^\circ$, the vector $\sum_j\max(a_j,0)^{p-1}v_j$ lies in the interior of the union of the maximal cones containing $v_i$. Indeed in any contrary sequence with $p\to\infty$ take a convergent subsequence of points and weights. Only the maximizing rays at the limit can have positive limiting weights, and the weight at $v_i$ is one. Those rays span a simplicial fan cone. The limit vector therefore lies in the relative interior of a cone containing $v_i$, disjoint from every maximal cone omitting $v_i$. Compactness now allows the $\varepsilon$ term and a small smooth angular perturbation. The resulting gradient has the required property by homogeneity.

This choice is adapted in the sense used for the small mirror. At an interior test point of a face contained in $k$ facets, $B<k+1/2$ for the choices just made, whereas $B\ge k+1$ on its boundary. Weighted Cauchy--Schwarz in the second derivative gives
\[
 D^2\phi(u)[v,v]\ \ge\ 2 B(u)^{2/p-1}\varepsilon\|u\|^{p-2}\|v\|^2
 \qquad (u\ne0).
\]
Thus strict convexity gives an interior minimum on every positive-dimensional proper face. Smoothing on the sphere in $C^2$ preserves the Hessian bound and the strict face inequalities. Use invariant smoothing kernels, or average the smooth approximations over the finite group. One may smooth at the origin by convolution inside a ball and interpolate on a fixed annulus, where the convolution is arbitrarily close in $C^2$. The resulting $\Phi$ has a proper invertible gradient and agrees with the chosen homogeneous end at infinity.
Write $\phi_\infty$ for this smooth homogeneous end.
\end{proof}

\subsection{The ray potential at infinity}
Write the points of $T$ as $x=\exp(u+i\theta)$ with $u\in N^\vee_{\mathbb R}$ and $\theta\in N^\vee_{\mathbb R}/2\pi N^\vee$. Fix a $G$-invariant Euclidean norm. Use $\Phi$ from Lemma~\ref{lem:adapted} and abbreviate $\phi=\phi_\infty$. For the metric estimates write
\[
     \lambda=-d\Phi\circ J=\langle d\Phi,d\theta\rangle,\qquad
     \omega=d\lambda,\qquad g_\Phi(\cdot,\cdot)=\omega(\cdot,J\cdot).
\]
This metric is uniformly equivalent to the complete flat logarithmic metric. On any regular holomorphic fibre its Liouville field is the gradient of the restricted $\Phi$.

For the primitive rays $v_i$ put $W_c=\sum_i c_i x^{v_i}$, allowing $c$ to range over a compact subset of $(\C^*)^{\#\Sigma(1)}$. The following two estimates use the same property of the Fano polytope. Exponential growth of the full gradient controls parallel transport. Growth of the gradient of $\Phi$ along a fibre controls the boundary at which that fibre will be cut.

\begin{lemma}\label{lem:rayest}
Put $r=\|u\|$ and $A=\max_i |c_i x^{v_i}|$. For $r$ sufficiently large,
\[
       \|dW_c\|_{g_\Phi}\ge c_0 A,\qquad A\ge c_1 e^{\delta r}
\]
for some $c_0,c_1,\delta>0$. For each fixed $R_0$, on the regular part of every fibre over $|w|\le R_0$, there are constants $a>0$, $r_0$ such that
\[
                      \|\nabla_{W_c^{-1}(w)}\Phi\|_{g_\Phi}\ge a r
                      \qquad (r>r_0).
\]
The constants are uniform over the indicated coefficient set.
\end{lemma}
\begin{proof}
Since the origin is interior to $\Delta=\mathrm{conv}(v_i)$, its support function is positive on the unit sphere, uniformly bounded below by some $\delta>0$. This proves the estimate for $A$. Along any sequence with $r\to\infty$, pass to limits
\[
    u/r\longrightarrow e,\qquad c_ix^{v_i}/A\longrightarrow b_i,
       \qquad B=\sum_i b_i v_i .
\]
At least one $|b_i|=1$. A ray strictly below the supporting face at $e$ has $b_i=0$, by the exponential gap and the coefficient bounds. The vertices of this proper face are linearly independent. Hence $B\ne0$. Since $B$ is the limit of the normalized logarithmic differentials, compactness proves the first estimate.

If the second conclusion fails, take such a sequence with fibre gradient $o(r)$. The component of $d\Phi$ normal to the fibre has the form $\operatorname{Re}(\zeta\,dW_c)$ and the error has norm $o(r)$. Write $B_r=\sum_i c_ix^{v_i}v_i/A$. The real-logarithmic and angular components of this equation, divided by $r$, give
\[
             d\phi_{u/r}=\eta B_r+o(1),\qquad \eta=\zeta A/r
\]
as a complex covector, with imaginary part tending to zero. Since $B_r\to B\ne0$, the coefficients $\eta$ stay bounded. But $W_c/A\to0$ over a bounded disk, so $\sum_i b_i=0$ and $\langle B,e\rangle=h_\Delta(e)\sum_i b_i=0$. The limiting equation evaluated on $e$ contradicts $d\phi_e(e)=2\phi(e)>0$.
\end{proof}

\subsection{Keeping the far fibre fixed}
Choose nested invariant precompact neighbourhoods of the critical set of $W$ and a smooth invariant cutoff $\chi$ which is one on the smaller neighbourhood and vanishes off the larger. For $y$ in a sufficiently small ball centred at $y^*$ define
\[
                    \pi_y=W+\chi\bigl(F_t(\cdot;y)-W\bigr).
\]
Shrink the parameter neighbourhood so that its closure is compact. At a symmetric Morse parameter the critical points of $\pi_y$ are exactly the points of $S$, with their holomorphic germs and values $u_s$. Indeed on the compact transition region $\partial W$ has a positive lower bound, and for $y$ small there $\|\bar\partial\pi_y\|<\|\partial\pi_y\|$. The Poisson bracket of the real and imaginary parts is, up to a fixed nonzero factor, the difference of the squares of these norms. Its sign agrees with that of a holomorphic submersion. Thus the fibre tangent space is symplectic, with its symplectic orthogonal mapped to the positively oriented base. On the inner neighbourhood $\pi_y=F_t(\cdot;y)$ by construction. Farther out the map equals $W$.

Transport over a compact path avoiding critical values is defined on the whole fibre. On the end a unit horizontal lift has norm $O(A^{-1})$ by Lemma~\ref{lem:rayest}. On the remaining compact set above the path the derivative on the horizontal planes stays invertible. A bounded lift cannot escape in finite time in the complete metric. Cartan's formula for the derivative of the transported primitive gives an exact differential on the fibre, since contraction of the symplectic form with a horizontal vector vanishes on vertical vectors. These transports commute with $G$ at a $G$-fixed parameter.

We shall place a compact portion of a large positive fibre in the contact boundary of the total space. By a Liouville pair we mean here a compact Liouville domain together with a Liouville hypersurface in its contact boundary. Its hypersurface records where wrapping stops in the completion \cite[Example~3.11]{GPS}. The inclusion of this hypersurface, as well as its abstract fibre, will matter.

\begin{proposition}\label{prop:compactpair}
For $R$ sufficiently large, a compact Liouville domain $F_0$ in $F=W^{-1}(R)$ embeds as a common boundary hypersurface in a family of compact Liouville pairs for the maps $\pi_y$. Its completion is $F$. For some $\kappa>0$ the pairs admit a deformation, relative to the restricted primitive on $F_0$, from a truncation of
\[
           (T,\lambda+\kappa\pi_y^*\alpha_0),\qquad
          \alpha_c=\tfrac12\big((\xi-\operatorname{Re}c)d\eta
                              -(\eta-\operatorname{Im}c)d\xi\big),
          \quad w=\xi+i\eta ,
\]
to a compact fibration with a product horizontal boundary. At the initial end the completion of the truncation is the whole displayed manifold, and the pairs for $\pi_y$ and $W$ are exactly symplectomorphic by an identification fixed near $F_0$. The constructions can be made invariant at a fixed parameter. At a Morse parameter with pairwise distinct critical values, the final fibration, before rounding its corners and after subtracting a form from the base, is a compact exact Lefschetz fibration.
\end{proposition}

There are two boundaries in this proposition. The vertical face
lies over $|w|=R$ and contains the page $F_0$. The horizontal face
cuts off the ends of the fibres. Only at the latter do we require
a product. To make one, transport the exterior of $F$ along the
segments from $R$. This is possible even over a critical value,
since we work far from the critical points.

In the resulting coordinates the primitive, up to an exact form,
is $\lambda_F+b\,d\vartheta$, where $\vartheta=\arg(w-R)$.
Positivity of horizontal area says that $b$ increases along each
radius. We interpolate to $|w-R|^2/2$ near the horizontal face.
The interpolation leaves $F_0$ untouched. Adding a large multiple
of base area then makes the Liouville vector field point out
along the vertical face. The order of these choices matters since
$R$ must be fixed before the coefficient of base area is chosen.
Appendix~\ref{app:boundary} proves the uniform estimates and the
identification of the completions.

For the square, take $W=t(x+x^{-1}+y+y^{-1})$ with no perturbation.
There are four Morse points and three critical values. We mark a regular
fibre over $R>4t$ far along the positive real axis. The next
construction will change the picture near the two disks over zero
while leaving a neighbourhood of that page fixed.

\section{The disks over a common critical value}\label{sec:disks}

Fix the compact fibration of Proposition~\ref{prop:compactpair} for
a $G$-invariant Morse perturbation. Let $\pi$ be the projection, let
$F_0$ be the marked portion of the fibre at $R$, and write $\lambda_1$
for the primitive with product horizontal boundary. In the completion
we use the partially wrapped Fukaya category stopped at the core of
$F_0$. The core consists of the points that never escape under positive
Liouville flow in $F_0$. The stop is its image at infinity, which the
ends of a Lagrangian must avoid during wrapping. Write $\mathcal C$ for
the perfect envelope, allowing shifts, cones and direct summands,
and $HW^*(D_i,D_j)$ for its morphisms in all degrees.

Transport a vanishing sphere from a Morse chart to the boundary
of the base along an embedded path. Including its point of collapse
gives a Lagrangian disk, the \emph{thimble}. The paths will occur
in the proof in two different ways. To see the group action we
give all points at a common value the same path. To compute morphisms
we need to order the ends of the disks. A path shared by two disks
appears to preclude such an order.

On the square take the path starting at zero. In a nearby smooth
fibre there are two vanishing circles, one near $(1,-1)$ and the
other near $(-1,1)$. Interchanging the factors exchanges the circles.
They can travel together all the way to the outer fibre. To separate
their images in the plane one may therefore move the projection
independently near the two disks. Moving the path in the base by
a single diffeomorphism could never have this effect.

\subsection{Changing the projection}
We take the total symplectic form to be standard in small
equivariant Morse charts. Lemma~\ref{lem:charts} constructs these
charts by a deformation supported away from the marked page. It also
puts the product collar in radial coordinates centred at zero.
These choices are made before drawing any paths.

Choose one embedded path from each distinct critical value to an interval of small positive angles on the base circle, disjoint from $R$. Choose the paths pairwise disjoint, straight near their critical ends and radial near the base circle. For a direction parallel to no difference of distinct values one can take parallel outgoing rays in the prescribed direction up to a large circle, then bend their disjoint tails to the interval in the same boundary order. Use the same path for every point over a common value.

\begin{lemma}\label{lem:samedisks}
There is a $G$-invariant exact change of primitive, supported away from $F_0$, for which the individual thimbles have cylindrical ends in the completion. For every refinement of the order at the common values, there is a compact exact Lefschetz fibration with distinct critical values on the same domain, having these very disks as thimbles in the prescribed order. Its total Liouville primitive, marked boundary fibre and completed disks can be kept fixed through all the refinements.
\end{lemma}

\begin{proof}
The local thimble consists of the points whose parallel transports towards the singular value converge to the specified critical point \cite[Lemma~1.13]{Sei}. At a common value take disjoint Morse neighbourhoods and a sufficiently short initial segment. The vanishing spheres at its regular end are disjoint in a single fibre. Transport along the rest of the path applies the same diffeomorphisms to these spheres. They stay disjoint and in the fibre interior, since the horizontal collar is a product. For different values disjointness follows from the paths. We therefore obtain pairwise disjoint compact disks $D_s$ meeting the vertical face away from the corners. Uniqueness of transport shows that $g D_s=D_{gs}$, as in \cite[\S13.1]{CH}. In complex dimension one the vanishing sphere consists of two points and their traces give the two ends of the same interval.

Write $\Lambda_0$ for the total primitive after the preparation
in Lemma~\ref{lem:charts}. Near the outer circle write
$\Lambda_0=\lambda_1+\kappa\pi^*\alpha_0$, incorporating the collar
correction in $\lambda_1$. The disks are Lagrangian for $d\Lambda_0$.
Indeed, adding base area preserves the horizontal distribution,
and the pullback of base area vanishes on each disk. By contractibility $\Lambda_0|_{D_s}=dh_s$.
On each radial collar we can take $h_s$ independent of $\kappa$
up to an additive constant on each component. Extend these functions from terminal collars to disjoint tubular neighbourhoods of the ends up to the vertical face. Cut them off away from the horizontal face, the critical points and the marked fibre. Averaging the sum over $G$ gives a function $h$ with the same restricted differential on a smaller collar of every end. There $\pi^*\alpha_0|_{TD_s}=0$ by radiality, so
\[
               \Lambda=\Lambda_0-dh,\qquad
               \Lambda|_{TD_s}=0\quad\text{on the terminal collars}.
\]
The Liouville field for $\Lambda$ is tangent to the disks on those collars because they are Lagrangian. On the support of $dh$ its horizontal contribution to the primitive is bounded independently of $\kappa$. By the vertical-face estimate of Appendix~\ref{app:boundary}, for large $\kappa$ the projected Liouville field remains outward during subtraction of $t\,dh$, $0\le t\le1$. The disks thus meet the boundary along Legendrians and extend cylindrically, using the same rounding for all of them.

At this point the primitive, the stop and the disks are fixed.
We change just the map to the plane. In a thin strip along each path $\gamma$ choose a transverse base vector field $V_\gamma$, constant in affine coordinates near its critical endpoint and equal to angular rotation near the outer circle. Choose compatible transverse signs at the ends and interpolate through positive transverse fields. Extend by cutoff to a field tangent to the circle with support away from the marked point. For sufficiently small times its translates of the whole path are disjoint by the tubular neighbourhood theorem. In the total space take disjoint tubes about the closed disks, including their critical points, and smooth cutoffs $\eta_s$ equal to one on neighbourhoods of the disks. For small distinct times $\epsilon_s$ within each group with common path, define
\[
             \pi'(p)=\operatorname{Fl}^{\,\epsilon_s\eta_s(p)}_{V_\gamma}
                                  \bigl(\pi(p)\bigr)
             \qquad (p\text{ in the tube of }D_s).
\]
Use $\pi$ elsewhere. Near each critical point this map is an affine translation of $\pi$. Away from smaller Morse balls it is arbitrarily close in $C^1$ to a symplectic submersion on a compact set, with respect to the fixed $d\Lambda$. Hence there are no new critical points and its regular fibres remain symplectic. The flow preserves the base circle. The horizontal product collar and a neighbourhood of the marked fibre are unchanged. Taking the $\epsilon_s$ in the desired transverse order gives the distinguished paths $\operatorname{Fl}_{V_\gamma}^{\epsilon_s}(\gamma)$.

For the fibrewise primitive subtract the pullback by $\pi'$
of $(1+\kappa b)\alpha_0$ as in Lemma~\ref{lem:charts}. This gives the product primitive on the horizontal collar. Near the critical points the translation preserves base area, so the local Kähler form from Lemma~\ref{lem:charts} is unchanged. On the neighbourhood where $\eta_s=1$, the differentials of $\pi$ and $\pi'$ have the same kernel. Their symplectic connections for $d\Lambda$ therefore have the same horizontal spaces there. The old trajectories on $D_s$ are precisely the new lifts of their translated paths, with the same collapse at the same point. This identifies the actual disks up to and including their ends. Any previously chosen brane gradings and relative Pin structures on them can be carried identically through the construction.
\end{proof}

On the square the exchange of factors interchanges the disks
over zero. Once we have a permuted exceptional collection,
Lemma~\ref{lem:orbit} alone gives orthogonality within this orbit.
Why allow \emph{every} order in Lemma~\ref{lem:samedisks}?
A single value can contain several orbits. For instance, on the
ninth power of the degree-six del Pezzo surface, two orbits of
sizes $2304$ and $19683$ have the same Euler value
(Section~\ref{sec:surfaceorbits}). Theorem~\ref{thm:maincombined}
requires orthogonality even between objects in different orbits.
We can reverse the order of any two disks over a common value
whether or not a symmetry exchanges them.

\subsection{The completed thimbles and the marked fibre}\label{sec:completedthimbles}

With the stop at
angle zero the positive wrapping direction is increasing angle. This
fixes which of the two ordered pairs gives the backward vanishing.

\begin{proposition}\label{prop:diskhoms}
At a fixed Morse parameter one can equip the common-path thimbles with gradings and relative Pin structures so that their isomorphism classes are permuted by $G$. In the category stopped at the core of $F_0$ each disk has endomorphism cohomology $\C$ in degree zero. With the outgoing paths in increasing terminal-angle order, all backward morphism groups vanish. Distinct disks at a common critical value are mutually orthogonal in every degree.
\end{proposition}

\begin{proof}
The logarithmic torus carries the square of its logarithmic volume form. A fan automorphism changes the volume by a determinant $\pm1$, so this square is invariant. Using invariant compatible metrics, transport the squared
determinant line along the deformations and extend it on the
Liouville collars. For relative Pin data take the product real bundle with the fan representation on its fibre, with background its second Stiefel--Whitney class. Each contractible disk has a unique relative Pin class up to isomorphism. Its circle-valued squared phase has a lift, and a stabilizer element changes a lift by a constant integer. Finite order forces that integer to be zero. Taking one lift per orbit and transporting gives the asserted action on the isomorphism classes of the decorated disks in the initial presentation.

Choose one of the separated projections of Lemma~\ref{lem:samedisks}.
If $\theta_i$ denotes the terminal angle of $D_i$, we will show
\[
       HW^*(D_i,D_j)=0\quad(\theta_i>\theta_j),
       \qquad HW^*(D_i,D_i)=\C[0].
\]
The ordinary intersection of two disjoint thimbles is empty in
\emph{both} orders. Only one of these empty intersections computes
wrapped morphisms. To see which, cut the circle of angles at the
marked page. Positive wrapping moves an end up this interval,
towards $2\pi$. An end above its target can move towards the page
without crossing the target.

The precise comparison is \cite[Proposition~8.20]{GPS}. It uses a
product of the fibre with a right half-plane, stopped at the upper
end of the imaginary axis. Lemma~\ref{lem:halfplane} constructs
this product in the completion. The main point is to put the entire
monodromy of the fibration into the interval \emph{below} the first
end. In the rest of the circle we can trivialize backwards from
the marked page. The comparison keeps the prescribed thimbles and
their order.

Each disk has, outside a compact set, a compact exact fibre slice times a ray in the half-plane. Thus it is a thimble-like object of \cite[Definition~8.19]{GPS}. By full faithfulness in \cite[Proposition~8.20]{GPS}, its morphisms in the stopped category can be computed by moving the source in increasing terminal angle above the target and using ordinary Floer cohomology there. For $\theta_i>\theta_j$ the source is already above the target. The two disks lie over disjoint paths, and a sufficiently small positive pushoff at the source end still misses the target. The complex has no generators.

For a self-morphism move the path slightly to its left, rotating it by a small positive angle $\delta$ at its Morse centre and increasing its terminal angle. A normal strip along the path gives such a pushoff meeting the old path only at the centre. Transporting the vanishing sphere through these paths gives a positive thimble-like isotopy with possibly varying compact slice. At the centre the two tangent planes in the standard quadratic chart are $\mathbb R^n$ and $e^{i\delta/2}\mathbb R^n$, after fixing the initial phase. The whole Floer complex therefore has one generator and zero differential. Its endomorphism cohomology is a nonzero unital graded algebra, so its one dimension lies in degree zero.

For $s\ne t$ over the same value, first put $\theta_s>\theta_t$,
then $\theta_t>\theta_s$. Both calculations give morphisms in
$\mathcal C$ of the original graded disks. This proves the two
vanishings.
\end{proof}

\subsection{Generation with the marked fibre retained}\label{sec:diskgeneration}

A thimble in the preceding calculation is swept out by parallel
transport. In the generation theorem for a Weinstein manifold the
corresponding disk is the cocore of a handle. It is swept out by
Liouville flow. The distinction is pointed out after
\cite[Proposition~8.20]{GPS}. We compare the two flows on each
of our disks. We will also need to know what happens to the
generators contributed by the stop.

\begin{theorem}\label{thm:diskgeneration}
In $\mathcal C$ the individual thimbles form a full exceptional
collection in increasing order of terminal angles. The group
permutes their isomorphism classes. The $l$ disks over any one
critical value may be taken in any order and generate a subcategory
equivalent to $\mathrm{Perf}(\C)^l$.
\end{theorem}

\begin{proof}
Choose one ordering by Lemma~\ref{lem:samedisks}. For generation
a single choice suffices. Straighten the separated paths to rays
starting at the points $c_i=e^{i\theta_i}$ and going radially
outwards. Here and below the base coordinate is the one after
straightening. Consider the disk inside the circle of critical
values. We shall build the total space by attaching one handle for
each $c_i$ to a product over a smaller concentric disk. We keep
the product also along the positive real ray, all the way out to
the marked page. All the outgoing paths have positive terminal angle, so a
neighbourhood of the marked ray is free of critical values.

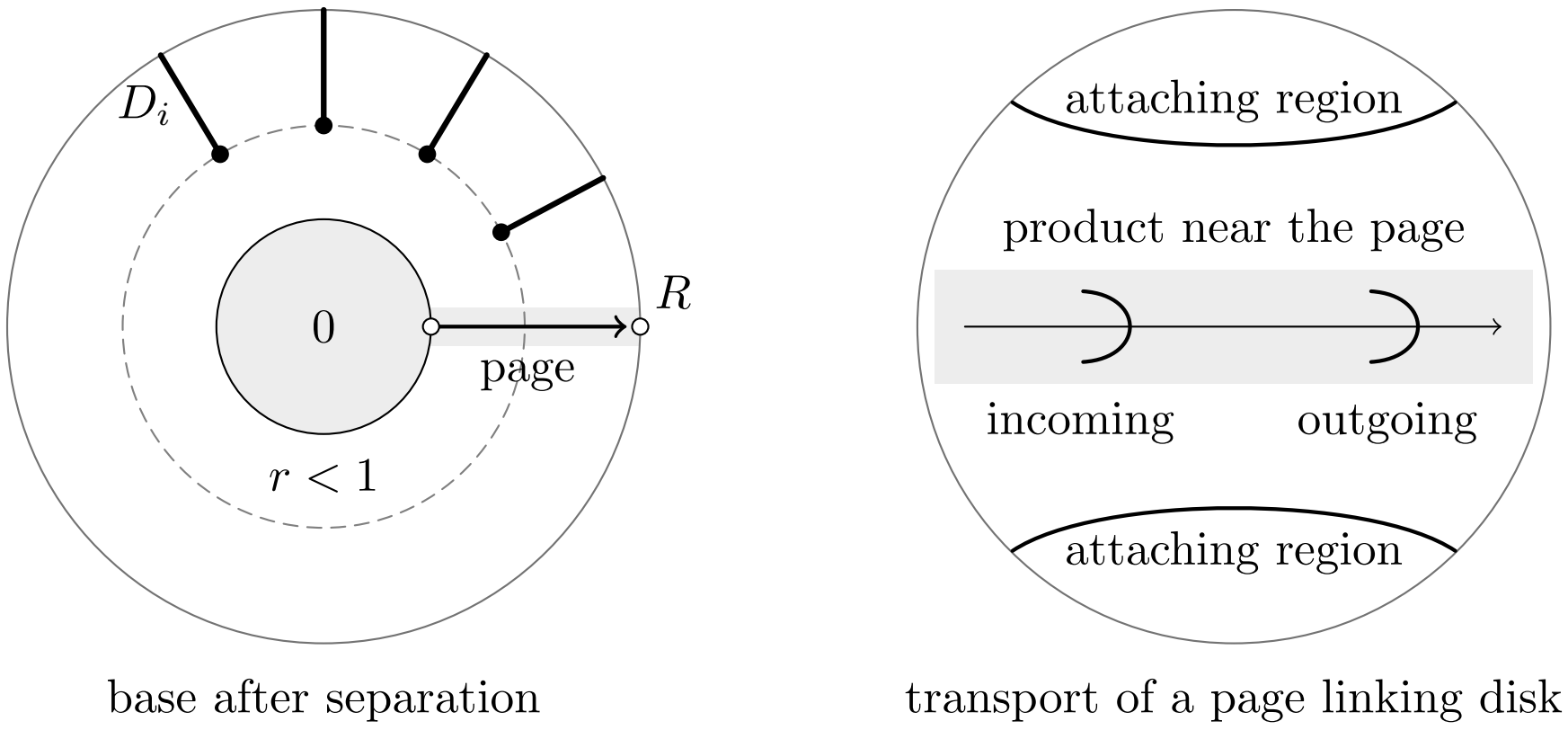
\begin{figure}[htbp]
\centering
\begin{tikzpicture}[x=1cm,y=1cm,line cap=round,line join=round,
                    every node/.style={font=\small}]
\begin{scope}
\fill[black!7] (0,0) circle (.79);
\fill[black!7] (.35,-.14) rectangle (2.32,.14);
\draw[black!55] (0,0) circle (2.33);
\draw[black!50,densely dashed] (0,0) circle (1.48);
\draw (0,0) circle (.79);
\foreach \a in {28,59,90,121}{
  \draw[very thick] (\a:1.48)--(\a:2.33);
  \fill (\a:1.48) circle (1.85pt);
}
\draw[->,thick] (.79,0)--(2.23,0);
\filldraw[fill=white] (.79,0) circle (1.7pt);
\filldraw[fill=white] (2.33,0) circle (1.7pt);
\node at (0,0) {$0$};
\node at (1.50,-.36) {page};
\node[above right] at (2.30,0) {$R$};
\node[left] at (121:1.9) {$D_i$};
\node at (0,-1.10) {$r<1$};
\node at (0,-2.75) {base after separation};
\end{scope}
\begin{scope}[xshift=6.7cm]
 \draw[black!55] (0,0) circle (2.33);
 \fill[black!7] (-2.2,-.42) rectangle (2.2,.42);
 \draw[->] (-1.98,0)--(1.97,0);
 \draw[thick] (-1.63,1.65) .. controls (-1.0,1.23) and (1.0,1.23) .. (1.63,1.65);
 \draw[thick] (-1.63,-1.65) .. controls (-1.0,-1.23) and (1.0,-1.23) .. (1.63,-1.65);
 \node[above] at (0,1.37) {attaching region};
 \node[below] at (0,-1.37) {attaching region};
 \node[above] at (0,.42) {product near the page};
 \node[below] at (-1.13,-.42) {incoming};
 \node[below] at (1.13,-.42) {outgoing};
 \draw[thick] (-1.11,-.26) .. controls (-.65,-.23) and (-.65,.23) .. (-1.11,.26);
 \draw[thick] (1.01,-.26) .. controls (1.47,-.23) and (1.47,.23) .. (1.01,.26);
 \node at (0,-2.75) {transport of a page linking disk};
\end{scope}
\end{tikzpicture}
\caption{On the left the four outgoing disks of the square project to
the heavy segments starting at radius one. The shaded region is a
product. On the right, schematically, a small linking disk at the
page can be chosen before the handles are attached. Its neighbourhood
is unchanged by attachment.}
\label{fig:handles}
\end{figure}

\smallskip
\noindent\emph{Which disk is the cocore?}
The geometric preparation in Lemma~\ref{lem:handlemodel} gives
a Weinstein primitive
\[
                 \Lambda_K=\vartheta+K\pi^*\alpha_0 ,
                 \qquad \vartheta|_{TD_i}=0 .
\]
Its Liouville field $Z_K$ is the product $(Z_F^W,w/2)$ over the
inner disk and along the marked ray. The superscript denotes the
Weinstein structure chosen on the regular fibre. The exhaustion
is $|\pi|^2$ near the critical points. There is one critical
handle of index $n$ at each of these points and all the remaining
handles lie in the inner product, of index at most $n-1$.

The reason for the vanishing of $\vartheta$ on the disks is simple.
Its restriction to a thimble is exact, so one can subtract a
differential in a tube about that thimble. The tubes are disjoint.
Since $\alpha_0$ vanishes on radial tangents, for $v\in TD_i$ we get
\[
        d\Lambda_K(Z_K,v)=\Lambda_K(v)=0.
\]
The disk is Lagrangian. Hence $Z_K$ is tangent to it everywhere.

At the centre rotate the base and the Morse coordinates so that
$\pi=1+\sum z_j^2$ and the outgoing disk is real. Here $\vartheta$
is the standard primitive. The linearization of $Z_K$ in real and
imaginary directions is respectively
\[
                    (\tfrac12+K)I,\qquad(\tfrac12-K)I .
\]
Thus the real disk is the local unstable manifold. This identifies
the entire thimble. Indeed $|\pi|^2$ increases strictly along
$Z_K$ off the centre on $D_i$, with derivative bounded below by
a positive constant on each compact segment away from the centre.
Backward flow from any point of $D_i$ therefore enters the local
disk. Conversely its forward saturation stays in $D_i$.

The handles are disjoint since their centres have the same critical
level \cite[\S6.3, Lemma~6.6]{GirPar}. The identification just
made respects the handle coordinates. In fact, writing
$q=\sum z_j^2=q_R+iq_I$, the Darboux interpolation removing the
added area uses the primitive $K(q_R\,dq_I-q_I\,dq_R)/2$.
This vanishes on the real plane. Its Moser field is tangent there
and has zero linearization at the origin. The two primitives in
the resulting coordinates restrict to zero on the plane. A primitive
of their exact difference can therefore be chosen zero there, and
cutting it off preserves that restriction. Flow through the regular
levels identifies the completed cocore with $D_i$, with its
transported grading.

\smallskip
\noindent\emph{Where do the other generators go?}
The page is still present after the handles have been attached.
By \cite[Theorem~1.13]{GPS} the target is generated by the cocores
just found \emph{and} by small linking disks at the smooth
Legendrian part of the page core. Indeed the fibre is Weinstein
with mostly Legendrian core, and the cocores avoid this stop at
infinity. The product along the marked ray is what lets us account
for the second set of generators.

Write $P=F\times\C_{\Re\ge0}$ for the sector of the incoming
stopped product \cite[(3.3)]{GPS}, $\mathcal L=\bigcup_i L_i$
for the attaching spheres on its free boundary, and $P'$ for the
result of attachment. As in the proof of \cite[Corollary~1.17]{GPS},
consider the functor
\[
              \mathcal W(P,\mathcal L)\longrightarrow
              \mathcal W(P').
\]
We work in perfect envelopes. Compare two kinds of linking disks.
\begin{enumerate}
\item A linking disk $B_i$ of $L_i$ maps to $D_i$ up to shift.
Both are images of a cotangent fibre of the handle overlap
\cite[\S11.3]{GPS}. When $n=1$ take both points of $L_i=S^0$.
On the handle side the two fibres lie over the same interval
and give the same cocore up to shift.
\item A linking disk of the original page lifts through the
functor. Choose it near the incoming page, where the field
is $(Z_F^W,w/2)$. A trajectory in that neighbourhood moves
outward at constant angle. Hence no attaching sphere meets a
sufficiently small page neighbourhood. The sector and ribbon
descriptions, with the extra stop $\mathcal L$ disjoint from this
neighbourhood, give an object of $\mathcal W(P,\mathcal L)$.
Attachment preserves the neighbourhood and carries that object
to the outgoing linking disk \cite[(9.6)]{GPS}.
\end{enumerate}
The two observations show that the image generates the target.
But the source is generated by the $B_i$ alone, by
\cite[Theorem~1.16]{GPS} applied to the product half-plane with
its compact Legendrian attaching spheres. Consequently the $D_i$
generate the target, including all the linking disks of the page.

Proposition~\ref{prop:diskhoms} gives exceptionality and the
permutation action in the original presentation. Over a common
value the endomorphism algebra of the direct sum has cohomology
$\C^l$ concentrated in degree zero. This gives the stated
subcategory.
\end{proof}

\section{From thimbles to perfect complexes}\label{sec:coherenttransport}

Take a disk $D_s$ and its translate $D_{gs}$. In the mirror they
are easy to recognize. They collapse at $s$ and $gs$ along the
same path. How can we recognize the second as the pullback of
the first on $X$ without identifying either complex?

Write $T_{\rm ang}=M_{\mathbb R}/2\pi M$ for the torus of angles. The
action of $g$ on $T_{\rm ang}$ is $h_g=(g^{-1})^\vee$, with cotangent lift
$H_g(\theta,p)=(h_g\theta,gp)$. We shall carry the disks to
$T^*T_{\rm ang}$ and then pass from the cotangent bundle to sheaves. Write
$\mathcal T$ for the perfect envelope of the wrapped category
there, with the stop described below. The two equivalences
\[
       \mathcal C \xrightarrow{\ B\ } \mathcal T
                 \xrightarrow{\ \mathcal E\ } \mathrm{Perf}(X)
\]
will satisfy
\begin{equation}\label{eq:coherentendpoint}
 B(D_{gs})\simeq (H_g)_*B(D_s),\qquad
 \mathcal E((H_g)_*L)\simeq(f_{g^{-1}})^*\mathcal E(L).
\end{equation}
For the first identity we must follow the marked fibre. Its core
specifies where the ends of the disks are forbidden to wrap, and
an identification of the ambient manifolds alone need not carry
one core to the other. For the second identity we must determine
which map of the angle torus corresponds to toric pullback.
In both identities it suffices to follow isomorphism classes,
by Section~\ref{sec:reduction}.

\subsection{Following the marked fibre to the conic link}
We first describe the stop at the cotangent end. The covector
directions allowed in the stop over an angle $\theta$ are
determined by the subtori through $\theta$. For
$\sigma\in\Sigma$ let $T_\sigma\subset T_{\rm ang}$ be the annihilator
of $N\cap\operatorname{span}_{\mathbb R}\sigma$. Use an invariant
norm on $N_{\mathbb R}$ to identify $S^*T_{\rm ang}$ with
$T_{\rm ang}\times S(N_{\mathbb R})$. The stop is $\Lambda_+^\infty$,
where
\[
 \Lambda_\pm^\infty
    =\bigcup_{0\ne\sigma\in\Sigma}T_\sigma\times
                       \big((\pm\sigma)\cap S(N_{\mathbb R})\big).
\]
Write $\Lambda_\pm$ for the corresponding cones with the zero
section included. The negative sign will enter when we pass to
sheaves. Each $H_g$ preserves both links and the primitive
$\langle p,d\theta\rangle$.

For the square this link is especially simple. Over an angle
$(0,\theta_2)$ with $\theta_2\ne0$, the only allowed directions
in $\Lambda_+^\infty$ are the two normals to the circle
$\theta_1=0$. The analogous pair occurs over the other coordinate
circle. Over $(0,0)$ the four quadrants together give the entire
circle of directions. Elsewhere the link is empty. Interchanging
the factors exchanges the two circles in the base and the normal
directions over them.

To reach this link we move a compact Liouville hypersurface in
the contact boundary, also called a \emph{ribbon}. For an embedding
$j:F\hookrightarrow\partial Y$ we keep track of the intrinsic
primitive $\mu$ on $F$ and a positive function $b$ on the boundary
such that $j^*(b\alpha)=\mu$, where $\alpha$ is the boundary form.
This allows us to change radial section in the completion while
retaining the intrinsic flow that determines the core.

We use three geometric results from the proof blueprint of
Fang, Hu, Sun and Zhou \cite{FHSZ}. Their
comparison builds on the description of hypersurface skeleta by
Gammage--Shende and Zhou \cite{GS,Zhou}. We describe the input
precisely because the abstract isomorphism type of the fibre would
not determine the stop in the boundary.

Start with the ray potential $W$ and the primitive of
Proposition~\ref{prop:compactpair}. Their comparison changes $W/R$
near infinity to a smooth function $f_1$ by cutting off monomials
that are small relative to the dominant terms. The resulting level
$f_1=1$ is called the tailored hypersurface. We need the following
three facts for the potential of Lemma~\ref{lem:adapted}.
\begin{enumerate}
\item The interpolation $f_s$ admits compact Liouville domains
with the truncated levels $f_s=1$ embedded in their boundaries.
The last such domain and an outer sublevel of $\Phi$ have strictly
identified completions \cite[O.5, Q.2, Q.15--Q.27, Q.35, Q.59]{FHSZ}.
\item On the last level the intrinsic core is cut out by
$d\phi_\infty(u)\in\sigma\setminus\{0\}$ and $\theta\in T_\sigma$,
taking the union over nonzero cones
\cite[\S T.16, T.115--T.116]{FHSZ}.
\item As the coefficient of the added base area decreases to zero,
Liouville flow takes this core bijectively to the same conic set on
the outer boundary. The hitting maps extend to embeddings of a
neighbourhood in the hypersurface
\cite[U.31, U.34--U.41, U.46--U.54]{FHSZ}.
\end{enumerate}
We check next that the constructions respect the finite group,
that the neighbourhood in the third assertion suffices to transport
the entire truncated fibre, and that the brane data agree at the
cotangent end.

\begin{lemma}\label{lem:equivariantlink}
In positive dimension the completed pair of Proposition~\ref{prop:compactpair}, at the chosen $G$-fixed Morse parameter, is joined by deformations of compact Liouville pairs and strict identifications of completions to a cotangent disk of $T_{\rm ang}$ whose marked core is $\Lambda_+^\infty$. Each map and family commutes with $G$. The squared logarithmic grading continues to the vertical cotangent grading. One can use the same real background bundle for the relative Pin structures throughout.
\end{lemma}

\begin{proof}
\emph{Why the interpolation preserves the action.}
The straight cutoff homotopy of Proposition~\ref{prop:compactpair}
is fixed near $F_0$, so we begin with $W=t\sum_v z^v$. Here
$v$ runs over the primitive ray generators. Use the invariant
potential $\Phi$ with homogeneous end $\phi_\infty$ of
Lemma~\ref{lem:adapted}. In particular the gradient on an entire facet of the polar polytope lies in the interior of the union of maximal cones containing its ray. These are the fixed-potential hypotheses of \cite[Appendix D, condition D.9, and \S T.16]{FHSZ}. Strong convexity and proper quadratic growth make $d\phi_\infty$ a homeomorphism with smooth inverse off zero. Indeed its value $p$ is attained at the unique minimum of $\phi_\infty(u)-\langle p,u\rangle$, and the Hessian at a nonzero minimum is invertible.

Use the normalized family $f_s$ of \cite[\S M.1, M.6--M.7]{FHSZ}. At $s=0$ it is $e^{-\beta}\sum_v z^v=W/R$, with $R=t e^\beta$. At $s=1$ the level $H=f_1^{-1}(1)$ is the tailored hypersurface. The cutoff of each monomial compares its weight with those of all the other exponents, using the same scalar functions for every pair. The height is one at each vertex and zero at the constant. The remaining cutoff depends on $\sum_v |e^{-\beta}z^v|^2$. Thus relabelling the rays preserves the functions $f_s$ themselves, including their phases.

\smallskip
\noindent\emph{A common truncation.}
We need room to move the boundary of the ambient domain without
moving the edge of the marked fibre. We therefore cut the fibre
at a smaller level $A_-$ of $\Phi$ and the ambient space at a
larger level $A$. Both cuts must work throughout the interpolation.
In the normalization of \cite[Q.2, U.31]{FHSZ} these levels are
\[
        A_-=D_-^2\beta^2/2,\qquad A=D^2\beta^2/2.
\]
Choose $D_-$ above the fibre truncation threshold of
\cite[Q.2]{FHSZ}, then $D\ge\max(D_-+1,D_0)$ with $D_0$ from
\cite[U.31]{FHSZ}. With these radii fixed take $\beta$ large.
We require $R=t e^\beta$ to lie beyond the image of the compact
set containing all critical points in
Proposition~\ref{prop:compactpair}, and $A_-$ to exceed the
$\Phi$-values on that set. The outwardness estimate of
\cite[Q.2]{FHSZ} allows us to take $L'=A_-$ for the reference
fibre. Now choose the exterior horizontal level in
Proposition~\ref{prop:compactpair}, then $\kappa$ large enough
for both constructions. Rescaling the base by $R$ gives the
coefficient $K=\kappa R^2$.

Write $m_\delta$ for a smooth maximum agreeing with the larger
argument outside a $\delta$-neighbourhood of equality.
With $\delta<A-A_-$ sufficiently small the pairs of \cite[Q.15--Q.16, Q.21, Q.23--Q.27 and Q.35]{FHSZ} are
\begin{align*}
 Y_s&=\{m_\delta(\Phi-A,e^{2\beta}(|f_s|^2-1))\le0\},\\
 F_s^-&=\{f_s=1,\ \Phi\le A_-\},\qquad
 \lambda_s=\lambda_\Phi+K f_s^*\alpha_0,\qquad
 \lambda_\Phi=-d\Phi\circ J .
\end{align*}
Since $\delta<A-A_-$, the whole of $F_s^-$ lies on the face
$|f_s|=1$, away from the rounding. The constants in the outward estimates are uniform for $0\le s\le1$.
In particular $df_s$ has real rank two on the marked level, and
$d\Phi$ is nonzero on its fibre tangent space at the frontier.
The implicit function theorem with parameter applies there to
$(\Re f_s,\Im f_s,\Phi)$. On the ambient boundary the outward
derivative of the rounded defining function is positive. These
facts give family charts, including at the frontier.
The restricted primitive is $\lambda_\Phi|_{F_s^-}$.
All defining functions are invariant. Lifts of $\partial_s$ tangent to the ambient boundary, the hypersurfaces and their frontiers exist in family charts. Their defining tangency and time-component conditions are affine, so a partition of unity and averaging give a single invariant lift. Its flow trivializes the compact pairs, including the boundaries.

At $s=0$ the primitive equals $\lambda_\Phi+\kappa W^*\alpha_0$. The two boundary germs along the truncated fibre coincide, since its vertical face is $|W|=R$ in both constructions. The rounding may be taken small enough to include the common compact critical-point bound in the interior of $Y_0$. The exhaustion $\Phi+\kappa |W|^2/4$ increases strictly along the complete ambient field outside that compact set, as in Proposition~\ref{prop:compactpair}. A negative trajectory staying outside $Y_0$ would remain in a compact sublevel on which the rate of increase has a positive minimum. Thus every such trajectory reaches the boundary. The two completions identify strictly with the same torus, with the same marked hypersurface.

\smallskip
\noindent\emph{Moving the fibre to the outer boundary.}
At $s=1$ we know the intrinsic core. To read it as a cotangent
link we must move it to the outer level of $\Phi$ and remove the
added area from the base. Set $D_\beta=\{\Phi\le A\}$ and
\[
 \Lambda_{\Phi}=\bigcup_{0\ne\sigma\in\Sigma}
 \{(u,\theta):d\phi_\infty(u)\in\sigma\setminus\{0\},\
                                              \theta\in T_\sigma\}.
\]
The fixed-potential core calculation of \cite[\S T.16, T.115--T.116]{FHSZ} identifies the core of $F_1^-$ with $H\cap\Lambda_{\Phi}$.

The inclusion of $Y_1$ in $D_\beta$ identifies their completions strictly for the primitive $\lambda_\Phi+Kf_1^*\alpha_0$ by \cite[Q.59]{FHSZ}.

To transfer the embedded ribbon through this identification and then remove the base area, put $\lambda(k)=\lambda_\Phi+kf_1^*\alpha_0$, $0\le k\le K$. By \cite[U.31, U.34--U.41, U.46--U.54]{FHSZ}, the $\lambda(k)$-Liouville trajectories from a common neighbourhood of $H\cap\Lambda_{\Phi}$ in $H$ hit $\partial D_\beta$ transversely. The first-hit maps $\pi_k$ embed that neighbourhood after shrinking and carry the core onto $\Lambda_{\Phi}\cap\partial D_\beta$. The times $\tau_k$ and maps commute with $G$ by uniqueness of flow. The neighbourhood may be intersected with its finitely many translates. A scalar cutoff of the field used to extend its flow may be averaged after requiring it to be one on the union of the retained compact trajectory bands.

The maps $\pi_k$ are defined only near the core. For transport
of the category we need the whole ribbon. We first shrink it
\emph{inside the fibre}, before following the ambient flow.
The negative intrinsic Liouville flow $a_T$ of the fibre takes all of $F_1^-$ into this neighbourhood for a common finite $T$, preserving its core. This follows by compactness from the description of the core as the intersection of the nested negative images. In dimension one the fibre is a finite set and $a_T$ is the identity. On the fixed compact ribbon carrier put $j_k=\pi_k a_T$ and $\mu_T=e^{-T}\lambda_\Phi|_{F_1^-}$. Then
\[
                     j_k^*\lambda(k)=e^{\tau_k\circ a_T}\mu_T .
\]
Indeed a variable flow time contributes a multiple of the Liouville vector field, on which the primitive vanishes. Extend $-\tau_k\circ a_T$ as a smooth function from the moving embedded ribbon to the boundary family, also along its frontier. Average the extension and exponentiate. This gives the positive rescaling function $b_k$ on the whole boundary. At $k=K$ a strict change of section with radial shift $s$ pulls the outgoing boundary form back to $e^{-s}$ times the incoming one. On our ribbon $s=-\tau_K\circ a_T$ by \cite[U.55--U.57, V.1--V.13]{FHSZ}. Thus the transported rescaling function agrees with $b_K$ on the ribbon. Interpolating their logarithms gives a deformation fixing the embedded ribbon and its intrinsic form. We may now decrease $k$ to zero.

The Legendre map $(u,\theta)\mapsto(\theta,d\Phi(u))$ is strict at $k=0$. The boundary lies on the homogeneous end, so radial normalization $p\mapsto p/\|p\|$ carries its intersection with $\Lambda_{\Phi}$ onto the whole link $\Lambda_+^\infty$. The boundary form is divided by $\|p\|$ and the rescaling function is multiplied by this same norm. Invariance of $\Phi$ gives $d\Phi(h_gu)=g\,d\Phi(u)$.
Thus in the Legendre coordinates the action is precisely $H_g$.

\smallskip
\noindent\emph{Gradings and relative Pin structures.} The squared logarithmic volume is invariant since each lattice determinant has square one. The forms $d\lambda_\Phi+kf_s^*d\alpha_0$ give a symplectic rectangle on the required carriers by the Poisson bracket estimate of \cite[Lemma~O.5]{FHSZ}. Take compatible complex structures by polar decomposition using the invariant logarithmic Kähler metric. On $k=0$, and also on $s=0$ by holomorphicity, this gives the logarithmic complex structure. Parallel transport the squared volume in $k$ by the projected connection $\nabla_k\sigma=P_k\partial_k\sigma$, where $P_k$ is orthogonal projection to the varying canonical square. It is constant on the holomorphic edge. This gives a grading along the top of the rectangle returning to the logarithmic one at $(1,0)$. For the earlier compact perturbation the same construction uses the straight contraction to $W$, the bracket bound in Section~\ref{sec:compactmirror}, and continuation along the interval of flattened primitives. Strict inclusions agree on their common interior, and the grading extends along invariant radial collars.

To identify the terminal class, let $H_\Phi$ be the endomorphism corresponding to
$\operatorname{Hess}\Phi$ under the invariant inner product on
$M_{\mathbb R}$. In an orthonormal frame the complex coframes
\[
         ((1-l)I+lH_\Phi)\,du+i\,d\theta,\qquad 0\le l\le1 ,
\]
are compatible with $d\lambda_\Phi$, as diagonalization of the positive $H_\Phi$ shows. Their invariant squared determinants join the log grading and the pullback of the vertical cotangent grading. The product real bundle with fibre $N_{\mathbb R}$ and diagonal $G$-action extends across all changes of carrier. At the cotangent end fibre translation identifies it equivariantly with the vertical tangent bundle, as required for the polarized relative Pin convention.
\end{proof}

\subsection{Transport of a disk and its translates}

The family of Lemma~\ref{lem:equivariantlink} carries the group
action to the cotangent bundle. To obtain the first identity
in \eqref{eq:coherentendpoint} we must also transport objects of
the stopped category. Even after Moser transport has identified
the ambient manifolds, the core can change inside the ribbon.
It is easier to compare neighbourhoods of two nearby ribbons
than to match the points of their cores.

\begin{lemma}\label{lem:geometrictransport}
Suppose a finite group acts fibrewise on a smooth compact interval family of Liouville pairs with boundary forms $\alpha_t$, embedded hypersurfaces $j_t:F_t\hookrightarrow\partial Y_t$, and invariant positive functions $b_t$ satisfying $j_t^*(b_t\alpha_t)=\mu_t$ for the intrinsic Liouville primitives $\mu_t$. Give the family a compatible grading and a background bundle with the specified group identifications. There is an equivalence of the categories stopped at the two endpoint cores whose induced bijection on isomorphism classes of geometric branes commutes with each element of the group. It extends to an equivalence of their perfect envelopes.
\end{lemma}

\begin{proof}
Trivialize the compact carriers by an averaged interval lift, and attach invariant cylindrical ends. On the fixed completion with forms $\lambda_t$ solve
\[
                   \iota_{V_t}d\lambda_t=-\dot\lambda_t .
\]
On the cylindrical end $\lambda_t=e^\ell\alpha_t$. The defining equation is homogeneous, so both components of $V_t$ in boundary and logarithmic radial coordinates are bounded. Its flow exists over the interval and commutes with the group. Evaluation against $\partial_\ell$ gives $\lambda_t(V_t)=0$ on the end, so Cartan's formula makes the primitive difference compactly supported and exact. We now have one contact boundary carrying the moving ribbons and their transported rescaling functions.

\smallskip
\noindent\emph{Replacing a core by a thickening.}
For a fixed time we enlarge the stop from the core to a small
neighbourhood of the entire ribbon. We show that forgetting
this extra stop is an equivalence.

At a ribbon the Reeb vector of $b_t\alpha_t$ is transverse since the restriction of its differential to the hypersurface is symplectic. A short Reeb thickening $A_t$ therefore has coordinates $|z|\le\delta$, $x\in F_t$, with form $dz+\mu_t$. A short extension at the frontier and compactness allow one width on a small interval. This construction is invariant. The contact vector field $z\partial_z+Z_{\mu_t}$ points out at the faces. Its negative flow shrinks the thickening to sets whose intersection is the core of $F_t$ at $z=0$. The contact field extends over a collar by extending and averaging its contact Hamiltonian. The stop-forgetting functor from the thickening to the core is a quasi-equivalence \cite[\S3.2, Lemmas~3.5--3.6, Corollary~3.9]{GPS}. Indeed every finite inward shrink induces an equivalence, and morphisms at the intersection are the filtered direct limit of the wrapped Floer cohomology groups along stop-forgetting. The asymptotic boundary of each geometric brane disjoint from the core is compact and misses a finite shrink, giving essential surjectivity. This argument includes a zero-dimensional $F_t$.

\smallskip
\noindent\emph{Comparing two thickenings.}
For two nearby times write $A,A'$ for the thickenings. Extend an invariant inward contact field for $A$ across its frontier. Strict inwardness persists on the nearby frontier of $A'$ after the same small rounding of the product corners. Fix a small positive flow time $\epsilon$. For $A'$ sufficiently close to $A$, the inward flow $\psi$ satisfies
\[
     \psi^{3\epsilon}(A')\ \subset\ \psi^{2\epsilon}(A)\
            \subset\ \psi^\epsilon(A')\ \subset\ A .
\]
The inclusions follow from the positive collar margins at $A'=A$ and compactness. Forget stops from right to left. The first two arrows composed and the last two composed are inward-shrink equivalences. The two-out-of-six property for equivalences gives equivalences for each arrow. The shrink from $A'$ to $\psi^\epsilon(A')$ completes the comparison. A finite subdivision of the parameter interval suffices by compactness.

\smallskip
\noindent\emph{Following the action.}
Each forgetful functor carries an allowed geometric brane to the very same decorated brane in the target. Hence on geometric isomorphism classes its bijection and the inverse bijection commute with the individual symmetries. The ambient identifications act on geometric branes by transport. The paths of differentials lift to the grading cover from their given initial lifts, equivariantly by uniqueness. The specified identifications of the real background bundle transport the relative Pin structures. Thus these conclusions hold for decorated objects. The construction only uses the action of each geometric symmetry on isomorphism classes in the ordinary category, which can be computed by pushing the Floer data forward and comparing choices. Passing to twisted complexes and summands gives the last assertion.
\end{proof}

\smallskip
\noindent\emph{The first identity in \eqref{eq:coherentendpoint}.}
Start with $D_s$ and $D_{gs}$ \emph{before} separating the
critical values. The path in the base is fixed by $g$. Parallel
transport along it commutes with $g$, so $D_{gs}=gD_s$ with the
decorations of Proposition~\ref{prop:diskhoms}. Undo the invariant
local changes of primitive that made the disks cylindrical and
follow Lemma~\ref{lem:equivariantlink} back to the ray potential
and on to the cotangent bundle.

At a strict identification we carry both disks by the same
graded symplectomorphism. Across a deformation
Lemma~\ref{lem:geometrictransport} preserves the relation between
their isomorphism classes. Composing these equivalences gives
\[
 B:\mathcal C\longrightarrow
 \mathcal T=\mathrm{Perf}\,\mathcal W(T^*T_{\rm ang},\Lambda_+^\infty).
\]
Since $g$ acts at the end by $H_g$, we have
$B(D_{gs})\simeq(H_g)_*B(D_s)$.

\subsection{From a cotangent lift to toric pullback}
For the second identity in \eqref{eq:coherentendpoint}, both
sides can be read on constructible sheaves on $T_{\rm ang}$. We shall
see that both act there by pushforward along $h_g$. Two
conventions matter. The sheaves have microsupport in
$\Lambda_-$, and microlocal sheaf theory reverses arrows.

Cotangent inversion $I:(\theta,p)\mapsto(-\theta,-p)$ preserves the primitive and takes the positive link to the negative link. It commutes with the $H_g$, including on the vertical polarization. The constant phase lift of the vertical plane in an invariant frame determines the graded action. Equivalently two genuine lifts of this finite group differing by deck translations on the connected ambient Grassmann bundle differ by a homomorphism to $\mathbb Z$, hence coincide.

Write $\mathcal S=\mathrm{Sh}_{\Lambda_-}(T_{\rm ang})^c$ for the compact objects of the unbounded category of complex sheaves with the indicated microsupport. The link is closed, subanalytic and isotropic, since the finite conormal pieces lie over the annihilator subtori. Microlocal Morse theory gives an equivalence
\[
 P:\big(\mathrm{Perf}\,\mathcal W(T^*T_{\rm ang},\Lambda_-^\infty)\big)^{\mathrm{op}}
                       \longrightarrow \mathcal S .
\]
For an analytic diffeomorphism of the base the induced action on
sheaves is left adjoint to restriction
\cite[Theorem~1.1 and Proposition~1.3]{GPSmicro}. For $L'$ in the category with the negative link this gives
\[
          P((H_g)_*L')\simeq(h_g)_!P(L').
\]
We use complex coefficients in the strata and localization
construction of this equivalence, as in \cite[Theorem~5.1]{FZ}.

On the algebraic side use the coherent--constructible
correspondence $\kappa:\mathrm{Perf}(X)\to\mathcal S$ in which an
ample line bundle gives the costandard sheaf of its open polytope.
We identify the angle tori by $\theta\mapsto\theta/(2\pi)$,
scaling covectors inversely. Pullback by a fan isomorphism $f$
corresponds to pushforward by the dual torus map $f_N^\vee$
\cite[\S9, (9.14), Remark~9.3 and Proposition~9.4]{Kuw}.
For $f=f_{g^{-1}}$ this dual map is $(g^{-1})^\vee=h_g$, so
\[
        \kappa((f_{g^{-1}})^*E)\simeq(h_g)_!\kappa(E).
\]
Thus $\kappa^{-1}P$ takes the cotangent action to the desired
pullback, but reverses arrows. Derived duality
$D_X=\mathrm{R}\mathcal Hom_X(-,\mathcal O_X)$ reverses them
again and commutes with pullback by an isomorphism. Since it
is involutive on perfect complexes, the composite
\[
 \mathcal E=D_X\circ(\kappa^{-1}P)^{\mathrm{op}}\circ I_*:
       \mathcal T\longrightarrow\mathrm{Perf}(X)
\]
is a covariant equivalence satisfying the second identity
in \eqref{eq:coherentendpoint}.

\subsection{The permuted collection}

\begin{theorem}\label{thm:coherentcollection}
Let $S$ be the retained Morse critical points of
Section~\ref{sec:compactmirror}, with values $u_s$. There is an
exact equivalence $U:\mathcal C\to\mathrm{Perf}(X)$ for which the
objects $C_s=U(D_s)$ form a full exceptional collection and
\[
        (f_{g^{-1}})^*C_s\simeq C_{gs}.
\]
The order is that of increasing terminal angles. The $m$ objects over
any one value can be taken in arbitrary order and generate a copy of
$\mathrm{Perf}(\C)^m$.
\end{theorem}

\begin{proof}
Put $U=\mathcal E B$. Applying the two identities of
\eqref{eq:coherentendpoint} in turn gives
\[
 U(D_{gs})\simeq\mathcal E((H_g)_*B(D_s))
          \simeq(f_{g^{-1}})^*U(D_s).
\]
Since $U$ is an equivalence, Theorem~\ref{thm:diskgeneration} gives
fullness and all the morphism assertions.
\end{proof}

\begin{proof}[Completion of the proof of Theorem~\ref{thm:fan}]
Take $G=W_\Sigma$ in Theorem~\ref{thm:coherentcollection}.
Since $X$ is smooth, $\mathrm{Perf}(X)=D^b\mathrm{Coh}(X)$.
The collection $(C_s)$ therefore proves the geometric assertion
of Section~\ref{sec:reduction}.
\end{proof}

\subsection{The permutation lattice over an arbitrary field}\label{sec:forms}
Let $k^s$ be a separable closure of a field $k$. Merkurjev and Panin ask whether the action of $\mathrm{Gal}(k^s/k)$ on the geometric $K$-group of a smooth projective toric variety admits a permutation basis \cite[question following Corollary~7.8]{MP}. For a smooth projective toric variety, Erman, Hanlon, Liu and Zheng construct an invariant full strong exceptional collection of line bundles in its Cox category. The admissible inclusion of $D^b\mathrm{Coh}(X)$ in that category exhibits $K_0(X)$ as a direct summand of a permutation module \cite[Theorem~A and Corollary~B]{EHLZ}. In the Fano case the classes in Theorem~\ref{thm:fan} give a permutation basis of the summand itself.

\begin{corollary}\label{cor:forms}
For every $k$-form $Y$ of a smooth projective split toric Fano variety, $K_0(Y_{k^s})$ is a permutation Galois lattice. Suppose the open-orbit torsor is trivial and $L/k$ splits this neutral model, with Galois group $H$. Then any permutation basis $S$ of the split lattice gives the finite étale algebra $\prod_{s\in H\backslash S}L^{H_s}$ as its isomorphism class in the category of $K_0$-correspondences of Merkurjev and Panin. Here $s$ ranges over representatives of the orbits.
\end{corollary}
\begin{proof}
For the split fan $\Sigma$ over any field, let $x_\rho$ stand for $[\mathcal O(-D_\rho)]$ for an invariant divisor. Its $K$-ring is the integral Laurent polynomial ring in the $x_\rho$ modulo
\[
 \prod_{\rho\in A}(1-x_\rho)=0,\qquad
 \prod_\rho x_\rho^{\langle m,v_\rho\rangle}=1 ,
\]
where $A$ runs through sets of rays lying in no single cone and $m$ runs through $N^\vee$. This is the multiplicative fan presentation and its augmentation quotient in \cite[Theorem~6.4, \S6.3, Corollary~6.10]{VV}. Completeness gives the required limits for a generic one-parameter subgroup. Base extension preserves every generator, a torus translation fixes each invariant divisor, and the fan group permutes the generators with their ray labels.

Write $T_X$ for the dense torus of the split variety and $W_\Sigma$ for the fan automorphism group. By \cite[Lemma~4.2, Theorem~5.1]{Dun}, every form has a representative in $H^1(k,T_X\rtimes W_\Sigma)$. Here the split variety is smooth and proper, its automorphism group is smooth and its class group is torsion-free. The descent action therefore has the form $t_\gamma w_\gamma\gamma_0$, where $\gamma_0$ acts on coefficients. On the integral fan presentation only $w_\gamma$ acts, and the projection to the constant finite group $W_\Sigma$ is a homomorphism. Take the permutation basis for $W_\Sigma$ over $\C$ from Theorem~\ref{thm:fan}. The same elements of the integral presentation give a basis over $k^s$, permuted by the image of this homomorphism. This argument applies also when the characteristic divides its order. For the neutral model the correspondence assertion is \cite[Proposition~4.5]{MP}, as formulated for any permutation basis in \cite[Proposition~6.1]{Xie}. An equivariant function on a transitive orbit with values in $L$ is determined by a value in the stabilizer field.
\end{proof}

A nontrivial open-orbit torsor introduces another descent problem. Xie explains where the proof of \cite[Proposition~7.9]{MP} uses a representative by a line bundle. A permutation basis consisting of line bundles suffices for the construction of the separable algebra for such a form \cite[Theorem~6.5]{Xie}. The classes in Theorem~\ref{thm:fan} establish the geometric lattice assertion for all forms. For instance a conic without real points becomes a projective line over $\C$, on which conjugation fixes the hyperplane class. Every divisor on the real conic has even degree. Taking determinants then shows that its geometric class $[\mathcal O(1)]$ cannot belong to the image of restriction from the real $K$-group. Thus a fixed basis element may already carry an obstruction to individual descent.

\section{Exceptional collections and the Gamma basis}\label{sec:exist}

Tensor the collection of Theorem~\ref{thm:fan} by an ample
line bundle invariant under the fan group, for instance
$\omega_X^{-1}$ in positive dimension. The permutation is the
same and all the morphism complexes are unchanged. The basis of
$K_0(X)$ has changed. Indeed the induced automorphism sends the
unit to the class of the ample bundle, which has a different
determinant. What distinguishes a particular basis?

On the mirror of the square, the symmetry interchanges the two
critical points at zero. It says nothing about which fixed class
to attach to the point of value $4t$. Quantum cohomology supplies
a label for each point, even for the two at zero. We give the
calculation on the square in Section~\ref{sec:squareclasses}.

Write
$H=H^{\rm even}(X,\C)$ and $\mu=\dim H$. A semisimple quantum product
expresses $H$ as a product of $\mu$ copies of $\C$. Their units are the
primitive idempotents. Multiplication by the Euler field is diagonal
in this basis, with eigenvalues $u_s$ that may repeat. A phase
$\varphi$ is admissible if distinct values have distinct heights
$\operatorname{Im}(e^{-i\varphi}u_s)$. A real lift of the angle fixes
the branch for the asymptotic solutions. We use the integral framing
of Section~\ref{sec:lattice}.

\begin{theorem}\label{thm:maincombined}
Let $X$ be a smooth projective complex toric Fano variety and $G$ a finite group of fan automorphisms. There is a $G$-fixed semisimple parameter $\tau$ in convergent big quantum cohomology on the large-radius branch of $X$. Write $S$ for its primitive idempotents and $u_s$ for the eigenvalue of quantum multiplication by the Euler field on the factor $s$. At each admissible lifted phase $\varphi$ there is a full exceptional collection $(E_s)_{s\in S}$ in $D^b\mathrm{Coh}(X)$ such that
\[
      (f_{g^{-1}})^*E_s\simeq E_{gs},\qquad
      \mathrm{RHom}(E_s,E_{s'})=0\quad(s\ne s',\ u_s=u_{s'}).
\]
The order is that of decreasing $\operatorname{Im}(e^{-i\varphi}u_s)$, with arbitrary order among tied values. With compatible signs of the normalized idempotents, the Gamma-framed sections of the $[E_s]$ are the individual normalized asymptotic columns. In particular $s\mapsto[E_s]$ induces an isomorphism $\Z[S]\simeq K_0(X)$ of integral $G$-modules.
\end{theorem}

The ample twist shows why it does not suffice to know the
permutation of the $C_s=U(D_s)$. To specify their classes we
first have to match two sets of labels. The mirror map identifies
the retained critical points with the primitive idempotents
(Proposition~\ref{prop:cluster}). The integral Gamma theorem then
assigns a basis vector $b_s\in K_0(X)$ to each of them
(Section~\ref{sec:lattice}).

What if the equivalence that computes the classes of the disks
loses the symmetry of $U$? Proposition~\ref{prop:ordinarymarking}
shows that it suffices to obtain the classes $\pm b_s$, even
without keeping track of the action. We can therefore leave the
fixed locus and pass to a mirror with distinct critical values.
Section~\ref{sec:markedpaths} explains how to bring the answer
back across crossings. At the new parameter we compare the
classes given by sheaves and by periods, using ample line bundles
as generators (Section~\ref{sec:raycalibration}).

\subsection{The toric mirror map}
The invariant perturbation of Lemma~\ref{lem:morse} takes place in
a finite space of monomials. To put it in the family of Coates, Corti,
Iritani and Tseng \cite{CCIT}, we rescale the coefficients.
For $k\in N$, express $k=\sum_i\Psi_i(k)v_i$ in the smallest cone containing it, with $\Psi_i(k)\ge0$ and zero coefficients off the cone. The coefficients are integral by smoothness. Set $h(k)=\sum_i\Psi_i(k)$ and $d(k,l)=\Psi(k)+\Psi(l)-\Psi(k+l)$. The latter vector lies in the effective cone and in the curve lattice, of anticanonical degree $h(k)+h(l)-h(k+l)$ \cite[(2.5), Lemma~2.7]{CCIT}. Specialize the Novikov monomials by $Q_t^d=t^{c_1(X)\cdot d}$ with $t>0$ small. To see convergence at large radius, use the ampleness bound $c_1(X)\cdot d\ge c\|d\|$ on the closed effective cone for some $c>0$. The coefficients of a convergent Novikov series in lattice coordinates have exponential bounds by the Cauchy inequalities. For $t$ small, $t^{c_1(X)\cdot d}$ dominates this growth, and the number of lattice points of bounded norm grows at most polynomially.

Choose the set $\mathcal A$ of Section~\ref{sec:compactmirror} large enough to contain zero, a lattice basis and its negatives, and indices whose classical toric monomial classes form a basis of $H$. The latter exist by the classical limit used in \cite[proof of Corollary~7.3]{CCIT}. For the resulting $F_t(x;y)$ the extra monomials
can create additional critical points far out on the torus.
This is why the direction of the following map matters.

\begin{lemma}\label{lem:quot}
For $t>0$ sufficiently small and $y$ near $y^*$, there is a surjective unital homomorphism
\[
 \Jac(F_t(\cdot;y))\longrightarrow (H,\star_{\sigma(Q_t,y),Q_t})
\]
which is equivariant over the action on parameter space. Here $\Jac$ denotes the ordinary Laurent polynomial ring modulo the logarithmic derivatives, and $\sigma$ is the normalized analytic mirror map.
\end{lemma}
\begin{proof}
In the finite toric extension of \cite[Theorems~4.28, 5.13, 7.2]{CCIT}, set the equivariant parameters to zero. Denote the derivatives of the mirror map by $a_k=\partial\sigma/\partial y_k$. The unital algebra comparison sends the monomial $w_k$ indexed by $k$ to $a_k$. Monomial multiplication and the logarithmic derivative relations read
\[
 a_0=1,\qquad a_k\star a_l=Q^{d(k,l)}a_{k+l},\qquad
 \sum_{k\in\mathcal A}\langle m,k\rangle y_ka_k=0\quad(m\in N^\vee).
\]
To use these identities analytically, express every index in $\mathcal A$ as a sum of signed basis vectors. Enlarge the finite extension by the partial sums of these expressions and their $G$-translates. Derivatives with these auxiliary indices are evaluated with their parameters set to zero. Compatibility with finite extensions is proved in \cite[proof of Theorem~5.13]{CCIT}. There are now only finitely many identities to specialize. Mirror-map convergence and convergence of the big product give a common analytic neighbourhood for them. The extended variables do not enlarge the support of $F_t$ after restriction.

We check that the normalization of the mirror map respects the fan action. In the localization formula \cite[Definition~4.15, (4.11)]{CCIT}, relabel all rays, monomial indices and curve degrees by $g$. The balancing equation and the effective exponents are preserved by $\Psi(gk)=g\Psi(k)$. The divisor factors, exponentials in the logarithms of ray parameters and coefficient products are relabelled term by term. On the twisted de Rham module use the action carrying $w_k\omega$ to $w_{gk}\omega$, where $\omega$ is the ordered logarithmic volume form. It is geometric transport multiplied by the inverse determinant character. On the unital algebra the action is the ordinary one on monomials. The normalized negative factor in the Birkhoff factorization of this localization map is unique. Relabelling preserves its normalization at $z=\infty$, and a positive change of source frame leaves it unchanged. The quantum fundamental solution is natural by transport of the stable-map spaces. The coefficient of $z^0$ in $zM(\sigma,z)1=z1+\sigma+O(z^{-1})$ thus gives $\sigma(gQ,gy)=g\sigma(Q,y)$. Here $(gQ)^d=Q^{g^{-1}d}$ on points. In particular $Q_t$ is fixed.

Put $b_k=t^{-h(k)}a_k$. The multiplication identities along the chosen paths become $b_k b_l=b_{k+l}$ and $b_{e_i}b_{-e_i}=1$. Hence $x^{e_i}\mapsto b_{e_i}$ defines a homomorphism from $\C[N]$ carrying $x^k$ to $b_k$ for $k\in\mathcal A$. The chosen basis derivatives specialize at $(Q,y)=(0,y^*)$ to the chosen classical basis. Their determinant remains nonzero after shrinking. Thus the map is surjective. The last displayed relation annihilates each logarithmic derivative of $F_t$, so the map factors through its Jacobian algebra. The relabelling identity for $\sigma$ gives the equivariance on differentiating.
\end{proof}

At fixed $t>0$ multiplication of the $k$th parameter by $t^{h(k)}$ is an invertible change of coordinates respecting $G$. Lemma~\ref{lem:morse} now gives invariant parameters arbitrarily close to $y^*$ where the source in Lemma~\ref{lem:quot} is a product of fields. Every quotient of a finite product of copies of $\C$ has this same form. The target, of rank $\mu$, therefore has $\mu$ primitive idempotents. In the convention $Q=1$ the primary divisor equation places this product at
\[
                   \tau=\sigma(Q_t,y)+(\log t)c_1(X).
\]
Take the real logarithm. This is a fixed parameter in the branch issuing from large radius. The descendant framing in these divisor coordinates is the one in \cite[\S2.3, Proposition~2.4]{Iri}. This proves the existence assertion of Proposition~\ref{thm:main}. In dimension zero the assertion follows directly for a point.

\subsection{The finite cluster and its critical values}
For the perturbation $t(z+z^{-1})+\epsilon(z^2+z^{-2})$
of Section~\ref{sec:compactmirror}, a four-dimensional Jacobian
algebra maps onto a two-dimensional quantum algebra. Knowing the
two dimensions does not tell us which two points survive. In
general the central fibre of the mirror map determines the answer.

\begin{proposition}\label{prop:cluster}
Fix $t>0$ sufficiently small. Over a neighbourhood of $y^*$, the spectrum of the quantum algebra in Lemma~\ref{lem:quot} is the entire critical scheme in a union of small disjoint neighbourhoods of the critical points of $t\sum_i x^{v_i}$. In this identification the class of $F_t$ corresponds to the quantum Euler element.
\end{proposition}
\begin{proof}
The Fano fan consists of cones over faces of $\Delta=\mathrm{conv}(v_i)$. Every proper face has linearly independent vertices. Thus its face polynomial has no logarithmic critical point, since every monomial coefficient in the vector equation $\sum c_i x^{v_i}v_i=0$ is nonzero. The origin is interior to $\Delta$. The Newton number formula for this convenient nondegenerate-at-infinity potential gives a finite central algebra of length $n!\mathrm{Vol}(\Delta)$ \cite[Lemma~2.8 and proof of Theorem~2.14]{RS}. The simplices joining the origin to the facets have normalized volume one. Their number is the number of fixed points of the dense torus on $X$, hence the Euler characteristic $\mu$. It follows that the central quotient of Lemma~\ref{lem:quot} is an isomorphism.

Choose a small precompact neighbourhood of each central critical point, with no zero of the gradient on its boundary. On their union the relative critical scheme is proper after shrinking the parameter ball, since a critical point cannot cross these compact boundaries. The central fibre is finite, so the relative scheme is finite after a further shrinking. Its $n$ critical equations together with the base coordinates centred at $y^*$ form a system of parameters at every central point of the smooth ambient space. They form a regular sequence. Consequently the finite relative algebra is flat over the base and has rank $\mu$. The invertible coordinate images of Lemma~\ref{lem:quot} map the spectrum of the quantum algebra to this scheme. Indeed the central isomorphism and properness keep the finite spectrum inside the chosen neighbourhoods. The induced map between locally free algebras of the same rank is an isomorphism on the central fibre, hence nearby. Choosing the neighbourhoods orbitwise makes this description $G$-equivariant.

For the Euler identification, use the grading on the finite extended mirror before restricting the auxiliary parameters. In the grading with weight zero for the logarithmic volume form and equivariant parameters specialized to zero, the alternative Euler field of \cite[Remark~4.12]{CCIT} is $\sum y_k\partial_{y_k}$. Equivalently, the leading pole of the $z$-direction connection is multiplication by $-F_t$ on the mirror, and by $-[c_1(X)+(1-\mathrm{Gr}_0)\sigma]$ on the quantum side, where $\mathrm{Gr}_0$ acts by $j$ on $H^{2j}$. The normalized mirror isomorphism intertwines those poles by \cite[Theorem~4.28 and Remarks~3.2, 4.14]{CCIT}. On the module it takes a monomial times the volume form to $a_k\star c$ at $z=0$, with $c$ the image of the volume form. This is a cyclic generator of the rank-one regular module under the unital algebra comparison, hence a unit. Cancelling it and setting the auxiliary parameters to zero gives
\[
      \sum_{k\in\mathcal A} y_k a_k=c_1(X)+(1-\mathrm{Gr}_0)\sigma .
\]
This formal identity has convergent coefficients on our finite parameter neighbourhood. The divisor shift in $\tau$ has weight one under $\mathrm{Gr}_0$ and leaves the right-hand side unchanged. Thus a critical value on the selected cluster is the Euler eigenvalue of the corresponding quantum factor.
\end{proof}

Choose $t$ and then $y$ in the common neighbourhood for this
proposition and Proposition~\ref{prop:compactpair}, with $y$ fixed
by $G$ and Morse. The map just proved identifies the set $S$ of
Section~\ref{sec:compactmirror} with the primitive idempotents at
$\tau$, equivariantly and with the same $u_s$. Hence we may use
the \emph{same} $D_s$ and $U$ as in Theorem~\ref{thm:coherentcollection}.

\section{The integral asymptotic basis}\label{sec:lattice}

\begin{proposition}\label{thm:main}
On the calibrated large-radius branch there is a semisimple point fixed by $G$. At every such fixed point with a $G$-compatible descendant framing, its normalized Gamma asymptotic columns, with suitable signs, induce an integral $G$-module isomorphism $\Z[S]\simeq K_0(X)$ for each admissible lifted phase.
\end{proposition}
\begin{proof}
Existence was proved in Section~\ref{sec:exist}. Consider a fixed semisimple parameter $\tau$ as above. Write $e_s$ for its primitive idempotents, and $u_s$ for the eigenvalue of the Euler element on $e_s$. If $\tau_j$ has cohomological degree $2j$, this element is $E=c_1(X)+\sum_j(1-j)\tau_j$. The pairing is Frobenius, so $(e_s,e_t)=0$ for $s\ne t$ and $h_s=(e_s,e_s)\ne0$. An automorphism permutes the idempotents themselves. As $h_s$ is constant on each orbit, choosing a square root once on each orbit gives normalized columns $\Psi_s=e_s/\sqrt{h_s}$ permuted without signs.

Choose a real lift $\varphi$ of an admissible direction, parallel to none of the nonzero differences $u_s-u_t$. Put $U_\tau=\mathrm{diag}(u_s)$. The asymptotic fundamental matrix $Y$ of the quantum connection satisfies $Y(z)e^{U_\tau/z}\to\Psi$ on a sector $|\arg z-\varphi|<\pi/2+\epsilon$ for some $\epsilon>0$. Existence and uniqueness hold at coalesced values by \cite[Proposition~2.5.1]{GGI}. If $P_g$ is the permutation matrix of the action on $S$, then $P_gU_\tau=U_\tau P_g$ and $g\Psi=\Psi P_g$. The matrix $gY P_g^{-1}$ is flat and has the same normalized limit. Uniqueness yields $gY=Y P_g$. This argument fixes the whole leading matrix even when two exponential factors coincide.

To pull this conclusion back to $K$-theory, let $S(\tau,z)$ denote the usual descendant fundamental solution. With $\mu_{\rm gr}$ the grading operator and $\rho=c_1(X)\cup{}$, the integral framing is
\[
 \mathfrak{s}_\tau(v)=(2\pi)^{-\dim(X)/2}S(\tau,z)z^{-\mu_{\rm gr}}z^\rho
 \widehat\Gamma_X(2\pi i)^{\deg/2}\mathrm{ch}(v).
\]
Transport by an automorphism preserves the virtual classes, cotangent lines and evaluation maps, with curve classes relabelled. Hence $g S(\tau,z)=S(g\tau,z)g$ in the descendant calibration. Each of the remaining factors is natural under pullback. Algebraic $K_0(X)$ maps isomorphically to the torsion-free topological $K$-group by \cite[Theorems~2.2, 4.1 and Remark~3.2]{San}. The Chern character is injective on this lattice after passage to complex cohomology, and the Gamma class has constant term one. In particular $\mathfrak{s}_\tau$ is injective.

Continue the columns and the calibrated sections on the universal cover of $\C^*$ to the same lift of $\arg z=0$, as in \cite[\S4.3]{GI}. By the integral toric Gamma theorem \cite[Theorem~6.4]{GI}, the columns of $Y$ are the images of an integral basis $b_s$. The choices of signs above change these basis vectors by the same signs. For each $g$ we obtain
\[
 \mathfrak{s}_\tau(g b_s)=g\mathfrak{s}_\tau(b_s)=Y_{gs}
                         =\mathfrak{s}_\tau(b_{gs}).
\]
Injectivity proves the basis assertion of Proposition~\ref{thm:main}. The argument takes place at the divisor-shifted $Q=1$ parameter, so the calibration agrees with that of the integral theorem.
\end{proof}

\section{Changing the equivalence and the phase}\label{sec:objects}
For the semisimple product of Proposition~\ref{thm:main} the primitive idempotents determine a finite $G$-set, with an invariant function $s\mapsto u_s$. For a categorical decomposition it matters whether the coincidences among the $u_s$ can be read on actual objects. In a semisimple Frobenius manifold the canonical coordinates $u_s$ have linearly independent differentials, also at a point where some values agree \cite[\S2.5]{GGI}. The group preserves the Euler field and permutes the idempotents, hence permutes the corresponding local coordinates. Thus the fixed germ has one independent coordinate per orbit. At a generic point of this germ two values agree precisely on the same orbit.

\subsection{Comparing two realizations of a collection}\label{sec:ordinarymarking}

An equivalence used to compute the integral class of a mirror thimble can depend on choices that break the fan symmetry. Suppose another equivalence carries the very same thimbles to a collection on which the fan group acts as prescribed. Composing the first equivalence with the inverse of the second
gives an autoequivalence of the toric variety. Its commutator
with a symmetry may change the signs of basis vectors, so it
acts trivially modulo two. By the description of autoequivalences
of a Fano variety due to Bondal and Orlov, we can test the
automorphism part of this commutator on the permutation basis
of Theorem~\ref{thm:fan}.

\begin{proposition}\label{prop:ordinarymarking}
Let $X$ be a smooth projective complex toric Fano variety and let $G$ be a finite group of fan symmetries. Write $a_g=(f_{g^{-1}})^*$ for its left action. Let $(C_s)_{s\in S}$ be a full exceptional collection with $a_g C_s\simeq C_{gs}$, and let $(b_s)_{s\in S}$ be an integral basis of $K_0(X)$ with $a_g b_s=b_{gs}$. Suppose a complex-linear exact autoequivalence $A$ satisfies
\[
                       [A C_s]=\epsilon_s b_s,\qquad \epsilon_s\in\{1,-1\}.
\]
Then $a_g(A C_s)\simeq A C_{gs}$ and $\epsilon_s=\epsilon_{gs}$ for every $g$ and $s$. Shifting the objects in each negatively signed orbit by one gives a $G$-permuted full exceptional collection of classes $b_s$ in the original order. Mutually orthogonal objects stay mutually orthogonal in every degree.
\end{proposition}

\begin{proof}
The obstruction to commutation is the autoequivalence
\[
                     P_g=a_g^{-1}A a_g A^{-1}.
\]
In the basis $b_s$ it is diagonal with entries
$\epsilon_s\epsilon_{gs}$. In particular it is the identity modulo
two. We show that this diagonal action together with zero shift degree forces it to
fix all exceptional objects.

Write $K=K_0(X)$, with multiplication induced by derived tensor product. By Bondal--Orlov's theorem an exact autoequivalence is the composite of a shift, tensor product with a line bundle, and pullback by an automorphism of $X$. The shift degree gives a homomorphism to $\Z$ \cite[Theorem~3.1]{BO}.

Consider an autoequivalence $P$ of shift degree zero whose action on some integral basis of $K$ is diagonal with entries $\pm1$. Write $P=(-\otimes L)h^*$. Its action on $K/2K$ is the identity. Evaluation on $[\mathcal O_X]$ shows that $[L]$ is the unit of this quotient ring. It follows that $h^*$ is the identity on $K/2K$ as well.

We can now use the first theorem a second time. Choose the
permutation basis of $K$ given by the collection of
Theorem~\ref{thm:fan} for the \emph{full} fan group. This basis
need have no relation to the $b_s$. Every component of $\mathrm{Aut}(X)$ has a representative in the fan group \cite[Theorem~4.5]{Dun}. The identity component acts trivially on $K$, by homotopy invariance of topological $K$-theory and the algebraic comparison of Section~\ref{sec:lattice}. Hence $h^*$ permutes this basis. Distinct vectors of a basis remain distinct after reduction modulo two, so $h^*$ fixes every one of them over $\Z$. Taking determinants of line bundles shows that $h$ acts trivially on $\mathrm{Pic}(X)$. The component group acts faithfully on $\mathrm{Pic}(X)$ \cite[Theorem~4.5]{Dun}, whence $h\in\mathrm{Aut}^0(X)$.

Now $P$ acts on $K$ by multiplication by $[L]$. Its square is the identity on $K$, so taking the determinant of $[L^{\otimes2}]=[\mathcal O_X]$ gives $L^{\otimes2}\simeq\mathcal O_X$. The toric Picard group is torsion-free. Indeed the coordinates indexed by the rays of one smooth maximal cone split the character-lattice injection in the divisor sequence. Thus $L\simeq\mathcal O_X$. We conclude that $P$ acts trivially on $K$ and fixes every exceptional object up to isomorphism, by the argument of Section~\ref{sec:reduction} for connected automorphisms.

Apply this observation to $P_g$, whose shift degree is zero since it is a commutator. We obtain $P_g(A C_s)\simeq A C_s$ and $\epsilon_s\epsilon_{gs}=1$, as desired. The last assertions follow since shifts preserve the generated subcategory and the vanishing of whole morphism complexes.
\end{proof}

In particular suppose $U$ and $V$ are two equivalences from a mirror category to $D^b\mathrm{Coh}(X)$. If $U$ carries specified thimbles to the permuted objects $C_s$, then the calculation needed from $V$ is its individual unsigned class on each of those thimbles. Taking $A=VU^{-1}$ gives the orbitwise signs and the action on the resulting objects. This use of two equivalences requires no linearization of an object under its stabilizer.

The same argument accommodates a realization $V$ which reverses morphisms. Regard $V$ and $D_X U$ as equivalences from the opposite mirror category, where $D_X=R\mathcal Hom(-,\mathcal O_X)$. Derived duality commutes with inverse pullback. Hence the duals of the $C_s$, taken in reverse order, still form a full exceptional collection permuted by $G$. Applying Proposition~\ref{prop:ordinarymarking} to $V(D_X U)^{-1}$ gives the result in this order. In either application both functors must act on the specified thimbles in a common category.

\subsection{Changing the phase and restricting the group}\label{sec:blocktransport}

Two choices enter a decomposition indexed by Euler values. The phase orders the distinct values. The group can force several labels to have one value. Changing the phase exchanges entire blocks, whereas passing to a subgroup can separate the labels inside a block.

\begin{proposition}\label{prop:blocktransport}
Let a finite group $G$ act by automorphisms on a smooth complex
Fano variety. Fix a $G$-invariant semisimple parameter on a
compatible calibrated branch and an admissible lifted phase.
Suppose a full exceptional collection realizes the individual
Gamma columns in phase order. Assume that $G$ permutes its objects
according to the idempotent labels and that distinct objects of
equal Euler value are mutually orthogonal in every degree.
\begin{enumerate}
\item Such a collection exists at the same parameter for every
admissible lifted phase.
\item The collection continues along any chosen path of
$G$-fixed semisimple parameters and lifted phases on the same
branch, starting at the given parameter and phase and ending at
an admissible phase, provided the partition into equal values is
locally constant.
\item At a nearby generic point of the fixed germ for a subgroup,
each old equal-value block refines into its subgroup orbits with
the same objects.
\end{enumerate}
\end{proposition}

\begin{proof}
Use local canonical coordinates $u_s$ labelled by the idempotents. On the fixed germ $u_s=u_{gs}$ for every $g$. Imposing the additional equalities of the chosen partition leaves one independent complex coordinate $v_B$ for each block $B$. Distinct block coordinates are unequal. Along a path with lifted phase $\varphi$, the wall for two blocks is consequently
\[
             \operatorname{Im}\bigl(e^{-i\varphi}(v_B-v_C)\bigr)=0 .
\]
The real differentials for two different unordered pairs are independent in the transverse height coordinates. After a small deformation fixing admissible endpoints, a compact path therefore has finitely many transverse crossings, one pair of blocks at a time. For a change of phase at the original parameter we may make this deformation within a small coordinate ball and return to the original parameter at the last phase. In every chamber the normalized columns, with their signs transported, are flat by \cite[Proposition~2.5.1]{GGI}.

Consider a crossing of two distinct values carrying label sets $B$ and $C$. To determine the individual columns, resolve each value in its small coordinate disk, temporarily separating the labels in the height direction. Tiny offsets, constant in the rotated coordinate, may be chosen so every difference of an offset in $B$ and one in $C$ is distinct. On a short crossing interval the height difference of the original values is strictly monotone. Thus each pair from the two blocks crosses once. Their horizontal differences all have the same sign, since the two distinct block values lie on the same oriented line at the wall. Suppose $B$ initially precedes $C$ in decreasing imaginary height. With $x_D=\operatorname{Re}(e^{-i\varphi}v_D)$ at the wall, $x_C>x_B$ right-mutates $B$ through $C$, and $x_C<x_B$ left-mutates $C$ through $B$. Thus all the elementary exchanges have the same direction. The ordered-cover description of the marked system and the extension of the normalized columns back to the tied endpoints give the change on the original individual labels \cite[Propositions~2.5.1, 4.3.4 and 4.3.8]{GGI}.

For a right mutation let $\mathcal C$ be the admissible subcategory generated by the objects $E_c$ in the block that stays fixed. For each $b\in B$ the new object is determined by the coevaluation triangle
\[
 R_{\mathcal C} E_b\longrightarrow E_b\longrightarrow
   \bigoplus_{c\in C}\operatorname{RHom}(E_b,E_c)^\vee\otimes E_c
   \longrightarrow (R_{\mathcal C}E_b)[1].
\]
The summands give the left adjoint projection to $\mathcal C$ because the $E_c$ are mutually orthogonal exceptional objects. Successive right mutations past the individual $E_c$ give this same fibre because projecting onto one summand leaves every other summand unchanged. Taking classes in the triangle gives exactly the successive Euler mutations of the analytic columns. Right mutation restricts to an equivalence between the two orthogonals to $\mathcal C$, taking the old objects in $\mathcal C^\perp$ to its left orthogonal, so it preserves all morphism complexes within the moving block. The inverse crossing uses the left mutation triangle. Each exchange preserves generation. Since $\mathcal C$ is stable under the group, its inclusion and adjoints intertwine pullback. The mutation therefore commutes with pullback up to isomorphism \cite[Lemma~3.24]{ESS}. The resulting objects are permuted with their labels. The signs relative to orbit-compatible normalized columns are constant on each orbit by equivariance of the framing. This proves the continuation assertion along the chosen path.

For the last assertion fix the phase at the original parameter and restrict to a sufficiently small coordinate ball. For a subgroup $J$, there is now one independent coordinate for each $J$-orbit. A generic point of its fixed germ separates these coordinates, with their heights distinct. Comparisons between previously distinct values retain their order. The sectorial frame extends through the starting ties \cite[Proposition~2.5.1]{GGI}. Thus the original objects have the prescribed classes at the nearby parameter. The only reorderings needed are within old blocks, where all off-diagonal morphism complexes vanish.
\end{proof}

At a new coincidence reached from a stratum with separate values, the orthogonality hypothesis for the merged block requires its own geometric argument.

\section{Following a thimble to a mirror with distinct critical values}\label{sec:markedpaths}

We want to identify the class of each disk $D_s$, even when
several critical points have the same value. Suppose we could do
this after separating the values. What information would we have
to keep in order to undo the separation?

\subsection{The effect of one crossing}\label{sec:onecrossing}

Fix a phase $\varphi$ and rotate the value plane so that the
direction $e^{i\varphi}$ points to the right. The height of a
value $u$ is then $h_\varphi(u)=\operatorname{Im}(e^{-i\varphi}u)$.
The \emph{preferred path} starts along the ray to the right from
$u$. Beyond all critical values we bend the rays, preserving the
lift of the direction, to radial ends in a small positive angular
interval adjoining the stopped page. At a common value we use a
single path and distinguish the disks by their critical points.

\begin{figure}[htbp]
\centering
\begin{tikzpicture}[x=1cm,y=1cm,line cap=round,line join=round,
                     every node/.style={font=\small}]
\draw[->,thick] (0,.68)--(4.65,.68);
\draw[->,thick] (2.2,0)--(4.65,0);
\fill (0,.68) circle (1.7pt) node[left] {$r$};
\fill (2.2,0) circle (1.7pt) node[left] {$f$};
\node at (2.25,-1.12) {before};
\draw[->,thin] (5.18,.14)--(6.04,.14);
\begin{scope}[xshift=6.75cm]
\draw[->,thick] (0,-.68)--(4.65,-.68);
\draw[->,thick] (2.2,0)--(4.65,0);
\draw[->,thick,dashed] (0,-.68)--(.34,-.68)
 .. controls (1.05,-.68) and (.88,.68) .. (2.00,.68)
 --(4.65,.68);
\fill (0,-.68) circle (1.7pt) node[left] {$r$};
\fill (2.2,0) circle (1.7pt) node[left] {$f$};
\node at (2.25,-1.12) {after};
\end{scope}
\end{tikzpicture}
\caption{A crossing of heights. The dashed path is transported
from the left picture. The solid rays on the right are the new
preferred paths. The ray from $f$ belongs to both systems.}
\label{fig:crossing}
\end{figure}
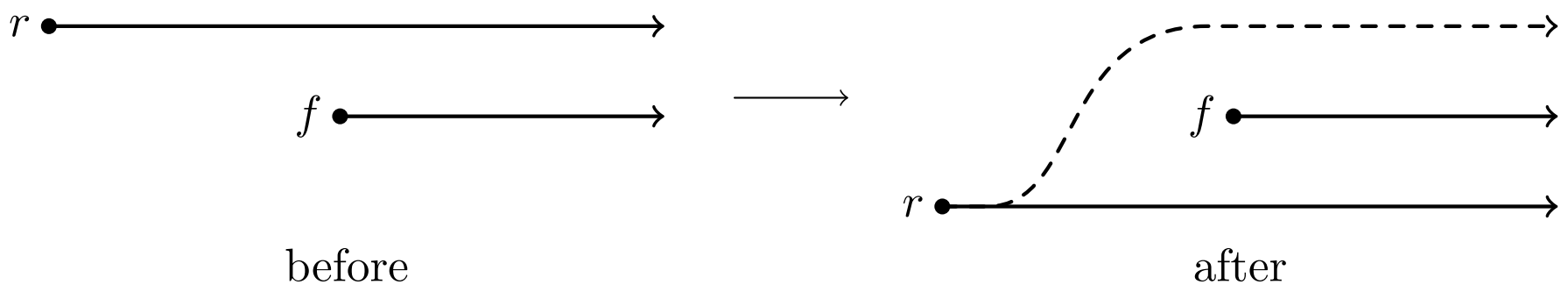

As the values move, we can drag the paths by isotopy or draw the
preferred paths afresh. Dragging transports the objects of the
category. The periods we know how to compute belong to the
preferred rays. Figure~\ref{fig:crossing} shows where the two
prescriptions diverge.

At the instant the heights agree, call the value on the left
$r$ (rear) and the one on the right $f$ (front). Suppose $r$
moves from above $f$ to below it. Its dragged path still passes
above $f$. Its new ray passes below. The path from $f$ can be
used in both systems.

\smallskip
\noindent\emph{The new rear class.}
The disks occur in increasing height order. Passing to the
opposite category puts them in decreasing order. Assume for now
that both systems give exceptional collections in the same
category, that the incoming classes form a basis, and that all
disks except the rear one are identified across the crossing.
We verify these assertions in Section~\ref{sec:disktransport}.

Write $B$ for the Euler form in this category and use $r,f$ also
for the incoming classes. Their order changes from $(r,f)$ to
$(f,v)$, where $v$ is the new rear class. What can $v$ be?

Expand $v$ in the incoming basis $(e_j)$. If $r,f$ occupy
positions $i,i+1$, the equations $B(v,e_j)=0$ for $j<i$ eliminate
the earlier coefficients successively from the left, since the
Euler matrix is upper triangular with diagonal entries one.
Similarly $B(e_j,v)=0$ for $j>i+1$ eliminates the later
coefficients from the right. Thus
\[
   v=\alpha r+\beta f,\qquad
   0=B(v,f)=\alpha B(r,f)+\beta .
\]
Substitution gives $1=B(v,v)=\alpha^2$. For the reverse crossing
we impose $B(f,v)=0$ instead. The two exchanges are therefore
\[
\begin{array}{ll}
 (r,f)\ \longrightarrow\ (f,v),&v=\pm(r-B(r,f)f),\\
 (f,r)\ \longrightarrow\ (v,f),&v=\pm(r-B(f,r)f).
\end{array}
\]
Both changes are unimodular. Each output is well defined up to
sign even if the incoming signs are unknown. For instance, changing
the sign of $f$ changes both factors of $B(r,f)f$ by a sign.
Changing the sign of $r$ negates the entire difference.

\smallskip
\noindent\emph{The new column.}
The front Laplace ray survives the same crossing. The
clockwise-first pairing of Gamma sections is the coherent Euler
form. Hence the two elementary mutations of the rear column have
exactly the formulas above \cite[\S\S2.5--2.6 and 4.3]{GGI},
\cite[Remark~4.13]{GI}. An identification of the two bases up to
sign on one side of a wall therefore gives such an identification
on the other side. In particular we can work backwards.

\subsection{Reduction to distinct critical values}\label{sec:distinctreduction}

On the square we can see the initial separation without any
cutoff. Replace the two coefficients $t$ of $y+y^{-1}$ by
$t+\delta$ for small real $\delta$. The values of $(1,-1)$
and $(-1,1)$ become $-2\delta$ and $2\delta$ respectively.
For a fixed small nonzero phase either order can be obtained.
These are now genuinely different Laurent polynomials. The
separation in Lemma~\ref{lem:samedisks} kept the disks fixed
and was used only to calculate their morphisms.

Let $\mathcal C_0$ be the stopped category of
Theorem~\ref{thm:diskgeneration} at the symmetric parameter. We
will pass to a Laurent polynomial
\[
 W_a=\sum_{i=1}^m a_i x^{v_i},\qquad a_i>0,
\]
in the small mirror chart, with Morse critical points and distinct
critical values. Write $\mathcal C_a$ for its stopped category,
taking perfect envelopes as before. Choose the phase close to
zero and admissible at both ends. Sections~\ref{sec:chooseendpoint}
and~\ref{sec:disktransport} supply the endpoint and the following
transport.

\begin{lemma}\label{lem:regularpath}
There is a path from the chosen compact perturbation to the uncut $W_a$ with all its critical points Morse, all its critical values distinct after the initial time, and freely prescribed relative height order in the initial tied blocks. A distinguished system of initial common paths, split in that order and then carried by isotopy, gives an ordinary equivalence of the endpoint stopped categories carrying each initial disk to its dragged disk.
\end{lemma}

At either end write $b_s$ for the integral class corresponding
to the normalized column labelled by $s$ as in
Proposition~\ref{thm:main}, using the same divisor logarithms
throughout the continuation. A change of sign of the column
negates $b_s$.

\begin{proposition}\label{prop:markreduction}
Suppose a complex-linear equivalence $\mathcal C_a^{\mathrm{op}}\to\mathrm{Perf}(X)$ gives each preferred disk a class in $\{b_s,-b_s\}$ for its critical point $s$ at $a$. Then there is an equivalence on $\mathcal C_0^{\mathrm{op}}$ taking each $D_s$ to a class in $\{b_s,-b_s\}$ at the initial parameter.
\end{proposition}

\begin{proof}[Proof assuming the transport in Section~\ref{sec:disktransport}]
Use Lemma~\ref{lem:regularpath} to pull the given equivalence back
to $\mathcal C_0^{\rm op}$. It sends $D_s$ to the image of the
\emph{dragged} disk at $a$. Our hypothesis specifies the class
of the \emph{preferred} disk there.

Choose a path with only simple height crossings after the
initial splitting, as justified below. Follow the preferred bases
backwards from $a$. Between crossings the columns are flat and
the rays follow isotopy. At each crossing the equivalence
preserves Euler pairings, so Section~\ref{sec:onecrossing}
identifies the new classes up to sign. The incoming basis
condition holds throughout. Indeed the original classes form a
basis by Theorem~\ref{thm:diskgeneration}, and each exchange in
the forward direction is unimodular.

At the final coalescence the disjoint Morse caps approach the
specified individual disks $D_s$. The asymptotic fundamental
solution extends with its prescribed leading normalized
idempotents even when exponents coincide
\cite[Proposition~2.5.1]{GGI}. Thus the identification retains
each label through the tie.
\end{proof}

This gives the second equivalence on the same source as $D_XU$
required by Proposition~\ref{prop:ordinarymarking}, once we have
computed the classes at $a$. The path just used must follow each
critical point. Later, to compare cycles at $a$ with sheaves, we
will only need to move a distant regular page. That second path
can go straight through the discriminant.

\subsection{Choosing the endpoint}\label{sec:chooseendpoint}
Vary the coefficients of the $m$ rays independently, writing
$W_c=\sum_i c_i x^{v_i}$ for $c\in(\C^*)^m$. At
$*=(t,\ldots,t)$ we recover $W$, which agrees with our compact
perturbation outside a compact set. We seek a positive tuple $a$
for which $W_a$ has only Morse critical points, with distinct
values. We need $a$ in the small mirror chart of \cite[\S3.1]{FZ}
so that we can use the period calculation there.

\smallskip
\noindent\emph{Separating critical values by the coefficients.}
The incidence $\sum c_i x^{v_i} v_i=0$ is smooth of dimension $m$ since the derivatives in the coefficient directions span $N_\C$. Its projection to coefficient space is finite. Indeed in a valuative boundary specialization with all $c_i$ units, a nonzero valuation vector for $x$ would give, at the terms of minimal valuation, a linear relation with nonzero coefficients among the vertices of a proper face. These vertices are independent. Applying this argument in a product of projective lines compactifying the torus proves properness. Each fibre is proper and affine, hence finite, and has the Newton length of Proposition~\ref{prop:cluster}. Smoothness of the incidence and regularity of the base give flatness by miracle flatness, and in characteristic zero there is a dense étale locus.

On its off-diagonal space of pairs of sheets, equality of critical values cannot be identical on any component. Differentiating the equality would give $x^{v_i}=x'^{v_i}$ for every $i$ and thus $x=x'$. Removing the finite image of the coincidence locus gives a dense Zariski open of coefficients with distinct Morse values. It meets every positive real open box by the identity principle.

\smallskip
\noindent\emph{Keeping the divisor coordinates.}
On the small slice the divisor coordinate is $\tau(c)=\sum_i D_i\log c_i$ at $Q=1$, using the real logarithms at positive coefficients. To see this in our chart put $y_i=c_i/t$. In the small toric $I$-function after removing the classical divisor exponential, the highest possible power of $z$ in curve degree $d\ne0$ is $-c_1\cdot d-\#\{i:D_i\cdot d<0\}$. A negative intersection contributes its factor at zero. If $c_1\cdot d=1$, all intersections cannot be nonnegative, since the sole nonzero intersection would be one and $\sum_i(D_i\cdot d)v_i=0$. Thus the series after removal has constant term one and no term at $z^{-1}$.

In the normalized mirror factorization the volume column corresponds to the unit and the divisor shift is $\sum D_i\log y_i$, by \cite[Lemma~4.32 and (4.14)--(4.15)]{CCIT}. Restoring $c_1\log t$ gives $\tau(c)$.

The fan sequence gives $q(c)^d=\prod_i c_i^{D_i\cdot d}$, and any two coefficient lifts of $q$ differ by a torus translation preserving the logarithmic volume. Use the global small mirror identification along the divisor torus \cite[\S7.3]{GHIKLS}.

Choose the endpoint inside both the positive small chart of \cite{FZ} and the analytic mirror neighbourhood of \cite[Proposition~6.15, 6.16(2), and (6.11)]{IriGlobal}. To see that these meet, in the nef coordinates of \cite[\S3.1]{FZ} take all $q_j=s>0$. The sum of the nef basis divisors is ample, so every nonzero effective monomial tends to zero as $s\downarrow0$. This approaches the large-radius point of both charts. The regular distinct-value locus descends to the coefficient-torus quotient by translation, and therefore meets a small positive box in this intersection.

Choose a positive coefficient lift $a$ there. The finite Brieskorn lattice is locally free in the neighbourhood of the large-radius point just specified, and smoothness supplies the lattice-basis condition since every maximal cone is unimodular. The finitely many forbidden directions at the two ends leave admissible angles arbitrarily close to zero.

\subsection{Transporting the disks}\label{sec:disktransport}

\begin{proof}[Proof of Lemma~\ref{lem:regularpath}]
We first split the coincident values near the symmetric
parameter. We then remove the cutoff at a nearby potential
$W_b$ with distinct critical values. From $b$ to $a$ we can
vary just the ray coefficients.

\smallskip
\noindent\emph{Separating the values.} Let $F(y)$ be the finite Laurent deformation of Proposition~\ref{prop:cluster}, $\rho$ the compact cutoff of Section~\ref{sec:compactmirror}, and use
\[
                         W_c+\rho(F(y)-W_c).
\]
The variable $y$ determines the critical points we retain, while $c$ determines the far fibres. In a small ball about the central $y^*$ the discriminant of the characteristic polynomial of multiplication by $F(y)$ on the retained finite flat algebra is holomorphic. It is nonzero at some positive ray tuple $b$ arbitrarily close to $*$ by the preceding calculation. The independent basis derivatives in the proof of Lemma~\ref{lem:quot} make the mirror map a submersion at the symmetric Morse point. The labelled canonical coordinates can therefore move with prescribed small transverse velocities, including at coincident values. Lift this splitting by a local section.

Join its regular end to the point with $F(y)=W_b$ in the ball by following the complex line between the endpoints and detouring around the isolated zeros of the discriminant. Move $c$ from $*$ to $b$ in their small common neighbourhood.

On the compact cutoff annulus the real and imaginary differentials retain positive Poisson bracket by $C^1$-closeness to the central map. Outside the cutoff the estimates of Lemma~\ref{lem:rayest}, uniform on a compact coefficient neighbourhood, exclude other critical points at large radius. On the intervening compact set outside the cluster the differentials remain nonzero by uniform closeness. At the end the function is precisely $W_b$.

From $b$ to $a$ take an uncut coefficient path in a narrow tube about the straight segment in their real logarithms. Isolated zeros of the ray discriminant on the complexified line can again be bypassed. This choice fixes the lift of both real logarithms.

\smallskip
\noindent\emph{Transporting the disks.} Take $R$ larger than all the critical-value moduli and the images of the perturbation supports. Over the initial splitting translate the common arcs in parallel strips near their critical points, bending to radial arcs at the boundary as in Lemma~\ref{lem:samedisks}. Thereafter drag by a base isotopy translating small balls of the moving values and fixed near $|w|=R$. It is enough to consider finitely many smooth subintervals.

In a Morse chart the unstable manifold for the gradient of $\operatorname{Re}(e^{-i\varphi}\pi)$ gives a smooth family of collapsing balls since its Hessian has $n$ positive and $n$ negative eigenvalues, and its imaginary part is constant on gradient lines. Compact local caps bounded at a small positive projected distance thus vary smoothly by the parameter-dependent unstable manifold theorem \cite[Lemmas~1.13--1.14]{Sei}. Take separate charts at the points of a tied fibre.

The remaining compact arcs lift by parallel transport. On their regular compact subarcs the lifts are complete by the exponential gradient lower bound of Lemma~\ref{lem:rayest} outside a compact set, and vary smoothly with initial data. At a tie their disjoint spheres follow the same parallel transport. The resulting disks and their end collars have compact traces over each closed parameter interval.

\smallskip
\noindent\emph{Keeping the stop.} Write $\pi_v$ for the function at time $v$. Truncate it by $|\pi_v|\le R$, $\Phi\le L$ and mark the page $\pi_v=R$, $\Phi\le L'<L$. Take $L'$ above the uniform regular-page threshold, then $L$ beyond all disk traces and end collars. For the primitive $\lambda_\Phi+\kappa\pi_v^*\alpha_0$ the fibre connection is unchanged. At large logarithmic radius $r$ in the bounded base, let $q$ be the squared conformal scale of $d\pi_v$ on its complex horizontal line. The horizontal projection of the Liouville field to the base is
\[
                  \frac{d\pi_v(Z_{\lambda_\Phi})+\kappa q\,w/2}
                       {1+\kappa q}.
\]
Here $q$ grows at least exponentially with $r$. The vertical derivative of $\Phi$ along its fibre gradient is bounded below by $c r^2$ on the large horizontal face by Lemma~\ref{lem:rayest}. The horizontal lift of a bounded base vector has size $O(q^{-1/2})$. Thus the horizontal face is outward uniformly for $\kappa\ge1$.

On the vertical face the projection tends to $w/2$ at infinity. On its remaining compact part the positive base area $\kappa$ dominates the bounded native horizontal area and covector. Fixing $\kappa$ large gives the same strict outward inequality there. In dimension one the large horizontal face is empty. Round the seam away from the ribbon and terminal spheres. These estimates also apply on a small annulus about $|w|=R$.

On the collar of each disk subtract the differential of its intrinsic primitive, extended to a tubular neighbourhood with a cutoff. The base primitive vanishes on the radial end of the arc, so the required local correction is independent of $\kappa$ there. Increasing $\kappa$ preserves strict outwardness under this bounded correction. The primitive now annihilates the disk tangents on that collar, so the Liouville field is tangent to the Lagrangian disk there. This makes a smooth family of cylindrical decorated disks. Their links avoid the reference ribbon.

The flattening in Proposition~\ref{prop:compactpair} may begin beyond all initial traces. Its local Kähler adjustments at the centres can be undone with the same cap argument. The old and new unflattened carriers have the same vertical germs on both the disks and the page, and complete to the same torus by the exhaustion argument of that proposition. This also holds after the common bounded end correction, since on its compact annular support the radial speed is strictly positive throughout, so a backward trajectory spends uniformly bounded time in that annulus before the unchanged exhaustion argument applies. Enlarging a truncated page through regular collar levels is a deformation of embedded ribbons. These observations identify the incoming objects with those of Theorem~\ref{thm:diskgeneration}.

Under Moser identification the disks give an exact cylindrical isotopy, and the moving ribbon and their links remain disjoint. Choose the thickenings in Lemma~\ref{lem:geometrictransport} small enough to avoid all these links, also at nearby times by compactness. Over each small interval the isotopy identifies all corresponding branes in the common smaller-stop category \cite[\S2.4]{GPS}. Its forgetful arrows act by the same branes. Composition gives one equivalence with all the asserted images.
\end{proof}

\smallskip
\noindent\emph{Realizing the crossings in Proposition~\ref{prop:markreduction}.}
The values used for the disks and the columns must follow the
same perturbed path. We first check that the analytic coordinates
needed for this perturbation exist all along the uncut part.

The local critical cluster has the canonical coordinates of the analytic big quantum product. Along the uncut divisor path there are ambient analytic big germs with the same property. For completeness fix nef divisor coordinates and a strictly positive $q_0$ in the initial domain of absolute convergence with positive radii for the remaining variables \cite{IriConv}. On our compact divisor path $|q^d|/q_0^d\le e^{A c_1\cdot d}$ for effective $d$, by ampleness and compactness of the unit $c_1$-slice in the effective cone. In a product coefficient with three fixed insertions of complex degrees $p_1,p_2,p_3$ and further insertions of degrees $p_j'$ and multiplicities $m_j$, the dimension condition reads
\[
         c_1\cdot d=p_1+p_2+p_3-n+\sum_j(p'_j-1)m_j .
\]
The divisor equation and this bound permit absolute majorization by the original series after shrinking the transverse radii by fixed factors. The germs thus agree on overlaps and give semisimple coordinate neighbourhoods along the regular path. Their calibrated small slice uses precisely the divisor logarithms above.

Keep the initial splitting and endpoint collars. Perturb the remaining labelled value path slightly so it crosses equal-height walls transversely at finitely many simple crossings. One may use a fine polygonal approximation avoiding codimension-two intersections, rounding away from the crossings. The local inverses of the canonical coordinates lift the perturbation to an endpoint-fixed homotopic path of analytic germs.

Geometrically add the corresponding small constants to $\pi_v$ in disjoint moving Morse charts, cutting them off on compact regular annuli. The uniform positive bracket there persists. This achieves precisely the perturbed values, and Lemma~\ref{lem:regularpath} still transports the geometric disks. We use the analytic germs for continuation of periods throughout this argument.

\smallskip
\noindent\emph{The two collections just after a crossing.}
In the comparison of Lemma~\ref{lem:regularpath} the unaffected
disks are identified. On the fibre just after the crossing, end
the dragged and newly preferred rear arcs on opposite sides of
the common front end in the interval free of the stop. The
corrections to the primitive near the two rear ends then have
disjoint supports. Flattening beyond the compact disk traces and
undoing the local cap adjustment as in Lemma~\ref{lem:regularpath}
identifies both systems in the same category of the compact
fibration. Each is exceptional by the regular case of
Proposition~\ref{prop:diskhoms}. This supplies the geometric
hypotheses of the exchange in Section~\ref{sec:onecrossing} and
completes the proof of Proposition~\ref{prop:markreduction}.

We have reduced the problem to computing the class of each
preferred thimble of $W_a$. The period gives one answer.
To compare it with the answer from sheaves, we shall test the
two constructions on the cycles of ample line bundles.

\subsection{Ample line bundles and their mirror cycles}\label{sec:cycledual}

Which bundle does the cycle of an ample $L$ represent? The
answer is $L^\vee$. On $\mathbb P^1$ one can see the dual by
counting turns around the origin.

Write $W=x+q/x$, $q>0$, and orient $\Gamma_{\mathbb R}$ from
zero to infinity. Use $m=\arg(x)/(2\pi)$ and $y=-\log|x|$.
For $k>0$ the sheaf of $\mathcal O(k)$ is costandard on
$(0,k)$, projected to the angle circle \cite[\S3.1]{Fang}.
The outward conormal at $k$ points towards $x=0$, so the
oriented interval runs from $k$ to zero. Its cycle is
$\Gamma_{\mathbb R}-kA$ for $A$ the counterclockwise unit
circle. The constant Laurent coefficient gives
\[
 \int_A e^{-x-q/x}\frac{dx}{x}
      =2\pi i\sum_{d\ge0}\frac{q^d}{(d!)^2}.
\]
In the standard Gamma section, $\operatorname{Ch}(\mathcal O(k))=1+2\pi i k[\mathrm{pt}]$. Pairing with the small $J$-function at $z=-1$ therefore adds $k$ times the displayed period to the positive real period \cite[\S5]{GGI}. The costandard cycle subtracts it. Its standard label is $\mathcal O(-k)$.

For the general calculation let $Y$ be a smooth projective
toric Fano variety. Take real positive ray coefficients $c_i$ at a regular point in the small chart of \cite[\S3.1]{FZ}, with the real divisor logarithms. Write $\kappa$ for the correspondence taking an ample line bundle $L=\mathcal O(\sum l_iD_i)$ to the costandard dualizing sheaf on the interior of its moment polytope
\[
                P=\{m:\langle m,v_i\rangle\ge -l_i\},
\]
pushed to the angle torus. Write $C_F$ for the characteristic cycle of $\kappa F$ pulled back by the negative Legendre map $(u,m)\mapsto(m,-d\Phi(u))$ with $u=\log|x|$. Multiplying the covector by $2\pi$ to pass
from radian to integral angle coordinates has no effect on this
conic cycle or its orientation. Let $T$ be the mirror torus of $Y$.
For $q$ sufficiently large the integral mirror isomorphism
\[
 I_c:R_c=H_{\dim Y}(T,\{\Re W_c>q\};\Z)\longrightarrow K_0(Y)
\]
is normalized by $I_c([\Gamma_{\mathbb R}])=[\mathcal O_Y]$,
where $\Gamma_{\mathbb R}$ is the positive real torus. For this
normalization see \cite[Theorems~4.11 and~4.14, \S4.3.1]{Iri}
and \cite[Theorem~7.5 and Remark~7.6]{GHIKLS}.

\begin{proposition}[Coherent duality for mirror cycles]\label{prop:cycleduality}
For every perfect complex $F$ on $Y$ the signed characteristic cycle satisfies
\begin{equation}\label{eq:cycledual}
                  I_c([C_F])=[F^\vee],\qquad
                  F^\vee=R\mathcal Hom(F,\mathcal O_Y).
\end{equation}
\end{proposition}

\begin{proof}
It suffices to treat ample line bundles. Indeed, line bundles
generate toric $K_0$ as a ring \cite[Theorems~2.2 and 4.1]{San},
and a product of line bundles is again a line bundle. For a very
ample $B$ the Koszul complex of $\dim Y+1$ sections without common
zero gives $(1-[B])^{\dim Y+1}=0$. Multiplying by $[LB^j]$
expresses $[LB^j]$ in terms of the next $\dim Y+1$ twists.
Working backwards from sufficiently large $j$ expresses $[L]$
as an integral combination of ample classes.

\smallskip
\noindent\emph{Moving the real cycle.}
For an ample $L$ we can see the dual by following the positive
real cycle around a loop of coefficients. Turn the coefficients along $c_i(t)=c_i e^{2\pi i t l_i}$ for $0\le t\le1$ and take the outward conormal cycle of $tP$. In a Euclidean metric on the angle cover, the map taking $w$ to its nearest point $m_t\in tP$ and the normal covector $(w-m_t)^\flat$ parametrizes this cycle continuously down to $t=0$. At zero it gives the entire cotangent fibre over the origin, whose inverse image is $\Gamma_{\mathbb R}$. The real orientation induces the sign $(-1)^{\dim Y}$ on the zero-section piece for $t>0$, by the negative Legendre map. This is the multiplicity of the dualizing shift on the open polytope. At $t=1$ projection to the angle torus gives $C_L$.

\smallskip
\noindent\emph{Controlling the ends.}
We use the potential of Lemma~\ref{lem:adapted} to keep this
family of cycles in a common half-plane at infinity. Over a face of $tP$ with outward normal cone $-\sigma$ we have $d\Phi(u)\in\sigma$. On the compact set of directions $h_\Delta=1$ satisfying this cone condition for the homogeneous end, all rays outside $\sigma$ have $a_i\le1-\delta$ for some $\delta>0$. We may use one $\delta$ for the finitely many cones. For $t>0$, every monomial indexed by a ray in $\sigma$ has phase $2\pi(t l_i+\langle m_t,v_i\rangle)=0$. At $t=0$ every monomial is positive. Hence along the sweep at infinity,
\[
 \Re W_{c(t)}\ge (\min_i c_i)e^{h_\Delta(u)}-(\sum_i c_i)e^{(1-\delta)h_\Delta(u)} .
\]
The critical values stay bounded along the loop by finiteness
of the critical incidence over the coefficient torus
(Section~\ref{sec:chooseendpoint}). A single large ball in the
parameter $w$ therefore has boundary mapping into the right
half-plane beyond all critical values. Sweeping out this ball
transports $\Gamma_{\mathbb R}$ to $C_L$ in relative homology.

\smallskip
\noindent\emph{Reading the monodromy.}
The divisor relation $q(d)=\prod_i c_i^{D_i\cdot d}$ lifts this loop from $\tau$ to $\tau+2\pi i c_1(L)$. Expressed at the initial logarithm, continuation of the structure-sheaf section around this positive loop inserts $e^{-2\pi i c_1(L)}$ at $z=1$ by the divisor equation \cite[Proposition~2.10(ii)]{Iri}. This factor is exactly the modified Chern character of
$L^\vee$. Thus $I_c([C_L])=[L^\vee]$, as required.
\end{proof}

\section{Comparing sheaves and periods on generators}\label{sec:raycalibration}

\subsection{Two computations of the same class}\label{sec:twocomputations}
Fix the positive tuple $a$ of Section~\ref{sec:chooseendpoint}.
Let $D$ be the preferred thimble of a critical point $s$ of $W_a$.
Its period identifies the corresponding Gamma column, up to
orientation. Which coherent sheaf class does $D$ give?

There is a second kind of disk for which we can do both
calculations. Take an ample line bundle $L=\mathcal O(P)$.
On the sheaf side we recognize the open polytope $P^\circ$.
On the period side we recognize its normal cycle $C_P$, whose
class corresponds to $L^\vee$ by
Proposition~\ref{prop:cycleduality}. Taking the derived dual on
the sheaf side gives the following comparison.
\[
 \begin{array}{@{}lcc@{}}
  \toprule
   & \text{Sheaf class after duality} & \text{Class from periods}\\
  \midrule
  \text{Preferred thimble at }s & {?} & \pm b_s\\
  \text{Disk from }P & \pm[L^\vee] & \pm[L^\vee]\\
  \bottomrule
 \end{array}
\]
We will prove the second row and use it to fill the missing
entry in the first. Two points require care. Both rules must
respect relations in $K_0$, and independent signs on a basis
would leave us unable to distinguish a sum from a difference.

On $\mathbb P^1$ the second difficulty has a simple solution.
Consider the relation
\[
     [\mathcal O(-3)]=2[\mathcal O(-2)]-[\mathcal O(-1)] .
\]
If a linear map takes each class on the right to itself up to
sign, preserving the line on the left forces the signs to agree.
One extra ample bundle will do the same job in every dimension.

\subsection{Comparison on ample classes}\label{sec:amplecomparison}
We work without the group. The geometry of the two maps is
developed in Sections~\ref{sec:branegeometry}--\ref{sec:stalkcalculation}.

\smallskip
\noindent\emph{The sheaf class.}
Transport the stopped category at $a$ to the cotangent model of
Section~\ref{sec:coherenttransport}. Denote this equivalence by
$T_*:\mathcal C_a\to\mathcal C_\infty$. Use the covariant
microlocalization $\mu_{\rm FZ}$ from sheaves to branes,
with cotangent primitive $-y\,dm$ in integral angle coordinates
\cite[Theorem~5.1]{FZ}. Passing to coherent sheaves and taking the derived dual gives
\[
 V=D_X\circ\kappa^{-1}\circ\mu_{\rm FZ}^{-1}\circ T_*
       :\mathcal C_a^{\rm op}\longrightarrow\mathrm{Perf}(X).
\]
This is a complex-linear equivalence. We identify
$K_0(\mathcal C_a^{\rm op})=K_0(\mathcal C_a)$ on objects.

\smallskip
\noindent\emph{The period class.}
A brane must end away from the stop. A cycle for a period must
end where the exponential decays. A page just above the stopped
page satisfies both conditions. Using this page to pass from one
boundary condition to the other gives the middle arrow in
\[
 K_0(\mathcal C_a)\xrightarrow{\,c_a\,}H_a
       \xrightarrow{\,J_a\,}R_a\xrightarrow{\,I_a\,}K_0(X).
\]
Here $H_a=H_n(Y,\partial Y\setminus F^-;\Z)$ for a truncation
$Y$ with marked page $F^-$, and $R_a$ is the relative group for
the right half-plane in Section~\ref{sec:cycledual}. The last map
is the integral mirror isomorphism. The first arrow requires a proof that relations among brane
classes hold also among their fundamental classes.

\begin{lemma}\label{lem:braneclass}
There is an integral isomorphism $c_a:K_0(\mathcal C_a)\to H_a$
sending each graded cylindrical brane with trivial rank-one
coefficients to its relative fundamental class, oriented by the
grading as in Section~\ref{sec:branegeometry}. Along a deformation or a change of section as in
Lemma~\ref{lem:geometrictransport}, let $T_*$ denote categorical
transport and $T_H$ relative homology transport. Then
$T_Hc_a K_0(T_*)^{-1}$ has the same property at the endpoint.
The assertion holds also on replacing a ribbon stop by its core.
\end{lemma}

We prove the lemma in Section~\ref{sec:branegeometry}. Its
transport assertion lets us make a disk in the cotangent bundle
and compute its class back at $a$.

\begin{proposition}\label{prop:comparison}
There is a single sign $\epsilon\in\{1,-1\}$ such that
\begin{equation}\label{eq:raymarking}
       K_0(V)=\epsilon\, I_a J_a c_a
       \quad\text{on } K_0(\mathcal C_a).
\end{equation}
If $\epsilon=-1$, composing $V$ with the shift $[1]$ gives equality
with $I_a J_a c_a$.
\end{proposition}

\begin{proof}[Proof assuming Lemmas~\ref{lem:braneclass}, \ref{lem:positivepush} and~\ref{lem:stalkprobe}]
By the spanning argument in Proposition~\ref{prop:cycleduality}
and duality, we can choose
ample line bundles $L_1,\ldots,L_\mu$ such that
the classes $w_i=[L_i^\vee]$ form a basis of $K_0(X)\otimes\mathbb Q$.
We want one more ample bundle $L_*$ with
\[
                [L_*^\vee]=\sum_i d_i w_i,\qquad d_i\ne0
                \quad\text{for every }i .
\]
Take $L_*=\bigotimes_i L_i^{m_i}$. Each $d_i$ is a polynomial
in the $m_j$, since the Chern character is rationally injective
and $\exp(-\sum_j m_j c_1(L_j))$ truncates in degree $2n$.
At the $i$th coordinate vector the polynomial $d_i$ takes the
value one. The product of these polynomials is therefore
nonzero. Since positive integral tuples are Zariski dense, we
can choose such a tuple at which the product is nonzero.
The resulting $L_*$ is ample.

\smallskip
\noindent\emph{The two calculations on one disk.}
Make the geometric choices simultaneously for these $\mu+1$
bundles. For each $L=\mathcal O(P)$ on the list, take the
graded cotangent disk $B_P$ constructed in
Section~\ref{sec:polytopedisk} and put $x_P=[T_*^{-1}B_P]$.
By Lemma~\ref{lem:stalkprobe} its constructible sheaf has class
$\pm[\kappa L]$. Thus $K_0(V)(x_P)=\pm[L^\vee]$.

On the cycle side let $C_P^+$ be the small positive Reeb push
of the normal cycle, displacing its ends off the stop. Denote
the oriented relative class of the disk by $\ell_{Q_\infty}(B_P)$,
where $Q_\infty$ is the cotangent stop. We have
\[
\begin{aligned}
 T_H c_a(x_P)&=\ell_{Q_\infty}(B_P)
                       &&\text{by Lemma~\ref{lem:braneclass},}\\
              &=\pm[C_P^+] &&\text{by smoothing in Section~\ref{sec:polytopedisk},}\\
              &=\pm T_H J_a^{-1}[C_P] &&\text{by Lemma~\ref{lem:positivepush}.}
\end{aligned}
\]
Cancelling $T_H$ and applying Proposition~\ref{prop:cycleduality}
gives $I_a J_a c_a(x_P)=\pm[L^\vee]$. The signs of the sheaf
and cycle calculations may differ.

\smallskip
\noindent\emph{One sign for all the classes.}
Since $V$ is an equivalence, we can form
$A=(I_a J_a c_a)K_0(V)^{-1}$ on $K_0(X)$. We have
$Aw_i=\epsilon_i w_i$ and
$A[L_*^\vee]=\epsilon_*[L_*^\vee]$ for signs
$\epsilon_i,\epsilon_*$. Hence
\[
         \sum_i d_i\epsilon_i w_i=\epsilon_*\sum_i d_i w_i .
\]
Every $d_i$ is nonzero, so every $\epsilon_i$ equals $\epsilon_*$.
Thus $A=\epsilon_*\,\mathrm{id}$ over $\mathbb Q$ and also over
$\mathbb Z$, since $K_0(X)$ is torsion-free. This proves
\eqref{eq:raymarking}. A shift by one negates the induced map on
$K_0$.
\end{proof}

\subsection{The interval for \texorpdfstring{$\mathcal O(2)$}{O(2)}}\label{sec:interval}

Consider the second row of the table for $P=[0,2]$ on
$\mathbb P^1$. Work on the cover of the angle circle, with base
coordinate $m$, momentum $y$ and primitive $-y\,dm$. Over the
open interval the normal cycle is the zero section. At $0$ it
has a downward ray and at $2$ an upward ray. Both ends project
to stopped directions over $0\in\mathbb R/\mathbb Z$.

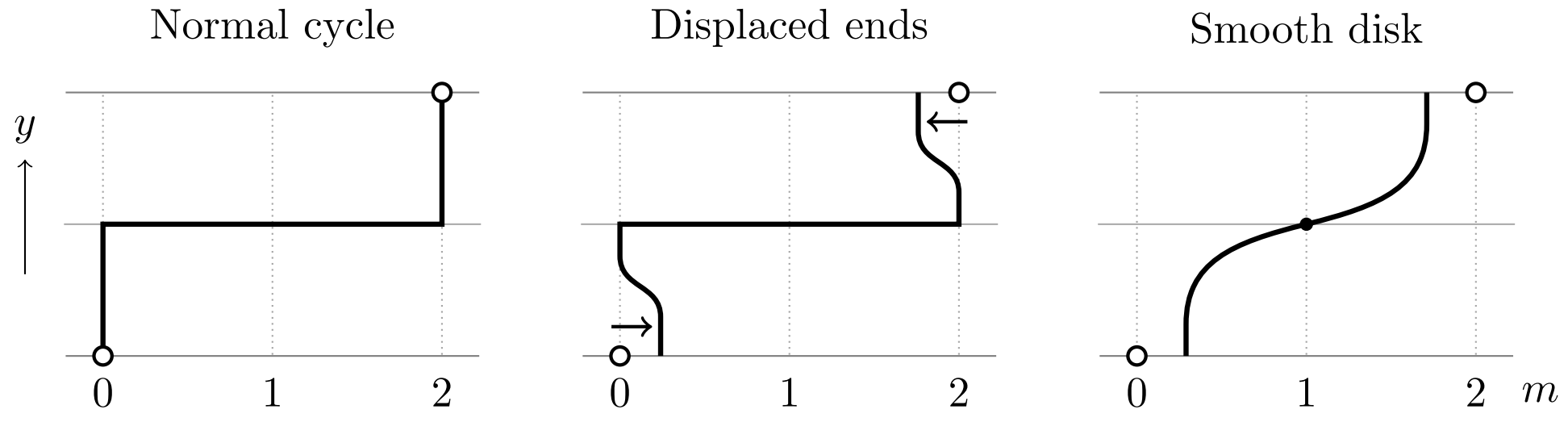
\begin{figure}[htbp]
\centering
\begin{tikzpicture}[x=1.39cm,y=1cm,every node/.style={font=\small}]
\foreach \a/\titletext in {0/{Normal cycle},3.05/{Displaced ends},6.10/{Smooth disk}}{
  \begin{scope}[shift={(\a,0)}]
    \node at (1,1.61) {\titletext};
    \draw[gray!65,thin] (-.23,0)--(2.23,0);
    \foreach \j in {0,1,2}{
       \draw[gray!70,densely dotted] (\j,-1.07)--(\j,1.07);
       \node at (\j,-1.38) {$\j$};
    }
    \draw[gray] (-.22,1.08)--(2.22,1.08) (-.22,-1.08)--(2.22,-1.08);
  \end{scope}
}
\draw[->] (-.46,-.41)--(-.46,.53) node[above] {$y$};
\node at (8.48,-1.38) {$m$};
\draw[very thick] (0,-1.08)--(0,0)--(2,0)--(2,1.08);
\begin{scope}[shift={(3.05,0)}]
  \draw[very thick] (.24,-1.08)--(.24,-.76)
     .. controls (.24,-.49) and (0,-.53) .. (0,-.26)
     --(0,0)--(2,0)--(2,.26)
     .. controls (2,.53) and (1.76,.49) .. (1.76,.76)--(1.76,1.08);
  \draw[->,thick] (-.05,-.84)--(.19,-.84);
  \draw[->,thick] (2.05,.84)--(1.81,.84);
\end{scope}
\begin{scope}[shift={(6.10,0)}]
  \draw[very thick] (.29,-1.08)--(.29,-.82)
    .. controls (.29,-.31) and (.56,-.15) .. (1,0)
    .. controls (1.44,.15) and (1.71,.31) .. (1.71,.82)
    --(1.71,1.08);
  \fill (1,0) circle (1.55pt);
\end{scope}
\foreach \a in {0,3.05,6.10}{
  \begin{scope}[shift={(\a,0)}]
   \foreach \i/\j in {0/-1.08,2/1.08}{
     \draw[thick,fill=white] (\i,\j) circle (2.1pt);
   }
  \end{scope}
}
\end{tikzpicture}
\caption{The interval on the angle cover. The horizontal edges
represent the two directions at infinity. Open circles mark the
ends of the normal cycle on the stop. The displacement moves both
ends inward. The smooth disk is drawn schematically.}
\label{fig:interval}
\end{figure}

\noindent\emph{Which way do we push?}
On the unit cosphere the Reeb field is $-\operatorname{sgn}(y)
\partial_m$. A positive push moves the lower end to
$m=\varepsilon$ and the upper end to $m=2-\varepsilon$.
Check this on the mirror $W=x+q/x$, $q>0$. At the lower end
$|x|$ is large and $x$ has argument $2\pi\varepsilon$. At the
upper end $|x|$ is small and $q/x$ has the same argument.
Thus both ends approach the region just above the positive real ray.

\smallskip
\noindent\emph{Rounding the corners.}
To replace the interval at $y=0$ by a graph over $y$, maximize
$my-b(m)$ on $(0,2)$, where $b(m)=1-\log(m(2-m))$.
The unique maximizer satisfies
\[
 y=b'(m)=\frac1{2-m}-\frac1m,\qquad
 m(y)=1+\frac{y}{1+\sqrt{1+y^2}} .
\]
The graph passes through $(1,0)$ and approaches the two vertical
rays as $y\to\pm\infty$. Replacing $b$ by $\lambda b$ gives
$m(y/\lambda)$ for $\lambda>0$. As $\lambda$ decreases to zero
the graph recovers the whole interval at height zero. Indeed each
interior point $m$ occurs at height $\lambda b'(m)$. To obtain
the disk on the right of Figure~\ref{fig:interval} we make the
ends vertical at large $|y|$ and displace them as above
(Section~\ref{sec:polytopedisk}).

\smallskip
\noindent\emph{The two classes.}
A point $0<\xi<1$ of the angle circle has two lifts in $(0,2)$,
namely $\xi$ and $\xi+1$. Over zero the only interior lift is $1$.
Why do the endpoints contribute nothing? Test the normal cycle
with the outward conormal of a small interval centred at a lift.
At an interior lift the test shrinks to a fibre meeting the zero
section once. At $0$ the left end lies outside $P$ and the right
end has the wrong normal direction to meet the downward ray.
Sliding the centre to the left and shrinking the interval
separates the test from $P$ altogether. At $2$ slide to the right.
Section~\ref{sec:stalkcalculation} justifies this test for the disk.

The stalk Euler numbers are consequently $2$ off zero and $1$
at zero, up to one sign for the disk. The costandard sheaf has
Euler numbers $-2$ and $-1$ because of the dualizing shift.
Thus the disk gives $\pm[\mathcal O(2)]$ before duality.
On the period side the interval runs from $2$ to $0$, so the
signed normal cycle is $\Gamma_{\mathbb R}-2A$ in the notation
of Section~\ref{sec:cycledual}. It represents $\mathcal O(-2)$.
After duality each calculation gives $[\mathcal O(-2)]$ up to
sign. A single interval cannot tell us whether these signs agree.
The three intervals of lengths $1,2,3$ determine the discrepancy
up to one common shift.

\subsection{From geometric branes to relative homology}\label{sec:branegeometry}
For the comparison just made we need to pass between the two
boundary conditions and to carry fundamental classes along the
path to the cotangent bundle. We do this before constructing
the disks $B_P$.

\smallskip
\noindent\emph{The comparison page.}
For a compact Liouville domain $Y$ with contact boundary $C$ and closed stop $Q\subset C$, set $H(Q)=H_n(Y,C\setminus Q;\Z)$. Fix an ordered lattice frame, and transport the corresponding square root of the squared volume and the frame of the background bundle. The grading orients a rank-one disk by requiring that on a positively oriented frame the phase of the volume be $e^{\pi i\vartheta}$ for the chosen lift $\vartheta$ of the squared phase. Shifting the grading by one reverses the orientation. Denote by $\ell_Q(L)$ the relative class of its oriented truncation, and use the same notation for any similarly decorated cylindrical Lagrangian with trivial rank-one coefficients.

For ray coefficients $c$, let $Y$ be a truncation of the mirror
torus for $W_c$ as in Lemma~\ref{lem:regularpath}. Take a regular value $w_\delta=Re^{i\delta}$ for small $\delta>0$, and choose $q<R\cos\delta$ above the real parts of all critical values and compact perturbation images. Denote the compact page at $w_\delta$ by $P_\delta$, the truncated marked page at $R$ by $F^-$, and the full mirror torus by $T$. We abbreviate the two relative groups by
\[
 \begin{aligned}
   H_c&=H(F^-)=H_n(Y,\partial Y\setminus F^-;\Z),\\
   R_c&=H_n(T,\{\operatorname{Re}W_c>q\};\Z).
 \end{aligned}
\]
Define $J_c:H_c\to R_c$ by inverting the left inclusion and
applying the right one in
\begin{equation}\label{eq:relativejunction}
 H(F^-)\ \xleftarrow{\ \sim\ }\ H_n(Y,P_\delta;\Z)\
       \xrightarrow{\ \sim\ } H_n(T,\{\operatorname{Re} W_c>q\};\Z).
\end{equation}

For the first arrow, the vertical boundary is the mapping torus of the fibre and the horizontal boundary is the product of its frontier with a disk. Cutting the vertical boundary along a full page away from its outer collar leaves the inner fibre times an open interval. In the remaining binding collar, the base and collar coordinates form a disk with a radial slit running in from its outer edge to the truncated page frontier. This region and its overlap with the inner region both retract fibrewise to the binding because the transverse factors are the slit disk and a product of two open intervals.

The homotopy pushout therefore identifies the inclusion of $P_\delta$ in the page complement as a homotopy equivalence. One may move the truncation frontier through regular collar levels before this calculation, round the corner away from a slightly smaller $P_\delta$, and restore its collar afterwards. With empty binding one simply cuts the mapping torus.

For the second arrow, $Y\hookrightarrow T$ is a homotopy equivalence by completion at the central ray. Along the positive coefficient path the rounded domains are smoothly isotopic in $T$ by extension of their compact family of embeddings. Over the half-plane in \eqref{eq:relativejunction} horizontal lifting along straight segments to $w_\delta$ is complete on each finite segment by Lemma~\ref{lem:rayest}. This retracts the half-plane preimage onto its full fibre, whose compact truncation has only a collar removed. The sequence of a pair proves both isomorphisms.

In the moving horizontal truncations the boundary product used here is the one obtained from exterior parallel transport in Proposition~\ref{prop:compactpair}. The page inclusions are unchanged up to isotopy when the regular horizontal levels vary in this exterior. A thimble ending at another small positive angle may be capped to $P_\delta$ within the outer circle. Both the cap and the outgoing tail lie in the indicated right half-plane for a sufficiently small angular interval.

\smallskip
\noindent\emph{The path to the cotangent bundle.}
In Section~\ref{sec:markedpaths} we followed the critical
points and so had to detour around the discriminant. To carry
the distant page and the polytope cycles to the cotangent
model, we can take a simpler path. Interpolate the real logarithms
of the coefficients of $W_c$ from $a$ to $*=(t,\ldots,t)$.
The boundary estimates of Lemma~\ref{lem:regularpath} apply to
the compact pairs along this path even at a degenerate interior
critical point. The total form remains Kähler since $W_c$ is
holomorphic.

At $*$ carry the pair to the positive conic link by Lemma~\ref{lem:equivariantlink}. Reflect momentum, writing $m=\theta/(2\pi)$ and $y=-2\pi p$, so the primitive becomes $-y\,dm$ and the conormal cones in $y$ are the negative fan cones. Here the base angle stays fixed up to the change of units.
In Section~\ref{sec:coherenttransport} we used the cotangent lift
of inversion, which also reversed the base angle. Write $Y_\infty$ for the compact cotangent domain, $Q_\infty$
for the image of the stop in its boundary, and $\mathcal C_\infty$
for the corresponding category. Thus the two transports used in the proof of Proposition~\ref{prop:comparison} are
\[
  T_*:\mathcal C_a\longrightarrow\mathcal C_\infty,\qquad
  T_H:H_a\longrightarrow
  H_\infty=H_n(Y_\infty,\partial Y_\infty\setminus Q_\infty;\Z).
\]
Here $H_\infty$ uses the core as stop. We justify this last change in the proof below.

\begin{proof}[Proof of Lemma~\ref{lem:braneclass}]
The thimbles give bases on both sides. Matching these bases
would tell us little about the image of a disk constructed from
a polytope. The open--closed map computes the image of every
geometric brane at once.

\smallskip
\noindent\emph{The fundamental class at $a$.}
Use the exact Lefschetz presentation of $W_a$ with its marked
page. We specify the contact form supporting the boundary open
book \cite[Definition~2.17]{GPSI}. Near the binding the product
form is $\alpha_B+r^2d\theta/2$, where $\alpha_B$ is the binding
form and $r$ is the rescaled base radius of
Lemma~\ref{lem:charts}. Multiply by $(1+r^2/2)^{-1}$ near $r=0$.
On the rounded corner the fibre term is $I\alpha_B$, with $I$
the fibre Liouville coordinate, decreasing as we approach the
vertical face. Continue the multiplier with negative derivative
until $I$ has negative derivative, then let it decrease smoothly
to a positive constant within the rounding. The coefficient of
$\alpha_B$ thus has negative derivative along the open page
collar, so the differential is symplectic there. On the vertical
face the rescaled form restricts on each page to a positive
constant times the fibre primitive. Rescaling preserves the contact
structure and the marked core. With empty binding no change is
needed.

Cutting at the marked page gives a Liouville sector whose free
ideal boundary deforms to a contact neighbourhood of a
complementary page \cite[Examples~1.4 and~2.19]{GPSI}.
It therefore admits, up to deformation, a cutoff Reeb field
without periodic orbits. By \cite[Lemma~2.36 and
Proposition~4.42]{GPSI} the acceleration
$H^*(Y_{\rm sec},\partial Y_{\rm sec})\to
SH^*(Y_{\rm sec},\partial Y_{\rm sec})$ is an isomorphism.

Apply the categorical Chern character to a perfect brane, then the open--closed map and inverse acceleration. Take its degree-$n$ component and use Poincaré--Lefschetz duality. In the compact sector the face relative in cohomology is complementary to the free face where our truncations end. The result is a homomorphism to $H(F^-)\otimes\C$.

For the grading conventions of \cite{GPSI}, fold degrees modulo two before the trace and project from parity $n$ after inverse acceleration.

The ordinary background frame supplies the Spin structure from the graded oriented relative Pin brane. Folding preserves determinant lines, signs of rigid counts and their parity and extends to twisted complexes and retracts. The counts over orientation lines extend to $\C$. Morita invariance gives the trace on the perfect envelope.

On a geometric brane its identity class goes to the acceleration of its Gysin class by \cite[Proposition~5.13]{GPSI}. Duality takes this to precisely $\ell_{F^-}(L)$. The sector-to-stopped inclusion carries the brane to the same brane with its collar. In the reverse direction an admissible brane can be moved into the sector by an isotopy avoiding the stop \cite[Lemma~3.8]{GPS}, with the same relative chain class.

The dragged distinguished disks at $a$ form a full exceptional collection by Lemma~\ref{lem:regularpath}. Their integral classes form a basis by triangularity and fullness. Their thimbles form the integral relative handle basis over a regular page, hence also a basis in \eqref{eq:relativejunction}. The map just constructed therefore lands exactly in the integral lattice and is an isomorphism there. This argument leaves the grading and coefficients of the original Grothendieck group in place.

\smallskip
\noindent\emph{Compatibility with transport.}
A stop-forgetting functor preserves the geometric representative.
We must also follow a brane in the inverse direction, when its
boundary may meet the larger stop.

In the fixed contact boundary let $A\subset B$ be convex thickenings with one inward contact flow $\psi$ satisfying $\psi^\epsilon B\subset A$. For a brane $L$ avoiding $A$, lift $\psi^{-u}$ near infinity by its homogeneous Hamiltonian cut off towards the interior. Its image $L_u$ still avoids $A$, and $L_\epsilon$ avoids $B$. Exact isotopy identifies the two representatives in the $A$-stopped category. Its trace has side in $C\setminus A$, so the inclusion $H(B)\to H(A)$ sends $\ell_B(L_\epsilon)$ to $\ell_A(L)$.

To see that this inclusion is an isomorphism, observe that in the nested sequence $B\supset A\supset\psi^\epsilon B\supset\psi^\epsilon A$ the shrink composites have homotopy inverses given by contact expansion extended over a collar.

These same maps implement ordinary transport for nearby moving thickenings. A slightly enlarged common thickening contains them all, and a uniform finite contraction lies inside all of them. A chain allowed for the enlargement stays allowed throughout the short interval and gives the transport of its class. Subdivide the interval as in Lemma~\ref{lem:geometrictransport}.

Finite inward contractions of a thickening decrease to its core. Their open complements exhaust the core complement, so any finite chain or homology between finite chains occurs at a finite stage. The inclusion into the core-complement relative group is thus an isomorphism. It factors through the ribbon-complement group. For surjectivity to this intermediate group expand the boundary of a chain avoiding the ribbon by the inverse flow until it avoids the thickening. The negative contraction sends the ribbon into itself, so this trace stays in the ribbon complement.

The same representative argument for branes uses a compact link disjoint from the core and one finite shrink missing that link. Thus the relative map agrees on the actual branes in both directions without requiring a diffeomorphism of singular cores.
\end{proof}

We can now work entirely with relative cycles to determine which
displacement of a normal cycle gives the prescribed period.

\subsection{The displaced normal cycle}
Fix an integral ample moment polytope $P$. An outward conormal $y$ to $P$ corresponds to the covector
$p=-y/(2\pi)$ on the angle torus of
Section~\ref{sec:coherenttransport}. For $p$ in a cone $\sigma$, the angle on the corresponding face lies in $T_\sigma$ since the facet constants of $P$ are integral.

The normal relation on the cover has a canonical parametrization by a ball with an end, using the nearest point of $P$ as in the proof of \eqref{eq:cycledual}. We keep its multiplicities and orientation before projecting to the torus.

On the interval the terms $x$ and $q/x$ told us which way to
move the two ends. For a general $P$ we use the monomials of
largest modulus. We first locate the cut of the displaced cycle
on the moving boundary. We then show that its image in the
cotangent bundle is the positive Reeb push.

\smallskip
\noindent\emph{The cut on the moving boundary.}
At the central tuple $*$ recall the interpolation $f_s$ of
Lemma~\ref{lem:equivariantlink} from $W/R$ to the tailored
function, with $R=t e^\beta$. The marked page is $f_s=1$.
We need our ends to meet $|f_s|=1$ just above that page for
the entire interpolation.

On a normal end write $u=\rho x$, with $\max_v\langle v,x\rangle=1$, $a_v=\langle v,x\rangle$ and $b=\sqrt{2\phi_\infty(x)}$. Displace the angle by $\varepsilon x/b$ for small $\varepsilon>0$, cutting off this displacement inside a fixed compact set. The normalized directions form a compact set and $b$ has positive upper and lower bounds there.

Put $M=e^{\rho-\beta}$ and $m_v=\exp(-\beta+\rho a_v+i\langle v,\theta+\varepsilon x/b\rangle)$. The formula of \cite[M.6]{FHSZ} is
\[
             f_s=s\eta(1-\chi_0)+
                          \sum_v(1-s\eta(1-\chi_v))m_v .
\]
Here $\eta,\chi_0,\chi_v$ are the cutoffs in
Lemma~\ref{lem:equivariantlink}. In particular all weights in
the sum lie in $[0,1]$.

\begin{lemma}\label{lem:uppercut}
Fix a sufficiently small displacement $\varepsilon>0$ and
then take $\beta$ sufficiently large. Each displaced normal ray
meets $|f_s|=1$ once and transversely, at $\rho=\beta+O(1)$.
The argument there is positive and $O(\varepsilon)$, uniformly in
$s\in[0,1]$. At $s=1$ the conclusion persists when the
displacement is made arbitrarily small and positive at this
fixed $\beta$.
\end{lemma}

\begin{proof}
Write $\ell=\log(2(\#\Sigma(1)+1))$, where $\Sigma(1)$ is the
set of rays. For $\rho\le\beta-\ell$ the constant cutoff
$\chi_0$ is one and the monomial sum has modulus less than one.
It remains to consider $\rho\ge\beta-\ell$.

On this band $\eta=1$. A maximizing ray has $a_v=1$ and
$\chi_v=1$. Its monomial has modulus $M$ and angle
$\varepsilon/b$. Indeed the angle $\theta$ on the undisplaced
face annihilates all rays in its cone $\sigma$. The terms in
$\sigma$ have positive real part for small $\varepsilon$.
Those with negative sine have $a_v<0$, so their total imaginary
part is $O(\varepsilon e^{-\rho}M)$.

For rays outside $\sigma$ the whole-facet gradient property of
Lemma~\ref{lem:adapted} gives $a_v\le1-\delta$ for a uniform
$\delta>0$. Their cutoffs vanish in this band for large $\beta$
by \cite[M.2 and T.5]{FHSZ}. Their total modulus is at most
$\#\Sigma(1)(1-s)e^{-\delta\rho}M$. The constant term is real,
nonnegative and bounded by $e^\ell M$. Hence for uniform positive
constants $c,C$ we have
\begin{align*}
 cM&\le\operatorname{Re} f_s\le |f_s|\le CM,\\
 c\varepsilon-C(1-s)e^{-\delta\rho}&\le \arg f_s
                         \le C\varepsilon+C(1-s)e^{-\delta\rho}.
\end{align*}
At $s=1$ the error in the lower bound for the angle disappears.
This is why we can decrease $\varepsilon$ after the interpolation.

For transversality, maximizing $(1-a_v)e^{-\rho(1-a_v)}$ gives
\[
 |\partial_\rho f_0-f_0|\le\frac{\#\Sigma(1)}{\mathrm e\rho}M .
\]
The first derivative estimate for $f_s-f_0$ is
$O(e^{-\sqrt\beta}M)$ by \cite[M.8]{FHSZ}. Thus
$\partial_\rho\log |f_s|=1+O(1/\rho+e^{-\sqrt\beta})$.
Together with the bounds on $|f_s|$ this gives the unique
transverse cut and its location. The cut radius varies
continuously also across the faces of the parametrized link.
\end{proof}

\begin{lemma}\label{lem:positivepush}
The class $T_H J_a^{-1}[C_P]$ in $H_\infty$ is the small positive Reeb push of the signed polytope normal cycle. Denote the displaced cycle by $C_P^+$. The choices work simultaneously for any finite list of such polytopes.
\end{lemma}

\begin{proof}
Along the positive coefficient path from $a$ to $*$, $[C_P]$ is parallel in rightward relative homology. The estimate in the proof of Proposition~\ref{prop:cycleduality} applies with all coefficients positive and bounded above and away from zero. Indeed every maximizing ray is in the minimal cone of $d\phi_\infty$, its phase is zero on this end, and all uncontrolled phases have a uniform exponential gap. A single truncation puts the entire moving boundary in a common right half-plane. Together with \eqref{eq:relativejunction}, it remains to compute at $*$.

\smallskip
\noindent\emph{From the period cycle to the upper side of the page.}
Fix a small $\varepsilon_0>0$. As in
Lemma~\ref{lem:equivariantlink} take $D_-$ above the truncation
threshold and strictly larger than $\max b$, then choose $D$
and finally $\beta$. We take $R=t e^\beta$ above the moduli of
the critical values on both coefficient paths.
Lemma~\ref{lem:uppercut} puts every cut at $\varepsilon_0$ on the
vertical face, away from the rounding. Indeed there
\[
   \Phi=\tfrac12\rho^2b^2<A_-=\tfrac12\beta^2D_-^2 .
\]
Its angle stays just above the marked page. The cut chains
therefore give relative transport in the ribbon complement.

At $s=0$ cap their boundaries in this positive angular interval
to $P_\delta$ in \eqref{eq:relativejunction}, by horizontal
transport on the outer circle and, if necessary, along its outer
fibre collar. Take the horizontal level large enough to contain
this compact cap. The cap lies in the right half-plane for $q$
a sufficiently small fixed positive multiple of $R$. There we
can undo the displacement on the truncation and attach the
unshifted tail. Thus the incoming class is $J_*^{-1}[C_P]$,
with its given orientation.

\smallskip
\noindent\emph{Carrying the boundary to the cotangent bundle.}
At $s=1$ we can now reduce $\varepsilon$ at fixed $\beta$ by
Lemma~\ref{lem:uppercut}. We explain why it suffices to know the
Liouville flow near the core.

Let $H=f_1^{-1}(1)$. At $\varepsilon=0$ the cut is on the
core $H\cap\Lambda_\Phi$. As in Lemma~\ref{lem:equivariantlink},
decrease the coefficient $k$ of the added base area from $K$
to zero. The Liouville field for each $0\le k\le K$ is transverse there to the source section $|f_1|=1$ and reaches the outer section $\Phi=A$ transversely \cite[U.6--U.9, U.26 and U.31]{FHSZ}. Its first-hit map extends across the core to a local diffeomorphism between the two sections. It is injective in a common neighbourhood of the compact family of cores. If injectivity failed in every such neighbourhood, colliding pairs approaching the core would have distinct limiting points contradicting core injectivity, or the same limit contradicting local invertibility.

Decrease $\varepsilon>0$ until every cut lies in this neighbourhood. Its base angle makes it disjoint from the core.

Attach the outward flow strips to the other section. At $K$ these strips implement exactly the strict change of carrier of Lemma~\ref{lem:equivariantlink}. For all $k$ their outer boundaries miss the fixed outer core.

They also miss one sufficiently shrunk full ribbon throughout. Indeed the images of the finite negative intrinsic contractions form nested compact sets in the parameter-boundary product with intersection the family of cores. Our compact family of outer boundaries is disjoint from that intersection. The strips give relative transport through the whole-ribbon deformation.

\smallskip
\noindent\emph{The sign of the push.}
At $k=0$ the Liouville field in the homogeneous shell is $u\partial_u$ at fixed angle. The final displacement is $\varepsilon\,dH(p)$ with $H(p)=\sqrt{2\phi_\infty^*(p)}$ by Legendre duality and homogeneity.

To pass to a Euclidean unit section, deform $H$ to the dual norm by their convex interpolation $H_l$. For nonzero $p$ we have $\langle p,dH_l(p)\rangle=H_l(p)>0$.

At least one generator of the smallest cone containing $p$ therefore has positive pairing with the displacement. Take $\varepsilon$ small enough that no ray increment reaches a full angular period. The displaced point misses all the pieces of the stop over this momentum. Thus the relative class on the Euclidean section is its positive Reeb push. Projection of each prism from the normal parameter space preserves all multiplicities, also in dimension one.
\end{proof}

\subsection{A disk for an ample line bundle}\label{sec:polytopedisk}
We have reached the middle picture of Figure~\ref{fig:interval}.
To round the corners over the faces of $P$, describe the base point
as a function of the momentum. At large momentum in direction
$\nu$ the base point should approach the face where $\nu$ is
maximized. A logarithmic barrier keeps the maximizer inside $P$
at every finite momentum.

In integral angle coordinates use the reflected momentum $y$ introduced above, a Euclidean norm to identify dual spaces, and primitive $-y\,dm$. A positive push at infinity moves $m$ to $m-\varepsilon\nu$, $\nu=y/|y|$. Let $P=\{l_i(m)\ge0\}$ with one defining affine function for each facet, and put
\[
      b_P(m)=c-\sum_i\log l_i(m)\ge1,\qquad
      g(y)=\sup_{m\in P^\circ}\{\langle m,y\rangle-b_P(m)\}.
\]
There is a unique maximizer $m=dg(y)$ for every $y$, since the barrier diverges at the boundary and its Hessian is positive definite. The inverse is $y=db_P(m)$. This defines an exact embedded disk, a graph over momentum even after its base is projected to the torus. We describe a cylindrical representative $B_P$ of its positive completion and determine both its geometric class and its class under microlocalization.

For $y=r\nu$ and $m=dg(y)$, every $z\in P$ satisfies
\[
             \langle y,z-m\rangle=\sum_i(1-l_i(z)/l_i(m))
                              \le \#\{\text{facets}\}.
\]
Testing at a fixed interior point also bounds $1/l_i(m)$ by $C(1+r)$ for all $i$, so $b_P(m)=O(1+\log(1+r))$. If $h_P$ denotes the support function, $g(r\nu)/r$ converges uniformly to $h_P(\nu)$ and every limiting $m$ lies on the face exposed by $\nu$.

\smallskip
\noindent\emph{Making the disk cylindrical.}
Along each ray we replace $g$ at infinity by a function linear
in the radius. Its differential will then be independent of the
radius. Let $\chi$ be a smooth nondecreasing cutoff, zero before one and one after two. At a large radius $B$ set
\[
        g_B(r\nu)=(1-\chi(r/B))g(r\nu)
                         +\chi(r/B)\,r g(B\nu)/B .
\]
Subtract $\varepsilon r$ from $g_B$ with an inner cutoff,
zero near the origin and one well before this large annulus.
The graph of the differential of the resulting function is
our disk $B_P$. It is exactly conical past $2B$ by homogeneity.

On $B\le r\le2B$, the extra radial derivative from $\chi$ is $o(1)$ by the uniform support-function limit. Replacing $dg(B\nu)$ by the derivative of $r g(B\nu)/B$ changes its radial component by $-b_P(dg(B\nu))/B=o(1)$. Thus all accumulation points of the undisplaced ends are in the exposed face, by convexity also in the interpolation region. For small fixed $\varepsilon>0$ their displaced limiting links miss the fan stop by the last argument of Lemma~\ref{lem:positivepush}. Take $B$ large enough for actual disjointness.

\smallskip
\noindent\emph{Recovering the normal cycle.}
Decrease the coefficient of the barrier to zero. We need a
parametrization which still distinguishes different normals at
a corner when the barrier disappears. On the angle cover keep $w=m+y^\sharp$ fixed and minimize
\[
                 \tfrac12|w-m|^2+\lambda b_P(m)
\]
over $P$ for $0<\lambda\le1$. The critical point equation is
$y=\lambda\,db_P(m)$. At $\lambda=0$ use nearest-point projection.
Then $w-m$ is an outward normal, and every pair consisting of a
point and an outward normal occurs in this way.

The minimizer is continuous down to zero by testing the minimum against each fixed interior point and using $b_P\ge1$. The preceding inequality gives $\langle y,z-m\rangle\le \lambda\,\#\{\text{facets}\}$ on all these graphs. On a large $w$-sphere all ends are therefore uniformly close to the normal relation.

Displace them by $-\varepsilon\nu$ and clamp large momenta radially to a common boundary section. The prism on a single large $w$-ball has side in the stop complement. The same is true while conifying the smooth terminal graph by the interpolation above, now parametrizing by momentum.

At $\lambda=1$ the coordinate change preserves orientation since $I+D^2g$ is positive. Choose any grading of the disk, which is contractible, and
use its induced orientation. The prism gives
\[
            \ell_{Q_\infty}(B_P)=\pm [C_P^+]\quad\text{in }H_\infty .
\]
Together with Lemma~\ref{lem:positivepush} this is the cycle
calculation in Proposition~\ref{prop:comparison}.

\subsection{The stalks of the polytope disk}\label{sec:stalkcalculation}
For the interval in Figure~\ref{fig:interval} it mattered that
over zero only the interior lift contributed. For a general
polytope the function we want, up to one sign, is
\[
 q\longmapsto\#\{m\in P^\circ:\ \pi(m)=q\},
 \qquad \pi:M_{\mathbb R}\longrightarrow M_{\mathbb R}/M .
\]
We compute it as a stalk Euler characteristic. To see why this
suffices, first allow sheaves constructible for a triangulation
refining the faces. An open simplex contributes its indicator
function, and filtration by the simplices recovers the class of
a sheaf from the Euler characteristics of its stalks. At the end
we return to the fan stop.

\begin{lemma}\label{lem:stalkprobe}
For any grading of the disk $B_P$,
\[
 [\mu_{\rm FZ}^{-1}B_P]=\pm[\kappa\mathcal O(P)]
             \quad\text{in } K_0(\mathrm{Sh}_{\Lambda_-}(T_{\rm ang})^c).
\]
\end{lemma}

\begin{proof}
For the stalk computation use the same subsets of the
cotangent bundle with the primitive $+y\,dm$ of
\cite{GPSmicro}. Reversing the primitive reverses boundary
motion and the order of inputs in the disks defining the
operations. Thus it reverses the category. We keep the
vertically polarized decorations, so the opposite equivalence of
\cite[Theorem~1.1 and Remark~1.2]{GPSmicro} gives our covariant
convention.

\smallskip
\noindent\emph{The additional stop.} Make a finite affine triangulation $\mathcal S$ of the angle torus refining all projected faces of $P$ and all annihilator subtori. For instance take the periodic hyperplanes $\langle m,v\rangle\in\mathbb Z$ of the rays, add a fine periodic coordinate grid to embed local stars, and barycentrically subdivide on the cover. The whole conormal stop of $\mathcal S$ contains the fan stop.

The small displaced normal link also misses this larger stop. Otherwise a segment of length $\varepsilon$ in direction $\nu$ from a face of $P$ to a simplex on the cover would be perpendicular to both affine hulls. Its length would be the distance between them. Only finitely many lifted simplices meet a fixed neighbourhood of $P$, so we may choose $\varepsilon$ smaller than every strictly positive such distance. The uniform estimates above allow $B$ large enough to avoid this stop on the actual cylindrical disk.

\smallskip
\noindent\emph{Wrapping back towards the normal cycle.}
With the primitive $+y\,dm$ the positive motion now decreases
the displacement. Let $\varepsilon$ tend to zero and the radius
$B=B(\varepsilon)$ tend to infinity. To check the direction,
write the support function of the end as
\[
  k_\varepsilon(\nu)=\frac{g(B\nu)}{B}-\varepsilon,\qquad
  \frac{\partial}{\partial B}\frac{g(B\nu)}{B}
                 =\frac{b_P(dg(B\nu))}{B^2}>0 .
\]
Choosing $B$ decreasing as a function of $\varepsilon$ gives
$\partial_\varepsilon k_\varepsilon<0$, as required. Take
$B(\varepsilon)$ large enough on successive compact intervals
that the end avoids the triangulation stop throughout. The
links approach the undisplaced normal relation uniformly and
hence leave every compact subset of the stop complement. This
wrapping is cofinal by \cite[Lemma~5.1]{GPSmicro}.

\smallskip
\noindent\emph{Testing a stalk.} For a point $q$ in the relative interior of a simplex take a rounded outward conormal to a small ball at $q$. In a flat chart use the graph $m=q+\delta d\rho(y)$, with $\rho$ radial convex and equal to $|y|$ plus a constant at infinity, and take the grading of the cotangent fibre. Its boundary avoids the triangulation stop for sufficiently small $\delta$ by the same distance argument.

Pairing with this test brane in the second slot computes stalk Euler characteristic. Indeed on the open-star generators the Euler number is one when the star contains $q$ and zero otherwise by \cite[\S5.7, especially Lemma~5.21, and Theorem~5.34]{GPSmicro}. The open stars generate, so this determines the pairing on
the whole Grothendieck group.

The moving links of the cofinal wrapping eventually miss the fixed test end throughout, so continuation stabilizes and the Euler number is the signed intersection with a sufficiently far wrapped disk. The prisms of the preceding subsection permit its replacement for this intersection by the undisplaced outward normal cycle. In fact the test end is disjoint from the raw normal link, a compact subset of the triangulation stop. For small $\varepsilon$ and then large conification radii all link traces miss that test end throughout the interpolation, including removal of the displacement. Interior perturbations do not change the intersection number.

\smallskip
\noindent\emph{Why the boundary contributes zero.}
Sum over the finitely many relevant lifts of $q$. At an
exterior lift take the radius $\delta$ smaller than the distance
to $P$. At an interior lift shrink the ball to obtain the single
transverse intersection of the cotangent fibre with the open
zero section.

At a boundary lift, again denoted by $q$, we slide the test
centre out of $P$ as in the interval example. Choose $z\in P^\circ$,
put $v=q-z$ and move the centre to $q+uv$ for small $u\ge0$.
We need only check that the two ends never meet. Such a meeting
would give an outward unit normal $\nu$ to $P$ at
\[
                        m=q+uv+\delta\nu .
\]
Every face meeting a sufficiently small neighbourhood of $q$
contains $q$. Hence $\langle\nu,m-q\rangle=0$. On the other hand,
$z$ is interior, so $\langle\nu,v\rangle>0$ and
\[
      \langle\nu,m-q\rangle=u\langle\nu,v\rangle+\delta>0 .
\]
Thus the intersection number stays fixed. Once the centre is
outside, shrink the ball below its distance to $P$. The
intersection is then empty.

\smallskip
\noindent\emph{The class of the sheaf.}
All interior intersections have the same sign. Indeed on the
angle cover the open zero-section piece of the normal cycle
carries one orientation throughout $P^\circ$, and the test fibres
are translates with the same grading. Thus the stalk Euler
function, up to one sign for this disk, counts the interior lifts.
For the inclusion $j$ of $P^\circ$ in the angle cover, the stalk Euler function of $\pi_!j_!\omega_{P^\circ}$
is the same count multiplied by $(-1)^n$. The two classes
therefore agree up to sign in the triangulation category.

The sheaf $\pi_!j_!\omega_{P^\circ}=\kappa\mathcal O(P)$ already
has microsupport in $\Lambda_-$. Forgetting the additional stops
takes the disk to itself and on sheaves is left adjoint to
the fully faithful inclusion of the category with microsupport
in $\Lambda_-$ \cite[Proposition~1.3]{GPSmicro}. The adjoint
therefore returns this same sheaf, giving the asserted equality
up to sign.
\end{proof}

\smallskip
\noindent\emph{Common choices for the generators.}
For the basis and the extra bundle in
Proposition~\ref{prop:comparison} take a single triangulation
refining all projected faces. The list is finite, so we may
choose the displacements simultaneously, then $D_-,D$ and
$\beta$. Take $L'\ge A_-$ above the regular-page thresholds
for both paths and $L$ beyond all disk traces before fixing
the common coefficient $\kappa$ of the added base area. At $*$ reduce the page level to $A_-$
through its regular collar. Singular interior fibres on the real
coefficient path leave the boundary regular. Hence the two maps
in \eqref{eq:raymarking} are fixed throughout the comparison.
This completes the proof of Proposition~\ref{prop:comparison}.

\newpage
\subsection{From the generators back to a single thimble}\label{sec:markedtheorem}
Return to the first row of the table in
Section~\ref{sec:twocomputations}. If $D$ is the preferred
thimble at $s$, equation~\eqref{eq:raymarking} gives
\[
              [V(D)]=\epsilon\, I_a J_a c_a([D]).
\]
It remains to identify the cycle on the right and to check that
its period singles out the column labelled by $s$.

\smallskip
\noindent\emph{The thimble class.}
For the uncut Laurent polynomial $W_a$, adding base area does not change its fibre connection. An interpolation of positive Legendre metrics on the compact part transports its collapsing cap and finite regular segments in a compact cobordism, so it defines the same relative class. The bend of the preferred ray towards the positive comparison page can be taken above the threshold in \eqref{eq:relativejunction}, using our small initial phase and its lift. Thus $J_a c_a$ of this disk is its usual rightward thimble.

\smallskip
\noindent\emph{The individual column.}
The small toric mirror period comparison takes this cycle to the asymptotic column of its own critical point, up to orientation \cite[\S6.2]{FZ}, \cite[proof of Theorem~6.4]{GI}, \cite[\S4.3.1]{Iri}, \cite[Theorem~7.5]{GHIKLS}.

More precisely the integrals with the Brieskorn insertions give a vector solution on a sector of opening greater than $\pi$, with the leading evaluation at the given Morse point \cite[Proposition~6.18]{IriGlobal}. In the convention $e^{F/z}$ there, replace $z$ by $-z$ and the phase by $\varphi+\pi$ with the corresponding half-turn lift to obtain our $e^{-W/z}$ convention. Sectorial uniqueness identifies the full column. A leading term on a single ray would permit exponentially small additions. Thus $[V(D)]=\pm b_s$.
The common sign in~\eqref{eq:raymarking} is harmless here since
Proposition~\ref{prop:markreduction} allows either sign on
each thimble. We have used the period calculation only at $a$.

\begin{proof}[Completion of the proof of Theorem~\ref{thm:maincombined}]
For a point take the structure sheaf. In positive dimension fix the
initial phase of Section~\ref{sec:markedpaths}. By \eqref{eq:raymarking}
and the period computation, $V$ satisfies the hypothesis of
Proposition~\ref{prop:markreduction}. Transport it back to obtain
$V_0:\mathcal C_0^{\mathrm{op}}\to\mathrm{Perf}(X)$. With $b_s$ the
integral basis of Proposition~\ref{thm:main} we now have
\[
 \begin{aligned}
 (f_{g^{-1}})^*D_XU(D_s)&\simeq D_XU(D_{gs}),\\
 [V_0(D_s)]&=\epsilon_s b_s,\qquad \epsilon_s\in\{1,-1\}.
 \end{aligned}
\]
The first line follows from Theorem~\ref{thm:coherentcollection} and
naturality of duality. The opposite category gives exactly the required
decreasing order of heights. Both functors have the same source, so
$V_0(D_XU)^{-1}$ is an autoequivalence of $\mathrm{Perf}(X)$.
Proposition~\ref{prop:ordinarymarking} now gives
\[
       (f_{g^{-1}})^*V_0(D_s)\simeq V_0(D_{gs}),\qquad
       \epsilon_{gs}=\epsilon_s .
\]
Shift each negative orbit by one. This gives the individual classes
$b_s$ and preserves fullness and the orthogonality at equal values.
The $m$ objects over one value therefore generate $\mathrm{Perf}(\C)^m$.
Proposition~\ref{prop:blocktransport} supplies the collection for
each other lifted admissible phase by mutation of whole blocks.
\end{proof}

The two equivalences need not have the same image on a disk.
What allows us to use both is that they act on the same source.
The first determines the permutation, the second the individual
classes.

\clearpage
\section{The four classes on the square}\label{sec:squareclasses}

Which of the two fixed terms in the opening collection belongs
to the point $(1,1)$? To answer this we must specify the phase
and the integral framing. We can do the calculation on the two
projective lines separately. In particular it gives an independent
way to distinguish the two columns with the same exponential.

Put $q=t^2$ on each factor, $t>0$, and use real divisor logarithms.
The mirror of one factor is $t(x+x^{-1})$. The change of variable
$\xi=tx$ gives $\xi+q/\xi$ and preserves the oriented positive real axis.
For the hyperplane class $h$ the relation $h\star h=t^2$ gives
\[
       e_\pm=\tfrac12(1\pm h/t),\qquad u_\pm=\pm2t .
\]
The signs on the subscripts refer to the critical points $x=\pm1$.
We use the lifts $\varphi=-\pi/4$ and $\varphi=\pi/4$ with no full
turn of the logarithm of $z$. In each calculation we choose the
signs of the normalized columns to give positive rank.

\subsection*{One factor}
At $t=1$ the column for $+2$ is subdominant on the positive real
axis. Its line is the Gamma line of $\mathcal O$ by Gamma
conjecture I for projective space
\cite[Proposition~3.3.1 and Theorem~5.0.1]{GGI}. Indeed the two
sectors both contain that axis, and the space of solutions with
growth bounded by a power of $z$ after multiplication by $e^{2/z}$
there is one-dimensional. Moving $t$ along the positive real axis
preserves the order for either of the two phases. Flat transport
in the divisor coordinate therefore gives the same label at small
$t$ \cite[Proposition~2.5.1]{GGI}. Equivalently this is the
positive real thimble used to normalize $I_c$ in
Proposition~\ref{prop:cycleduality}. The class is primitive and
has positive rank, hence $b_+=[\mathcal O]$.

Write $b_-$ in rank and degree coordinates as $(r,d)$. On
$\mathbb P^1$ the Euler form is
\[
           \chi((r,d),(r',d'))=rr'+rd'-dr'.
\]
The two columns are semiorthonormal in decreasing order of
$\operatorname{Im}(e^{-i\varphi}u)$
\cite[Proposition~2.6.4, Remark~2.6.5 and Lemma~3.4.6]{GGI}.
Thus $r^2=1$, so that the sign convention is possible and gives
$r=1$. The vanishing backward pairing now determines the degree
on each side of the real direction.
\[
\begin{array}{ccll}
 \varphi & \text{order}&\text{backward pairing}&b_-\\ \midrule
 -\pi/4 & (+,-)& \chi(b_-,b_+)=1-d=0 & [\mathcal O(1)]\\
  \pi/4 & (-,+)& \chi(b_+,b_-)=1+d=0 & [\mathcal O(-1)] .
\end{array}
\]
One can read the crossing of Section~\ref{sec:markedpaths}
directly from this table. The critical point at $2t$ is in front
and its ray survives. The Euler sequence on the projective line
gives
\[
         [\mathcal O(-1)]=2[\mathcal O]-[\mathcal O(1)] .
\]
Since $\chi(\mathcal O,\mathcal O(1))=2$, this is the mutation
formula for the rear point, with the sign chosen to give rank one.
The change of degree occurs at a wall of phases even though the
critical points have stayed fixed.

\newpage
\subsection*{Two factors}
At the split divisor parameter the quantum algebra is the tensor
product, with $h_i\star h_i=t^2$ in the two factors. The normalized
solutions are tensor products as well. To see the normalization,
the two divisor equations act on their respective factors, and
the classical divisor exponential splits. After removing it the
constant Novikov coefficient is the identity. The divisor equations
determine every other coefficient recursively. At bidegree $(a,b)$
with $a+b>0$ the operator for $H=h_1+h_2$ is
$z(a+b)I+\operatorname{ad}(H\cup)$, invertible by nilpotence of
the commutator. Thus the descendant solution is the tensor product.
The grading and first Chern class operators add, and the Gamma
class and Chern character multiply. Finally on a common sector of
opening greater than $\pi$ the tensor of the two columns has
leading vector the normalized tensor idempotent after removal of
the summed exponential. Uniqueness identifies the individual
column even when the sum is zero.

Write $\mathcal O(a,b)$ for its class in the table. The rows are
in the order for the negative phase. Each idempotent is
$e_{\operatorname{sgn}x}\otimes e_{\operatorname{sgn}y}$.
\begin{center}
\begin{tabular}{@{}cccc@{}}
\toprule
$(x,y)$ & Euler value & $\varphi=-\pi/4$ & $\varphi=\pi/4$\\
\midrule
$( 1, 1)$ & $4t$ & $\mathcal O$ & $\mathcal O$\\
$(-1, 1)$ & $0$ & $\mathcal O(1,0)$ & $\mathcal O(-1,0)$\\
$( 1,-1)$ & $0$ & $\mathcal O(0,1)$ & $\mathcal O(0,-1)$\\
$(-1,-1)$ & $-4t$ & $\mathcal O(1,1)$ & $\mathcal O(-1,-1)$\\
\bottomrule
\end{tabular}
\end{center}
For the positive phase read the rows upwards. Each column of
bundles in its indicated order is a full exceptional collection,
by taking external products of the corresponding full pair on
$\mathbb P^1$. In the first column we have recovered the four
bundles with which we began. The two entries in the middle have
the same exponential factor $1$. Their leading vectors are
proportional to $e_-\otimes e_+$ and $e_+\otimes e_-$ respectively.
The factor exchange interchanges these two vectors, just as it
interchanges the two bundles. At the negative phase, for example,
\[
 \chi(\mathcal O(1,0),b_{(-1,1)})=1,\qquad
 \chi(\mathcal O(1,0),b_{(1,-1)})=0 .
\]
The second equality comes from the vanishing with which we began.

\clearpage
\pdfbookmark[0]{Further results (Sections \ref{sec:example}--\ref{sec:hodgeatoms})}{furtherresults}
\begin{center}
{\large\scshape Further results}\\[5pt]
\end{center}
On the square the symmetric mirror is Morse, the critical points
over each value form a single orbit under the full fan group, and
all four classes are represented by line bundles. Which of these
properties persist?

\smallskip
\noindent\emph{Critical points and their orbits.}
For the centrally symmetric del Pezzo varieties the ray potential
is again Morse. On the fourfold studied by Ostrover and Tyomkin
three degenerate critical points must first split
(Section~\ref{sec:example}). The product construction of
Section~\ref{sec:products} leads to a different phenomenon.
On the ninth power of the degree-six del Pezzo surface, two
orbits of different sizes have the same Euler value
(Section~\ref{sec:surfaces}).

\smallskip
\noindent\emph{From classes to objects.}
When does a class determine an exceptional complex up to even shift?
Section~\ref{sec:surfaces} treats del Pezzo surfaces.
Section~\ref{sec:fieldmodels} asks over which fields the individual
objects can be defined and how the collection descends to a form of
the variety.

\smallskip
\noindent\emph{Variation of the spectrum.}
Section~\ref{sec:hodgeatoms} asks which Euler values can be
exchanged by continuation. Already for $\mathbb P^1$ the two values
$\pm2\sqrt q$ can be labelled separately on the logarithmic cover
and are exchanged by monodromy on the multiplicative base.

\section{Critical points in symmetric ray families}\label{sec:example}

\subsection{The centrally symmetric del Pezzo varieties}
Let $m=2d+1\ge3$. In $\Z^m/\Z(1,\ldots,1)$ write $v_i$ for the image of the $i$th coordinate vector. The fan on the faces of $\mathrm{conv}(\pm v_i)$ defines the centrally symmetric del Pezzo variety of dimension $2d$. Its mirror torus is $\prod_i y_i=1$ and its ray function is $\sum_i(y_i+y_i^{-1})$. The full fan group $S_m\times C_2$ permutes the $y_i$ and inverts them simultaneously. Indeed a ray permutation induced by a lattice map respects the antipodal pairs. The unique relation among the $v_i$ forces a common choice of sign. Conversely every permutation and either common sign preserves the polytope. The small monotone quantum algebra in this family is semisimple by Maydanskiy and Mirabelli \cite{MM}. We calculate the action on its primitive factors.

\begin{proposition}
Every critical point of this ray function is Morse. It is determined by a set of $k>m/2$ coordinates taking a majority value $r$, with the others equal to $-1/r$, where
\[
             r^{2k-m}=(-1)^{m-k}.
\]
Its critical value is $(2k-m)(r+r^{-1})$. Its stabilizer is $S_k\times S_{m-k}$ inside the permutation subgroup, with a further factor $C_2$ precisely when $r=\pm1$.
\end{proposition}
\begin{proof}
Logarithmic differentiation subject to $\sum_i d\log y_i=0$ says that $y_i-y_i^{-1}$ is independent of $i$. Its two possible roots are $r$ and $-1/r$. A double root would be $\pm i$, whose $m$th power is different from one. Oddness of $m$ gives the unique majority even if only one root occurs. The product constraint gives the displayed equation. If $a_i=y_i+y_i^{-1}$, elimination of the last logarithmic coordinate gives a Hessian $\mathrm{diag}(a_1,\dots,a_{m-1})+a_m\mathbf1\mathbf1^t$. Its determinant is
\[
 \Big(\prod_i a_i\Big)\Big(\sum_i a_i^{-1}\Big)
       =(-1)^{m-k}(2k-m)(r+r^{-1})^{m-1}\ne0 .
\]
A permutation stabilizes the point exactly when it preserves the two coordinate classes. Inversion takes the majority value to its reciprocal, so can occur in a stabilizer exactly under the condition stated.
\end{proof}

For the degree-six del Pezzo surface there are three orbits, of sizes $1,2,3$ and values $6,-3,-2$. In dimension four there are six orbits of sizes $1,2,2,5,10,10$. The two ten-element orbits already show what is lost by reporting cardinalities alone. At value $3$ the stabilizer is $S_4$ and central inversion fixes no point in the orbit. At value $2$ the stabilizer is $(S_3\times S_2)\times C_2$ and inversion fixes all ten. Full fan-stable exceptional collections on these varieties are known \cite[\S4D]{BDM}. Identifying a chosen collection with a particular Gamma basis also requires its phase and the labeling of its members.

\subsection{The fourfold of Ostrover and Tyomkin}
The previous examples begin at a semisimple symmetric ray function. On Batyrev's fourfold $U_8$ the monotone quantum algebra already has nilpotents \cite[Proposition~B and \S5]{OT}. A single invariant ray parameter exhibits how the idempotents emerge. Write $q=x_4$. Assign weight $B\in\C^*$ to $x_2,1/x_2,q/x_2,x_2/q$, and weight one to the other six terms of the potential of \cite[\S5]{OT}. On the double cover
\[
 q=s^2,\qquad x_1=sa,\qquad x_3=d/s,\qquad x_2=sb
\]
the function becomes
\[
 W_B=s(a+a^{-1})+s^{-1}(d+d^{-1})
         +B(s+s^{-1})(b+b^{-1})+s^2+s^{-2}.
\]
The deck transformation negates all four variables. Write $I_a,I_d,J$ for inversion of $a,d,b$ individually, and $T(s,a,d,b)=(s^{-1},d,a,b)$. These maps descend and generate a group $G$ of order sixteen,
as $T$ switches $I_a$ and $I_d$. We claim that $G$ is the full
fan group.

To bound the order from above, observe that among the ten rays the four with no opposite are the exponents of $sa,s/a,d/s,1/(sd)$. The other six span a rank-two sublattice. A pair from the first four has sum in that sublattice exactly when it has sum $q$ or $q^{-1}$ in monomial notation (that is, exponent $\pm v_q$). Hence a ray symmetry preserves the partition into these two pairs, with at most eight possible actions on their members. Fixing them fixes $v_q$. In the plane spanned by the antipodal rays the remaining four rays are $\pm v_{x_2},\pm(v_{x_2}-v_q)$. Since both $v_{x_2}$ and $v_{x_2}-v_q$ must map to rays, fixing $v_q$ leaves just two choices for the image of $v_{x_2}$, namely $v_{x_2}$ and $v_q-v_{x_2}$. Indeed the other candidates $-v_{x_2}$ and $v_{x_2}-v_q$ have differences by $v_q$ outside the ray set. This gives the upper bound sixteen.

At a critical point $a^2=d^2=1$. Each point downstairs has one representative with $a=1$. Put $d=e$. The two eliminated gradient equations are smooth in their respective variables. The remaining ones give two complete lists
\begin{align}
 b=\delta=\pm1,\quad & s^4+(1+B\delta)s^3-(e+B\delta)s-1=0, \label{eq:regular}\\
 s=\pm i,\quad & b+b^{-1}=-(1+e)/B . \label{eq:exceptional}
\end{align}
Indeed the $b$-equation is $(s+s^{-1})(b-b^{-1})=0$. Substituting either possibility in the $s$-equation gives the formulas. This calculation takes place on the entire torus.

\begin{proposition}
At $B=1$ there are fifteen Morse points and three $A_3$ points. The multiplication operator $[W_1]$ on the Jacobian algebra is diagonalizable. For all $B\ne1$ sufficiently close to one there are 24 Morse points, in 13 orbits of the full fan group.
\end{proposition}
\begin{proof}
In the sign order $(e,\delta)=(+,+),(+,-),(-,+),(-,-)$ the four polynomials of \eqref{eq:regular} specialize to
\[
 (s-1)(s+1)^3,\quad (s^2-1)(s^2+1),\quad s^4+2s^3-1,\quad s^4+2s-1 .
\]
The last two have simple roots by differentiation. This gives fourteen distinct triples. At $e=1$ both exceptional points in \eqref{eq:exceptional} have $b=-1$ and were already counted. At $e=-1$ it gives four additional triples. A simple ordinary root is Morse away from $s^2=-1$, where $b=\delta$ can be eliminated. On \eqref{eq:exceptional}, if $b^2\ne1$ one eliminates $s$ first, and the remaining $b$-equation is simple.

At $e=b=1,s=-1$ the reduced function after eliminating the transverse variables has
\[
             W_1+6=(s+s^{-1}+2)^2=(s+1)^4/s^2 .
\]
The local algebra is $\C[h]/(h^3)$ with $h=s+1$. In particular $W_1$ acts there by the scalar $-6$. Tonkonog had observed the $A_3$ singularity \cite[\S4.1]{Ton}. At $e=1,b=-1,s=\pm i$, take $z=s+s^{-1}$ as a coordinate and set $y=b+b^{-1}$. Then
\[
 W_1+2=\big(z+(2+y)/2\big)^2-(b+1)^4/(4b^2).
\]
Each germ again has type $A_3$ and $W_1=-2$ in its local algebra. Thus the sum of the local lengths is $15+3\cdot3=24$ and multiplication by $[W_1]$ is scalar on each local factor.

The conditions that the four polynomials in \eqref{eq:regular} be squarefree and coprime to $s^2+1$, and that \eqref{eq:exceptional} have distinct roots with $b^2\ne1$, are open on the parameter line. At $B=11/10$ the four polynomials, up to nonzero factors, are
\[
\begin{gathered}
 (s^2-1)(10s^2+21s+10),\qquad (s^2-1)(10s^2-s+10),\\
 10s^4+21s^3-s-10,\qquad 10s^4-s^3+21s-10 .
\end{gathered}
\]
Direct Euclidean division gives the stated coprimalities, and \eqref{eq:exceptional} has $b+b^{-1}=-20/11$ or $0$. Therefore all these conditions hold on a punctured disk about one. The two lists now give sixteen and eight Morse points.

On normalized triples $(s,e,b)$ the subgroup $K=\langle I_a,I_d\rangle$ fixes each point, $J$ inverts $b$, and $T$ sends $(s,e,b)$ to $(e/s,e,eb)$. These actions give the following complete table. For instance $JT$ fixes the exceptional triples with $e=-1$ since $s^2=b^2=-1$ there.
\begin{center}\small
\begin{tabular}{@{}lrrl@{}}\toprule
Triples & Orbits & Orbit size & Stabilizer\\\midrule
$e=1,\ b=\pm1,\ s=\pm1$ &4&1&$G$\\
$e=1,\ b=\pm1,\ s\ne\pm1$ &2&2&$\langle K,J\rangle$\\
$e=-1,\ b=\pm1$ &4&2&$\langle K,J\rangle$\\
$e=-1,\ s=\pm i,\ b=\pm i$ &2&2&$\langle K,JT\rangle$\\
$e=1,\ s=\pm i$ &1&4&$K$\\\bottomrule
\end{tabular}
\end{center}
\end{proof}

For this fourfold the defining ray function has a critical algebra of length 24 for every nonzero $B$. Indeed its proper faces have linearly independent vertices, so it is nondegenerate at infinity for nonzero coefficients, and its normalized Newton volume equals the 24 maximal unimodular cones \cite[Lemma~2.8 and proof of Theorem~2.14]{RS}. Thus the surjection in Lemma~\ref{lem:quot} is an isomorphism on this slice near large radius after multiplying $W_B$ by a small positive $t$. The table gives the integral basis action in Proposition~\ref{thm:main} at the resulting fixed semisimple parameters.

There is a distinction here between a local parameter and the Euler element. At the point of value $-6$, multiplication by $W_1+6$ vanishes on all of $A=\C[h]/(h^3)$. Thus the ordinary eigenspace there has dimension three. In the proof of \cite[Corollary~6.21]{Rit}, the eigenspace is identified with the socle $\C h^2$. The conclusion about the length-zero open--closed map for the toric fibre with this critical local system still follows. The length-zero closed--open map evaluates a Jacobian class at the point \cite[Lemma~4.1]{Ton}. By the module identity \cite[\S2.6 and Appendix~A.4]{She}, every other local idempotent and the maximal ideal $(h)$ annihilate the open--closed image. Its image therefore lies in $\mathrm{Ann}_A(h)=\C h^2$. It is nonzero by \cite[Lemma~6.8(1)]{Rit}, hence equals this line and misses the local unit.

\subsection{Two quadratic fields in a form of the fourfold}
Let $L/k$ be a biquadratic extension with Galois group $H=\langle j,t\rangle$. Use $j\mapsto J$ and $t\mapsto T$ as descent data for the split fourfold. These fan automorphisms fix the identity of its dense torus, so the descended variety $Y$ is the neutral model. The subgroup $\langle J,T\rangle$ maps isomorphically to $G/K$. Restriction of the stabilizers in the table gives four fixed points, six pairs fixed by $j$, two pairs fixed by $jt$, and one free orbit. By Corollary~\ref{cor:forms}, in the category of $K_0$-correspondences,
\[
       Y\simeq k^4\times (L^{\langle j\rangle})^6
                       \times (L^{\langle jt\rangle})^2\times L .
\]
For instance, take $L=\mathbb Q(\sqrt{2},\sqrt{3})$, with $j$ negating $\sqrt{2}$ and $t$ negating $\sqrt{3}$. The field occurring six times is $\mathbb Q(\sqrt{3})$ and the one occurring twice is $\mathbb Q(\sqrt{6})$. Counting only the sizes of orbits would lose this distinction. The ranks of $K_0$ after base change to $L^{\langle j\rangle},L^{\langle t\rangle},L^{\langle jt\rangle}$ are respectively $20,14,16$, the numbers of orbits for the three subgroups.

One can check these multiplicities on line bundles. The split fourfold is entry~(115) of Prabhu--Naik's table \cite[Appendix~A]{PN}. Its full exceptional collection of Frobenius summands is stable under fan automorphisms \cite[\S4C, p.~233]{BDM}. To compute the divisor classes, order the rays as $e_1,e_2,e_3,e_4,-e_2,-e_4,-e_3-e_4,-e_1+e_4,-e_2+e_4,e_2-e_4$. For $m\in\{0,1,2,3\}^4$ take coefficients $c_r=\lfloor\langle m,r\rangle/4\rfloor$ as in \cite[\S4.1]{PN}. This yields 24 distinct classes. After each ray permutation subtract the principal divisor whose first four entries are those of the permuted vector. The numbers of fixed classes are then $16,4,8$ for $j,t,jt$, with four fixed by all of $H$. These counts recover every stabilizer multiplicity above. The two computations identify the same abstract $H$-set up to isomorphism. To identify a particular line bundle with a given idempotent one would still have to compute its Gamma column at the chosen phase.

\section{Products and permutations of factors}\label{sec:products}
\subsection{The product formula}

Even if the Euler values on $Y$ are distinct, the two labels $(s,t)$ and $(t,s)$ on $Y^2$ have the same value. A symmetry of $Y$ can force further coincidences before one takes the product. We treat both in the same construction. The quantum product formula is due to Behrend and Kaufmann \cite{Beh,Kau}. Cotti, Dubrovin and Guzzetti give the product rule for refined Dubrovin data \cite[Remark~5.4 and Proposition~5.11]{CDG}, and Gyenge studies products of quantum spectra and their formal atoms \cite[\S\S4--5]{Gye}. The action on external exceptional collections is familiar from \cite[Lemmas~3.10--3.11]{BDM}. Here we keep track of the individual objects at a prescribed parameter, including their morphisms when two different sums agree.

\begin{proposition}\label{prop:product}
Let $X=\prod_j Y_j^{m_j}$, with $Y_j$ smooth projective complex Fano varieties of even cohomology, and let $H_j$ be finite groups acting on the respective factors. Choose $H_j$-fixed semisimple parameters $\tau_j$ on convergent branches with $H_j$-compatible descendant calibrations. On $X$ take the sum of their pullbacks, with the induced continuation. Fix a lifted phase admissible for the distinct sums of Euler values. Suppose that on each $Y_j$ the normalized columns at this phase are represented by a full exceptional collection $(E_s)$ in phase order, with $gE_s\simeq E_{gs}$ for $g\in H_j$ and total orthogonality between distinct objects of equal Euler value.

Then the external products represent the individual normalized columns on $X$. They form a full exceptional collection in phase order, permuted by $\prod_j(H_j^{m_j}\rtimes S_{m_j})$. Any two distinct objects of equal total Euler value are mutually orthogonal in every degree.
\end{proposition}
\begin{proof}
The heights add under external product. If a morphism is
nonzero, its height cannot increase in any factor. This will
give the vanishing at equal sums once we have identified the
individual columns.

\smallskip
\noindent\emph{The product and the Euler values.}
Consider first $A\times B$ at $T=s\boxtimes1+1\boxtimes t$ in flat coordinates. To compute its three-point tensor, use three decomposable insertions and expand the further copies of $T$ in the big product. In a term with $k$ insertions from $A$ and $l$ from $B$, the Gromov--Witten product formula gives a cup product of the two primary classes. Each pulls back from the space of curves retaining the first three markings and the extra markings of its own factor, by the flat-unit axiom. The map
\[
  \overline M_{0,3+k+l}\longrightarrow
  \overline M_{0,3+k}\times\overline M_{0,3+l}
\]
is proper and birational. Indeed the first three markings identify two general smooth rational curves uniquely, after which the other markings can be combined. The projection formula gives the product of the two integrals, with coefficient $1/(k!\,l!)$. It follows that the entire algebra at $T$ is the tensor product of the factor algebras. Kaufmann's convergence and base-point theorems give the ambient analytic germ along this split continuation \cite[Theorem~2.2.1 and Proposition~3.3.5]{Kau}. The Euler element at $T$ is $E_A(s)\boxtimes1+1\boxtimes E_B(t)$, by the degree formula of Section~\ref{sec:lattice}. Thus the primitive idempotents tensor and their values add.

\smallskip
\noindent\emph{Normalization of the columns.} At $Q=1$ and zero parameter, the tensor of the factor fundamental solutions solves the product $z$-equation, since the grading and classical first Chern class operators add. Its factor $S$ and its conjugate $z^{\mu_{\rm gr}}Sz^{-\mu_{\rm gr}}$ are regular at infinity with value the identity. These two conditions characterize the descendant solution at zero \cite[Proposition~2.3.1 and Remark~2.3.2]{GGI}. Along $T$ the quantum connection in a factor direction acts on that factor alone, by the primary calculation. Uniqueness of flat transport therefore gives
\[
                S_{A\times B}(T,z)=S_A(s,z)\otimes S_B(t,z).
\]
Equivalently one can begin at large radius with independent Novikov variables. After removing the classical divisor exponential, the normalized small solutions have constant Novikov coefficient the identity. For the difference of two solutions agreeing in lower degrees, the coefficient in degree $d\ne0$ is killed by $z(P\cdot d)I+\operatorname{ad}(P\cup)$, where $P$ is ample. This is invertible because $P\cdot d>0$ and the commutator is nilpotent. The normalized small solutions thus agree before transport in the other split directions. Both arguments use matching divisor logarithms and continuation paths.

The Gamma class and modified Chern character are multiplicative. With the tensor choices of square roots, the calibrated section of each external product is consequently the tensor of its factor columns. The phase is admissible on each factor, as one sees by keeping all other labels fixed. On a common sector of opening greater than $\pi$, removal of the summed exponential leaves in the limit the normalized tensor idempotent. Uniqueness of the asymptotic matrix identifies each column even for a repeated sum. Iteration gives the formula on $X$.

\smallskip
\noindent\emph{The exceptional order.}
As in Section~\ref{sec:markedpaths}, write $h_\varphi(u)=\operatorname{Im}(e^{-i\varphi}u)$. The exceptional order on the coherent side is by decreasing height. A nonzero derived Hom between two external products requires a nonzero derived Hom in every coordinate by K\"unneth. In each coordinate the height can only decrease or remain fixed. Equal height forces equal value by admissibility, and then nonzero Hom forces identical labels by factor orthogonality. Thus a nonzero Hom between distinct tuples strictly decreases total height. This proves both vanishings at an equal sum. Each diagonal endomorphism complex is $\C$ in degree zero.

Exactness in each argument and factor fullness put all exterior products in the generated subcategory, including the negative powers of an exterior very ample bundle. A complex in its right orthogonal has zero hypercohomology after all sufficiently positive twists. Serre vanishing and global generation force every cohomology sheaf to vanish. The exceptional subcategory is admissible and hence full. Finally, inverse pullback and permutation of the arguments give the asserted action on the objects.
\end{proof}

For example, let $Y$ be a smooth projective toric Fano variety
of positive dimension. On each factor of $Y^m$ take the divisor parameter determined by
the same positive tuple $a$ of Section~\ref{sec:markedpaths}. The critical
values of $W_a$ are distinct, although their sums can coincide.
At the initial phase the preferred thimbles form a full
exceptional collection by the construction of
Theorem~\ref{thm:diskgeneration} applied to the uncut $W_a$ with
trivial group. Passing to the opposite category puts them in
decreasing height order. By Proposition~\ref{prop:comparison}
and Section~\ref{sec:markedtheorem}, their images under $V$
have the individual Gamma classes up to sign. Shifts give the
chosen signs. Proposition~\ref{prop:blocktransport} supplies
the factor collection at every admissible lifted phase.
At any phase admissible for the distinct sums,
Proposition~\ref{prop:product} therefore gives the individual
columns on $Y^m$ compatibly with all permutations of the factors.

\subsection{Fan symmetries of products}

As in Section~\ref{sec:reduction}, connected automorphisms
fix every exceptional object up to isomorphism. Thus we can include
internal automorphisms in the identity component at a generic small
divisor parameter. More generally, in any toric dimension the group permuting the divisor rays with a common Picard class is contained in the connected automorphism group \cite[Theorem~4.5]{Dun}. This subgroup therefore fixes each of the factor objects just constructed at a generic small divisor point. This observation concerns isomorphism classes. For canonical fan automorphisms, Corollary~\ref{prop:stabilizers} supplies the stabilizer linearization.

For $Y=\mathbb P^1$ the collection also follows directly from the projective-space Gamma theorem \cite[\S5]{GGI}, with change of phase as in \cite[Remark~4.13]{GI}. Take $q>0$ small. The two values of the mirror $x+q/x$ are $\pm2\sqrt q$. At any fixed phase each of the two exceptional objects $E_\pm$ is a line bundle up to shift. Indeed coherent sheaves on a smooth curve form a hereditary category. An indecomposable exceptional sheaf on $\mathbb P^1$ is a line bundle by splitting of vector bundles, since the torsion subsheaf splits off and a nonzero torsion sheaf has a self-extension by Serre duality. Torus inversion thus preserves each object as an isomorphism class. The full fan group of $(\mathbb P^1)^m$ consists of signed permutation matrices, since it permutes the ray pairs $\{\pm e_a\}$. It acts on the tuple labels through $S_m$. The value $2(2k-m)\sqrt q$ has $\binom{m}{k}$ labels, all in one orbit, with stabilizer $(C_2)^m\rtimes(S_k\times S_{m-k})$. For $m=2$ this recovers the exchange of the two middle terms of Section~\ref{sec:squareclasses} and their orthogonality in both directions. The corresponding surface decomposition is known \cite[Lemma~3.15]{ESS}, and the external line-bundle collections on powers of projective spaces also appear in \cite[Theorem~2.1]{Mir}. Restricting the group can split one of these orbits while leaving all its labels at the same Euler value.

To include every fan symmetry, decompose the fan into its indecomposable product factors. We recall why this decomposition is intrinsic. Partition the primitive ray vectors by the equivalence relation generated by lying in a common minimal linear dependence over $\mathbb Q$. The rational spans of the parts form a direct sum, since any dependence among a union of bases would contain a minimal one within a single part. The lattices generated by the respective rays also sum directly to $N$, since one smooth maximal cone supplies an integral basis. Every cone splits into its faces in these summands. Conversely, choose cones in the separate summands, take a relative interior point in each, and place their sum in a cone of the complete fan. The faces of this last cone in the summands contain the chosen points, hence contain the chosen cones as faces. Their product is a face of the original cone. This proves that every such product occurs. No minimal dependence crosses the factors of a fan product, so the factors just constructed are indecomposable. Each is smooth and projective Fano, as one sees by taking a fibre and restricting the anticanonical bundle. Every fan automorphism therefore permutes isomorphic factors and acts on each by a fan isomorphism. This yields exactly the group in Proposition~\ref{prop:product} when isomorphic factors are grouped together and $H_j$ is the full fan group of $Y_j$.

\begin{corollary}\label{cor:surfaceproducts}
Suppose every indecomposable fan factor of a smooth projective
toric Fano variety has dimension at most two. The parameter of
Theorem~\ref{thm:maincombined} can be chosen to be a sum of pullbacks
of fixed semisimple parameters on the factors, equal on isomorphic
factors. For every admissible lifted phase the collection can be taken
to consist of external products of exceptional sheaves, up to shifts.
The full fan group permutes its objects, and distinct objects of equal
total Euler value are mutually orthogonal in every degree.
\end{corollary}
\begin{proof}
Use the positive small ray for $\mathbb P^1$. On each toric del Pezzo factor Proposition~\ref{thm:main} supplies the fixed semisimple point and Theorem~\ref{thm:surface} below gives the required collection at every admissible phase. Choose the same point on identical factors and apply Proposition~\ref{prop:product}.
\end{proof}

\section{Exceptional sheaves at a symmetric quantum parameter}\label{sec:surfaces}

For a del Pezzo surface there is a way to recognize the individual objects of an asymptotic basis. An exceptional object on the surface has just one nonzero cohomology sheaf, and the integral class determines that sheaf. This rigidity is especially effective when two idempotents have the same Euler value. The Stokes matrix sees only their Euler pairing. On these surfaces one can recover the vanishing of the entire morphism complex.

\begin{theorem}\label{thm:surface}
Let $X$ be a smooth complex del Pezzo surface and $G$ a finite group of automorphisms. Let $\tau$ be a $G$-fixed semisimple point in the convergence
domain of Hu, Ke, Li and Su \cite[Theorem~1.4 and \S2.3]{HKLS},
with a $G$-compatible descendant calibration. For each admissible lifted phase there is a full exceptional collection of sheaves $(F_s)_{s\in S}$, indexed by the primitive idempotents at $\tau$, with the following properties.
\begin{enumerate}
\item The calibrated Gamma section of $F_s$ is the normalized asymptotic column $Y_s$ for a choice of signs on the idempotent orbits. Its labelled line determines $F_s$ up to isomorphism, and $gF_s\simeq F_{gs}$.
\item The collection is ordered by the projected Euler values. If $s\ne t$ and $u_s=u_t$, then $\mathrm{RHom}(F_s,F_t)=0$ in both directions.
\end{enumerate}
Such a fixed parameter exists for every toric del Pezzo surface and every finite group of its automorphisms.
\end{theorem}

\begin{proof}
Use the orbitwise normalization and the common continuation in $z$ of Section~\ref{sec:lattice}. Hu, Ke, Li and Su prove the ordinary Gamma conjecture II for del Pezzo surfaces \cite[Theorem~1.4 and \S2.3]{HKLS}. Applied to our labelled columns, it gives a full exceptional sequence $(A_s)$ in the required weak phase order, with $\mathfrak{s}_\tau(A_s)=c_sY_s$ for some scalars $c_s\ne0$. Only the lines of their sections enter here. To fix the scalars in our normalization, pair each section with itself using the flat bilinear pairing of \cite[\S3.4]{GGI}. The self-pairing on the left is $\chi(A_s,A_s)=1$ by Riemann--Roch \cite[Lemma~3.4.6]{GGI}. The self-pairing of $Y_s$ is the diagonal Stokes entry $1$ \cite[Proposition~2.6.4]{GGI}. It follows that $c_s^2=1$. Shifting $A_s$ by one if necessary gives the initially chosen sign for every $s$.

The classes of a full exceptional sequence generate $K_0(X)$, and its unitriangular Euler matrix makes them a basis. Riemann--Roch therefore gives injectivity of the Chern character on this lattice. Naturality of the framing and uniqueness of the asymptotic solution now give $[gA_s]=[A_{gs}]$, as in the proof of Proposition~\ref{thm:main}.

By \cite[Lemma~4.11]{Krah}, exceptional objects on $X$ with the same class differ by an even shift. Each $A_s$ has the form $F_s[n_s]$ for an exceptional sheaf $F_s$ \cite[Propositions~2.9--2.10]{KO}. Pullback by an automorphism is exact on coherent sheaves. Comparing the single nonzero cohomology sheaves in $gA_s\simeq A_{gs}[2k]$ gives
\[
               gF_s\simeq F_{gs},\qquad n_s\equiv n_{gs}\pmod 2 .
\]
Removing the shifts thus changes signs uniformly on each orbit. Shifts preserve the generated subcategory and semiorthogonality. For prescribed signs one may instead use $F_s[n_s\bmod 2]$. The integral points on each labelled line are generated by a primitive class since its Euler self-pairing is one. The sheaf representative singles out one sign because an exceptional bundle has positive rank, while an exceptional torsion sheaf is supported on a $(-1)$-curve and its first Chern class has positive anticanonical degree. Equality of classes between exceptional sheaves gives an isomorphism by the same rigidity.

For distinct $s,t$ with $u_s=u_t$ the off-diagonal Stokes entries vanish \cite[Proposition~2.6.4]{GGI}. Riemann--Roch identifies the corresponding Euler pairings with zero. In an exceptional pair of coherent sheaves on $X$, at most one forward Ext group is nonzero \cite[Corollary~2.11]{KO}. Its alternating dimension can vanish only if every such group vanishes. Backward vanishing already follows from exceptionality. The argument applies even when $s,t$ lie in different $G$-orbits.

For the final assertion let $W$ be the full fan automorphism group. Its map to $\mathrm{Aut}(X)/\mathrm{Aut}^0(X)$ is split surjective \cite[Theorem~4.5]{Dun}. The connected group acts trivially on cohomology, since each of its elements is homotopic to the identity. Lift the component image of $G$ to a subgroup of $W$ and apply Proposition~\ref{thm:main}. Its fixed parameter is therefore fixed by $G$. The stable-map construction gives the required naturality for the geometric action of $G$ itself.
\end{proof}

\subsection{Restriction to a subgroup}\label{sec:surfaceorbits}
Near $\tau$ the canonical coordinates $u_s$ remain independent even when their values at $\tau$ coincide. The group permutes the coordinates with their labels, so for a subgroup $J\subset G$ the fixed slice has one coordinate for each $J$-orbit. On a small ball the normalized sectorial solution extends as a flat matrix in the parameters \cite[Proposition~2.5.1]{GGI}. After continuation within this ball the labelled Gamma lines are the same wherever the chosen phase is admissible. By Theorem~\ref{thm:surface} the sheaves are then the same. At a generic point of the $J$-fixed slice the old equal-value blocks split into $J$-orbits. Objects whose order changes within an old block are mutually orthogonal and can be interchanged. Thus the original subcategories split by regrouping the same sheaves. A continuation across a genuine simple Stokes wall can mutate the collection \cite[\S4.6]{GGI}.

For instance, the mirror of the degree-six toric del Pezzo at equal ray coefficients has values $6t,-3t,-2t$ for a common positive scale $t$. The orbit cardinalities at these values are respectively one, two and three. Indeed in hexagonal coordinates the six monomials are $x,y,xy$ and their inverses. The point $(1,1)$ gives $6t$, the two diagonal nontrivial cube roots give $-3t$, and the three nonidentity sign pairs give $-2t$. To see that the list is exhaustive, write the logarithmic derivative equations in these coordinates as
\[
 x-x^{-1}=y-y^{-1}= (xy)^{-1}-xy .
\]
The first equality gives $x=y$ or $xy=-1$. Substitution on the diagonal gives $(x^2-1)(x^2+x+1)=0$, and substitution off it gives the two remaining sign pairs. To see nondegeneracy, the logarithmic Hessian divided by $t$ has diagonal entries $x+x^{-1}+a,\ y+y^{-1}+a$ and off-diagonal entries $a$, with $a=xy+(xy)^{-1}$. Its determinants on these three sets are $12,3,-4$, respectively. Hexagon symmetries permute the three sign pairs transitively and inversion exchanges the two cube roots. The theorem gives three blocks with these labels and total orthogonality inside each block at any sufficiently small $t>0$. Previously constructed equivariant surface collections give a geometric description of this example \cite{BDM,ESS}.

\smallskip
\noindent\emph{Two orbits at one value.}
On the $m$-th power of the degree-six surface the full fan-group orbits are indexed by the numbers $(a,b,c)$ of entries from these three surface orbits. Their sum is $m$. Permuting the factors and then choosing a label in each
factor gives
\[
  |O_{a,b,c}|=\frac{m!}{a!b!c!}\,2^b3^c,\qquad
  \frac{u_{a,b,c}}{t}=6a-3b-2c=-2m+8a-b.
\] Two different orbits can therefore have the same value only if their occupation numbers differ by a nonzero multiple of $(1,8,-9)$. The first coincidence occurs for $m=9$. A tuple from $(1,8,0)$ and one from $(0,0,9)$ both have value $-18t$. One orbit has $2304$ members and the other $19683$. Proposition~\ref{prop:product} gives vanishing in every degree between any two distinct sheaves in their union. The three orbit values $u_1,u_2,u_3$ on the surface are independent local coordinates of the fixed germ. A small generic change breaks $u_1+8u_2=9u_3$, splitting this block into two while keeping the same external sheaves at a nearby admissible parameter for the chosen phase.

\subsection{The degree-five surface and its three atoms}\label{sec:quintic}
The quintic del Pezzo surface $X$ is the blow-up of the plane at four points in general position. Its five conic pencils give a faithful action of $\mathrm{Aut}(X)=S_5$ on a set of geometric objects. Write $h_1,\ldots,h_5$ for their fibre classes. Four of these are $H-E_i$, and the fifth is $2H-\sum_i E_i$ in the usual blow-up basis. Each has square zero, and two different ones meet once. Their Gram matrix is invertible, so $H^2(X,\C)$ is the five-letter permutation representation. The primitive part $c_1^\perp$ is its standard four-dimensional summand.

On this surface an explicit equivariant atomic decomposition is known \cite[Lemma~3.15 and Proposition~5.3]{ESS}, with an earlier collection on $\overline M_{0,5}$ in \cite[Example~1.3]{CT}. Castravet and Tevelev explicitly associate the two simple eigenvalues to the structure sheaf and a rank-two bundle, and the eigenvalue $-3$ to five line bundles \cite[Introduction]{CT}. Their comparison motivates the question of recognizing the equivariant components of the calibrated collection at each phase. The standard geometric decomposition is generated by a rank-two exceptional bundle, the five line bundles $\mathcal O(-h_i)$, and the structure sheaf. Each singleton generates a copy of the derived category of a point. The five line bundles generate a sum of five such categories with the transitive $S_5$-action. Here the word \emph{atom} refers to these equivariant admissible components, taken up to the whole-block mutations of \cite{ESS}. We can recognize them using only the asymptotic columns and the phase order.

\begin{proposition}\label{prop:quintic}
At the small divisor parameter $(\log t)c_1(X)$ for sufficiently small $t>0$, the primitive idempotents have three Euler values. Two are singletons with values $5t(1\pm\sqrt5)/2$. The five at $-3t$ form the $S_5$-set of conic pencils. At every admissible lifted phase the three subcategories generated by the exceptional sheaves of Theorem~\ref{thm:surface} give the above atomic decomposition up to $S_5$-equivariant whole-block mutations. Stabilizers act with trivial multiplier on the simple generators of these components.
\end{proposition}

\begin{proof}
The divisor equation weights a curve of class $\beta$ by $t^{c_1\cdot\beta}$. In the product of classes of half-degrees $i,j$, the coefficient in half-degree $l$ has weight $t^{i+j-l}$. Multiplying $H^{2i}$ by $t^i$ therefore identifies the small algebra at $t$ with that at $1$, and takes the Euler element to $tc_1$. The isomorphism commutes with $S_5$. Small positive $t$ lies in the large-radius convergence domain \cite[Remark~2.1]{HKLS}.

At $t=1$ Bayer and Manin compute multiplication by $c_1$ \cite[Table~3.5.3 and Proposition~3.5.4]{BM}. On the span of $1,c_1,[\mathrm{pt}]$ its characteristic polynomial is
\[
                    (\lambda+3)(\lambda^2-5\lambda-25);
\]
on $c_1^\perp$ the operator is $-3$. It is diagonalizable, so its three spectral projections split the algebra into ideals. The only issue is the radical of the five-dimensional ideal $A$ at $-3$. As a representation, $A$ consists of its unit line and the faithful standard summand $V$. The radical is invariant and cannot contain the unit. If nonzero, it must be $V$, and its square must be zero by nilpotence and irreducibility. The Frobenius pairing restricts nondegenerately to $A$ since distinct factors are orthogonal. A square-zero $V$ would be totally isotropic, which is impossible for a four-dimensional subspace of a five-dimensional nondegenerate space. All seven factors are consequently fields. Semisimplicity also occurs in Sanda's Floer-theoretic calculation \cite[\S6.2]{Sanda}. Smith gives the full ring independently \cite[\S4.3]{Smith}.

In $A$ there is one orbit of primitive idempotents, since its invariant subspace has dimension one. Its faithful action on five letters is the usual one up to isomorphism, since all automorphisms of $S_5$ are inner. The stabilizer $S_4$ is self-normalizing, so there is a unique equivariant bijection of this orbit with the conic pencils. This identifies labels before making any choice of mutation.

By Theorem~\ref{thm:surface} the sheaves form a full three-block collection of type $\{1,1,5\}$. All are bundles by \cite[Corollary~3.4]{KN}. The table of Karpov and Nogin \cite[\S5.7, row (4)]{KN} gives precisely one orbit of such collections under block mutations and simultaneous line-bundle twists, with arbitrary reorderings inside blocks. Starting with the displayed geometric collection, perform the mutations first and leave the common twist by $L$ until the end. Mutations through invariant admissible components give equivariant equivalences on the components by the natural projection functors \cite[Remark~3.23 and Lemma~3.24]{ESS}. Passing to the usual sheaf representatives only shifts generators. A singleton generator $B$ just before the twist and its image $B\otimes L$ in the collection of Theorem~\ref{thm:surface} are both fixed by $S_5$. Indeed the only exceptional generators of the category of a point are shifts of one another, and pullback preserves sheaves. Taking determinants gives
\[
                 \operatorname{rk}(B)(g^*L-L)=0
                        \qquad\text{in }\operatorname{Pic}(X).
\]
The Picard group is torsion-free. Its invariant line is generated integrally by $K_X$, which is primitive in the blow-up basis. Thus $L$ is a power of $\omega_X$. The helix rotation of a three-block collection moves the first block to the end with an anticanonical twist \cite[\S5.6]{KN}. Three rotations implement the simultaneous twist, so a further block mutation word absorbs $L$.

Finally the standard components have zero stabilizer multiplier by \cite[Proposition~5.3]{ESS}. This means that the projective action on a chosen generator can be made linear for its stabilizer, $S_5$ for a singleton and $S_4$ for a member of the five-block. Equivariant equivalences carry these structures through the mutations.
\end{proof}

A phase and a calibration specify the individual sheaves in Theorem~\ref{thm:surface}. Proposition~\ref{prop:quintic} identifies the equivariant mutation class of the resulting decomposition. Identifying its five sheaves with the five displayed line bundles at a prescribed phase would additionally require the corresponding five integral classes in the blow-up basis.

\subsection{A boundary of the fixed-locus theorem}\label{sec:weyl}
The existence assertion for toric varieties has a sharp boundary among del Pezzo surfaces with invariant Picard rank one. In low degrees an entire ideal of nilpotents survives all symmetry-preserving deformations. We use the usual logarithmic divisor coordinates on the branch from large radius.

\begin{proposition}\label{prop:cutoff}
Let $X$ be a smooth complex del Pezzo surface with a finite automorphism group $G$ acting with $\operatorname{rk}\operatorname{Pic}(X)^G=1$. Its logarithmic fixed locus meets the semisimple locus on the large-radius branch if and only if $d=K_X^2\ge5$. In degrees $d\le4$ write $r=9-d$ and $V=K_X^\perp\subset H^2(X,\C)$. Throughout the convergent fixed germ the quantum algebra has an ideal
\[
                 I=V\oplus\C\gamma,\qquad I^2=\C\gamma,\qquad I^3=0 .
\]
Generically on the component containing the small positive anticanonical ray, the algebra is a product of $\C$ and a local Frobenius algebra of length $r+2$ with maximal ideal $I$.
\end{proposition}

The cutoff at the monotone small parameter is known \cite[\S1.2]{Kaw}. Bayer and Manin describe the low-degree algebra at that parameter and compute the scalar action of the invariant classes also with point insertions \cite[Corollary~3.3.2 and Proposition~3.5.5]{BM}. We give the deduction for the entire fixed germ because it explains which deformations preserve the obstruction. Elagin, Schneider and Shinder discuss the corresponding change in the number of surface atoms \cite[Remark~1.6]{ESS}. For a cubic, Cavenaghi, Katzarkov and Kontsevich describe the two generic Euler values on this fixed locus \cite[Example~2.14]{CKK}.

\begin{proof}
In degree five Proposition~\ref{prop:quintic} works for the full automorphism group. In degrees at least six every smooth complex del Pezzo surface is toric, including both surfaces of degree eight. Theorem~\ref{thm:surface} supplies the positive assertion.

For $d\le4$ the condition on divisors gives a fixed parameter in the span $T$ of $1,c_1,[\mathrm{pt}]$. The entire Weyl group $W$ of the root lattice $K_X^\perp$ acts on the quantum algebra there. Indeed the point correlators are invariant under Weyl relabelling of the curve classes \cite[\S5.1]{GP}. The divisor equation and the unit axiom then give the covariance of the full product \cite[(3.1)--(3.3) and \S3.3]{BM}. The divisor weights are invariant on the chosen logarithmic slice, and the point parameter is arbitrary in the convergence germ. Thus these identities of series hold throughout that germ. The argument also applies after continuation preserving this Weyl action.

As a $W$-representation the algebra is $T\oplus V$, where $T$ is trivial and $V$ is the irreducible reflection representation. An invariant element $a\in T$ acts on $V$ by a scalar $\chi(a)$. This gives a unital algebra character $\chi$ of $T$. For $v,w,x\in V$, the trilinear form $(v*w,x)$ is symmetric and invariant. None of the reflection groups $D_5,E_6,E_7,E_8$ has a homogeneous cubic invariant on $V$. Equivalently the symmetric cubic sum over each Weyl orbit vanishes \cite[Lemma~3.5.2]{BM}. The same invariant-theoretic obstruction occurs in \cite{ADE}. Consequently $v*w$ has zero component in $V$. Write $\gamma\in T$ for the vector dual to $\chi$ under the Poincar\'e pairing restricted to $T$. Frobenius invariance gives
\[
                (v*w,a)=(v,w*a)=(v,w)\chi(a),
              \qquad v*w=(v,w)\gamma .
\]
In particular $(\gamma,1)=1$. Choose $x,y\in V$ perpendicular with $(x,x)=1$ and $y\ne0$. Associativity gives $\gamma*y=x*(x*y)=0$, whence $\chi(\gamma)=0$. Also $a*\gamma=(a*x)*x=\chi(a)\gamma$, so $\gamma^2=0$. This proves all the assertions about $I$ and excludes semisimplicity.

The quotient by $I$ has dimension two. At the monotone small parameter Bayer and Manin's explicit product has one reduced factor and one local factor, whose maximal ideal has dimension $r+1$ \cite[Proposition~3.5.5]{BM}. The dimension there identifies the radical with $I$. The grading change in the proof of Proposition~\ref{prop:quintic} applies in every degree, so the quotient is split semisimple also on the small positive ray. Nondegeneracy of the trace pairing is open, and its determinant is analytic. Hence the quotient is generically split semisimple on the indicated component. Its two idempotents lift uniquely across the nilpotent ideal. They are $W$-invariant since the quotient is a quotient of $T$. Exactly one of them has $\chi$-value one. This idempotent acts as the identity on $I$, and the other kills $I$, giving the stated lengths.
\end{proof}

The logarithmic lift in Proposition~\ref{prop:cutoff} specifies which parameters are fixed. Fixed points after quotienting divisor coordinates by integral periods may lie on other components. In some examples an obstruction can be read from the geometric group alone. The deck involution of a degree-two double plane has trace $-4$ on total cohomology \cite[Example~2.5]{CT}. At any fixed semisimple quantum parameter with this action its trace would count the primitive idempotents it fixes. The negative trace excludes every such parameter.

\section{Fields of definition of the exceptional objects}\label{sec:fieldmodels}

A Galois orbit of exceptional objects determines a finite extension of the ground field. Even when this extension has degree one, the object can have a scalar obstruction to descent. For instance the hyperplane bundle on a split conic specifies a single label for every conic form. Section~\ref{sec:forms} showed why that bundle fails to descend to a real conic without points. We now determine what descends from a collection and when its orbit fields suffice.

Write $X_{\mathbb Q}$ for the split toric Fano variety of a fixed smooth projective fan, and $W$ for its fan automorphism group. For $\sigma\in\mathrm{Aut}(\C/\mathbb Q)$, let $c_\sigma$ denote scalar conjugation on $X_{\C}$ in the convention in which it acts $\sigma$-semilinearly on morphisms.

\begin{proposition}\label{prop:rationalobjects}
Let $(E_s)_{s\in S}$ be a full exceptional collection on $X_{\C}$ permuted up to isomorphism by $W$. Suppose scalar conjugation fixes the isomorphism class of each $E_s$. Then the individual objects have models on $X_{\mathbb Q}$. For any field $k$ of characteristic zero and any form $Y$ of $X_k$, there is a full semiorthogonal decomposition of $\mathrm{Perf}(Y)$ indexed by the Galois orbits on $S$. The component at an orbit $O$ is $\mathrm{Perf}(D_O)$ for a central division algebra over the field $k_O$ of a label in $O$. On a neutral toric model $D_O=k_O$. For the specified collection these assertions hold also in every positive characteristic outside a finite set of primes, using its reduction there.
\end{proposition}

\begin{proof}
Two problems arise even on the split variety. We must
descend a rigid complex to a number field. We must then rule
out a division algebra over $\mathbb Q$. The second step uses
the fact that the \emph{class} of the complex already has a
rational lift.

\smallskip
\noindent\emph{A model over a number field.}
Spread the perfect complex $E_s$ over a finite type integral $\overline{\mathbb Q}$-algebra contained in $\C$ \cite[\S36.35]{Stacks}. On the complex base change of this family, compare it with the constant family with fibre $E_s$. At the given complex point the derived pushforward of their internal Hom has fibre $\C$ in degree zero, by exceptionality and perfect proper base change. It is consequently a line bundle in degree zero near that point. A local generator inducing an isomorphism at the point gives an isomorphism on an open neighbourhood, by properness of the support of its cone over the base. Points defined over $\overline{\mathbb Q}$ are dense in this complex base change. To see this, expand a regular function in finitely many coefficients linearly independent over $\overline{\mathbb Q}$ and apply density to each coefficient function. Specializing inside the neighbourhood and then descending the finite data gives a model of $E_s$ over a number field. Take a common finite Galois field $L/\mathbb Q$ for the collection. Every automorphism of $L/\mathbb Q$ extends to $\C$. Two conjugate $L$-models are already isomorphic over $L$, since their Hom in degree zero is a line and every nonzero vector in it becomes an isomorphism over $\C$.

\smallskip
\noindent\emph{Descent to $\mathbb Q$.}
Apply the orbit pushforward of \cite[Proposition~2.14]{BDM} to this singleton. Its indecomposable summand $F$ has division endomorphism algebra $D$ and $F_L=E_{s,L}^{\oplus d}$. Consequently $D\otimes L=M_d(L)$ and $\dim_{\mathbb Q}D=d^2$. The fan presentation of Section~\ref{sec:forms} provides a virtual class $v$ on the split rational model restricting to $[E_{s,L}]$. Base change gives $\chi(F,v)=d$. On the other hand, precomposition makes every $\mathrm{Ext}^i(F,V)$ a right $D$-vector space. Its rational dimension is divisible by $d^2$, also after taking a virtual alternating sum. Thus $d^2\mid d$ and $d=1$. The object $F$ itself is a rational model. The same argument with the one-dimensional Hom space descends the fan-permutation isomorphisms to $\mathbb Q$ as well.

\smallskip
\noindent\emph{Fullness and reduction.}
Fullness can be tested by a single perfect complex on $X\times X$. The projection off an exceptional object $E$ sends $A$ to the cone of $\mathrm{RHom}(E,A)\otimes E\to A$. Its kernel is the cone of $E^\vee\boxtimes E\to\mathcal O_\Delta$. Compose these projections starting with the last member of the collection. Over $\C$ the resulting functor is zero by semiorthogonality and fullness. Applying it to each skyscraper sheaf shows that the restriction of its kernel to every first-factor fibre is zero. Derived Nakayama and faithful flatness give zero for the rational kernel. The vanishing persists over every characteristic-zero extension. Spread the objects and the finitely many fan-permutation isomorphisms and their inverses over $\Z[1/N]$. The relative endomorphism unit cones and the forbidden Hom complexes vanish on the generic fibre. The same holds for the composite projection kernel on the relative square. Their supports have closed images on the base by properness. Removing the finitely many primes in those images proves exceptionality, the stated orthogonalities and generation after every further field extension. Include both directions for all additional orthogonal pairs in the original collection. Their integral classes keep their coordinates in the fan presentation because the Euler pairings of the difference from a chosen ray-bundle expression against the spread collection are constant, and its Euler matrix is unimodular.

\smallskip
\noindent\emph{Descent on a form.}
For the form $Y$ choose a finite Galois splitting field $K/k$ with group $\Gamma$ and a torus-normalizer cocycle $t_\gamma w_\gamma$ as in Section~\ref{sec:forms}. The split field action fixes the models. A torus translation fixes every exceptional geometric isomorphism class. Indeed, the same relative Hom and proper-support argument applied to its translates gives an open stabilizer, hence the whole connected torus. The isomorphism descends to $K$ since the space of morphisms is one-dimensional. Thus the action on the collection is the fan action of the $w_\gamma$. Distinct members in any orbit are mutually orthogonal by \cite[Lemma~2.12]{BDM}. The averaging argument of Lemma~\ref{lem:orbit} orders the orbits compatibly.

The descent theorem \cite[Theorem~2.17]{BDM} now gives an orbit generator $F_O$ with division endomorphism algebra $D_O$. Its scalar extension has the form
\[
                   (F_O)_K=\bigoplus_{s\in O} E_{s,K}^{\oplus d_O}.
\]
Indeed it is a summand of the finite pushforward, and transitivity makes the multiplicities equal. The extended endomorphism algebra is $\prod_{s\in O}M_{d_O}(K)$. On its centre $\Gamma$ permutes the factors with their labels, with the scalar action on each field. Thus the centre descends to $k_O=K^{\Gamma_s}$ for $s\in O$, and $D_O$ has degree $d_O$ over $k_O$. In the neutral case the orbit sum of the geometric classes lifts to $K_0(Y)$ by \cite[Corollary~4.4(3) and Proposition~5.6]{MP}. Its Euler pairing with $F_O$ in the first variable is $|O|d_O$. This integer is divisible by $\dim_k D_O=|O|d_O^2$, whence $d_O=1$.
\end{proof}

There are two ways to verify the hypothesis concerning scalar conjugation. On a split toric del Pezzo surface it fixes all ray line bundles and therefore every class in $K_0$. The exceptional sheaves of Theorem~\ref{thm:surface} are characterized by their classes, and conjugation preserves the degree of a sheaf. Each of these sheaves is consequently fixed. The same holds for shifts of line bundles on $\mathbb P^1$ and for external products. Proposition~\ref{prop:rationalobjects} thus applies to the collections realizing the Gamma basis in Corollary~\ref{cor:surfaceproducts}, for all forms of the product. The eigenvalues that supply the complex labels need not lie in $k$.

In higher dimension one can instead use a category in which the individual geometric representatives are fixed under a change of scalars. Suppose there is, for each $\sigma$, a $\sigma$-semilinear exact autoequivalence $J_\sigma$ of the complex derived category fixing every $E_s$ up to isomorphism. We show that ordinary scalar conjugation must then fix these same objects. Since $J_\sigma$ fixes an exceptional basis and $c_\sigma$
fixes the ray line bundles, both induce the identity on $K_0$. The complex-linear autoequivalence $J_\sigma c_\sigma^{-1}$ is therefore a shift by $n$, tensoring by a line bundle $M$, and pullback by $h\in\mathrm{Aut}(X)$, by \cite[Theorem~3.1]{BO}. Evaluating its class on the unit gives even $n$ and trivial $M$ by rank and determinant. Evaluation on line bundles gives $h^*|_{\mathrm{Pic}}=1$, so $h$ lies in the identity component by \cite[Theorem~4.5]{Dun}. This component fixes every exceptional isomorphism class by rigidity. It follows that $E_s\simeq c_\sigma(E_s)[n]$. The lowest nonzero cohomology sheaf occurs in the same degree before and after conjugation, so $n=0$.

Suppose now that a complex-linear equivalence, possibly defined on the opposite category, takes a collection of generating graded exact disks with trivial local systems to the given objects up to shifts. In the exact wrapped category with orientation lines, the polygon counts and continuation elements for these disks have integral coefficients \cite[\S\S2.2--2.4]{GPS}. Applying $\sigma$ to the coefficients fixes the disks, commutes with localization, and extends by conjugating differentials and idempotents to their perfect envelope. Transport through the equivalence gives the required $J_\sigma$. This argument changes only the coefficient field action on the morphisms. The geometry of the disks and the coefficients of their defining Laurent polynomial are held fixed. Whole-block mutations of rational models are again rational, since the evaluation and coevaluation maps commute with field extension.

\begin{corollary}\label{cor:fanfield}
Let $X$ be a smooth projective toric Fano variety. At each
admissible lifted phase the objects constructed in
Theorem~\ref{thm:maincombined} for the full fan group have
individual models on the split variety $X_{\mathbb Q}$. Every form in characteristic zero has the decomposition of Proposition~\ref{prop:rationalobjects}. For the given fan and collection the same statements about forms and their decompositions hold in every characteristic outside a finite set of primes.
\end{corollary}

\begin{proof}
The initial collection in Theorem~\ref{thm:maincombined} is the image of the individual disks of Theorem~\ref{thm:diskgeneration} under an equivalence on the opposite category, followed by shifts constant on the prescribed orbits. Each disk has its trivial rank-one local system. The preceding coefficient argument fixes every disk and its shifts. Conjugating by the equivalence gives scalar invariance at the initial phase, so Proposition~\ref{prop:rationalobjects} supplies rational models. For any subsequent lifted phase the mutation triangles of Proposition~\ref{prop:blocktransport} preserve rational models. The proposition now applies to the resulting collection. In dimension zero the object is the structure sheaf over the ground field.
\end{proof}

\section{The Euler spectral cover and equivariant Hodge atoms}\label{sec:hodgeatoms}

At a generic point of a fixed semisimple germ one can index the distinct Euler values by orbits of the group on primitive idempotents. The definition of a local Hodge atom involves continuing the values over a larger base. The simplest example already distinguishes the two operations. For $X=\mathbb P^1$ with trivial group, multiplication in the hyperplane class satisfies $h\star h=q$. At zero unit coordinate the Euler element is $2h$. At any specified $q\ne0$ there are two eigenvalues, but as $q$ varies their cover is the single connected double cover $s^2=q$. Thus there is one local atom of multiplicity two. We give the general relation between the two labellings.

Use the nonarchimedean parameter field $\mathbb K$ of \cite[\S5.4]{KKPY}, with algebraically closed constant field $\overline{\mathbb Q}$ and positive-valuation parameter $\mathbf y$. On the maximal quantum base of \cite[\S3.5.2]{KKPY} the divisor coordinates are multiplicative characters $q$ with ample valuation. The unit coordinate is unrestricted and the remaining positive-degree parameters are topologically small. Following Cavenaghi, Katzarkov and Kontsevich \cite[Definition~2.3 and \S2.5]{CKK}, restrict to the geometric fixed locus of $G$ and the Hodge group (the kernel of the Tate character). Toric cohomology is generated by algebraic divisor classes and has no odd part. Thus the Hodge group acts trivially and the fixed base is $B_X^G$. Here fixed locus means the equalizer of the action maps. For example, if the divisor torus has character lattice $\Lambda$, its fixed subgroup has character group $\Lambda/\sum_{g\in G}(g-1)\Lambda$, which includes any torsion in the coinvariants.

Let $A$ denote the finite locally free algebra of primary quantum multiplication on this fixed base and let $a$ be the Euler element in the convention of \cite[\S2.1]{CKK}. Write $U\subset B_X^G$ for the locus where multiplication by $a$ has the maximum number of distinct geometric eigenvalues. The local equivariant Hodge atoms are the connected components of the reduced eigenvalue cover $\widetilde U\to U$. Their multiplicities are the covering degrees, taken on each connected base component.

\begin{theorem}\label{thm:atomcover}
Let $X$ be a smooth projective complex toric Fano variety with a finite group $G$ of fan symmetries. The maximum number of distinct Euler eigenvalues on $B_X^G$ is $\dim H^*(X,\mathbb Q)^G$. The full quantum algebra is finite étale over $U$. Its primitive characters form a cover $P=\operatorname{Spec}_U A$, and evaluation of $a$ induces an isomorphism of finite étale covers
\[
                          P/G\ \simeq\ \widetilde U .
\]
Over a connected component of $U$, let $S$ be a geometric fibre of $P$. The local equivariant Hodge atoms are indexed by the étale monodromy orbits on $S/G$. The multiplicity of each atom is the length of that monodromy orbit.
\end{theorem}

\subsection{Separation on the fixed base}
Why does the dimension of the invariants bound the number of
values on the \emph{whole} algebra? Put
$r=\dim H^*(X,\mathbb Q)^G$. In each geometric fibre, a
polynomial in multiplication by $a$ vanishes if and only if it
annihilates the unit. Since the unit and $a$ are invariant, the
minimal polynomial is the same on $A$ and on $A^G$
\cite[Lemma~5.19]{KKPY}. Its degree is at most $r$.

To attain the bound we separate the orbits first at a complex
parameter, then along an arc defined over the rationals. The
arc will also allow us to compare the two sets of labels.

\smallskip
\noindent\emph{The two Euler elements.}
The distinction between two Euler conventions matters away from the small divisor slice. In primary coordinates the element used in Proposition~\ref{prop:cluster} is $E_+=c_1(X)+\sum_p(1-p)t_{2p}$, where $t_{2p}$ denotes the component in $H^{2p}$. The expression printed in \cite[\S2.1]{CKK} and \cite[(3.20), (3.31)]{KKPY} is $E_-=c_1(X)+\sum_p(p-1)t_{2p}$. A simultaneous negation of an entire multiplication operator merely changes the spectral coordinate $\lambda$ to $-\lambda$. The relative sign of the nondivisor terms in these two expressions calls for a separate check. We use only their multiplication in the primary algebra.

On a simply connected semisimple chart let $u_s$ be the canonical coordinates for $E_+$. The coefficient of any tangent vector $v$ on the primitive factor $s$ is $du_s(v)$. Proposition~\ref{thm:main} supplies a semisimple point on the complex fixed locus on the large-radius logarithmic branch. The independent orbit coordinates from Section~\ref{sec:objects} then separate distinct orbits generically for $E_+$. They do so for $E_-$ as well. Indeed, for two labels in different orbits put $f=u_s-u_t$ and let $L$ be the vector field with component $(1-p)t_{2p}$ in degree $2p$, $p\ge2$, and zero in the other degrees. The unit derivative of $f$ vanishes. The difference of the $E_-$ eigenvalues at those two labels is therefore $f-2L(f)$.

Suppose this difference vanished identically on the fixed germ. Choose a starting point with $f=c\ne0$. At the same small divisor parameter, scale $t_{2p}$ by $b^{p-1}$ for $p\ge2$. The convergence polydisc may be chosen about zero in these variables, so the arc extends through $b=0$ and a neighbourhood of $b=1$. The scaling stays on the fixed locus. Near $b=1$ we would have $f+2b f'=0$, giving $f=c/\sqrt b$. Let $M$ denote multiplication by $E_+$ on the full cohomology. The characteristic polynomial of $M\otimes 1-1\otimes M$ is monic, holomorphic along the whole arc, and has $f$ as a root near $1$. Substituting $b=v^2$, the supposed root $c/v$ would then solve this polynomial on a punctured disk about zero by the identity theorem. The leading pole from its monic term makes this impossible. This argument requires semisimplicity only near the chosen starting point. Avoiding the finitely many proper equalities for both elements gives a common separated open. On it every orbit of primitive factors accounts for one eigenvalue for either convention.

\smallskip
\noindent\emph{A rational arc.}
At these complex points $r$ is the number of orbits, since the primitive idempotents are permuted. To attain the same number over $\mathbb K$, work in rational coordinates $D$ on the invariant divisor space and $\eta$ on the invariant sum of the $H^{2p}$ for $p\ge2$. Put the unit coordinate equal to zero, which leaves all eigenvalue differences unchanged. Make the specialization
\[
         q^\beta=x^{c_1(X)\cdot\beta}\exp\langle\beta,D\rangle,
                     \qquad t_{\ge4}=\eta .
\]
The primary structure constants are rational series in $x,D,\eta$. This follows from the divisor equation, rationality of the invariants and finiteness of effective classes in bounded anticanonical degree. Section~\ref{sec:exist} gives their complex convergence near the origin. The specialization with $x\ne0$ covers a neighbourhood in the fixed branch at its large-radius anticanonical points, since $D$ supplies all local fixed divisor directions there.

In this rational series ring take the determinant of the trace form of the full algebra, multiplied by the discriminants of the two Euler operators on the $r$-dimensional invariant algebra. This product is nonzero by the common complex separated open. For suitable rational constant vectors $D_1,\eta_1$ the substitution $D=xD_1$, $\eta=x\eta_1$ leaves it nonzero, since its lowest nonzero homogeneous part evaluated at $(1,D_1,\eta_1)$ is a nonzero polynomial in those vectors. Evaluate the resulting formal arc at $x=\mathbf y$ in $\mathbb K$. All series are defined, $q$ has ample valuation, and the full algebra is semisimple with $r$ distinct invariant eigenvalues for each convention. The case with no nondivisor directions is included.

\smallskip
\noindent\emph{Comparison of the labels.}
We can compare the $G$-sets over the two fields by following
the roots of a single polynomial along this arc. Over the fraction field of the one-variable series an element with rational constant coordinates in a cohomology basis separates the primitive characters if we avoid the finite union of proper linear conditions imposed by their pairwise differences. Its multiplication polynomial is monic with rational convergent coefficients. After a finite substitution $x=w^m$ the roots have convergent power series in $w$, by continuation of the simple roots on the punctured disk and boundedness at zero. Their expansions agree with the formal Newton--Puiseux roots in $\overline{\mathbb Q}[[w]]$. Interpolation in this element gives the idempotents with meromorphic coefficients in $w$. The same constant rational matrices act by $G$ on these expressions in either field. At a small positive complex value and the corresponding Puiseux branch the primitive sets are therefore isomorphic as $G$-sets. Within the connected complex parameter polydisc with $x\ne0$ one can join the two relevant complex semisimple points while avoiding the proper analytic discriminant. Such a path compares with the primitive labels of Proposition~\ref{thm:main} on the chosen branch. The construction makes no choice of labels on a different fixed torus component.

\subsection{Semisimplicity over the maximum locus}
\begin{proof}[Proof of Theorem~\ref{thm:atomcover}]
The preceding argument gives the upper bound $r$ on every
component of the fixed base and attains it on the arc. At every point of $U$ the $r$ powers $1,a,\ldots,a^{r-1}$ form a basis of $A^G$ and the minimal polynomial is separable. It follows that $A^G$ is finite étale on $U$.

Could the full algebra still have nilpotents invisible in the
invariants? From any orbit of local factors that are not fields, the
Frobenius pairing will produce a nonzero invariant nilpotent. Over an algebraically closed residue field, decompose the fibre as a product of local Artin algebras and write $\ell(v)=(v,1)$. The functional $\ell$ is invariant under $G$ and its pairing restricts nondegenerately to each local factor. In such a factor $C$ with maximal ideal $\mathfrak m$ the pairing identifies $\mathrm{Ann}(\mathfrak m)$ with the dual of $C/\mathfrak m$. Its restriction under $\ell$ is consequently an isomorphism from this one-dimensional socle to the field. If $C$ is not a field, the socle lies in $\mathfrak m$. Its vector normalized by $\ell(v)=1$ is nilpotent and fixed by the stabilizer of $C$. The sum of its translates, one in each distinct orbit factor, is a nonzero invariant nilpotent. This contradicts reducedness of the invariant fibre, since averaging commutes with scalar extension. Thus every geometric fibre of $A$ is étale. The algebra is finite locally free, so $P$ is finite étale.

Étale locally write $A$ as the functions on $S$. Then $A^G$ is the functions on $S/G$, and $a$ takes distinct values on distinct orbits. The characteristic polynomial on $A$ has one factor for each orbit, to the power of its cardinality. Reduction leaves one copy, identifying its zero locus canonically with $\operatorname{Spec}_U A^G=P/G$. The deck action of $G$ commutes with monodromy because it acts over the base. The connected components of a finite étale cover correspond to the monodromy orbits on a geometric fibre. This proves the formula for their degrees.
\end{proof}

For instance, in the projective-line example the divisor parameter ranges over $0<|q|<1$ and the unit parameter $t_0$ translates both eigenvalues by the same scalar. The whole reduced cover has coordinates $(s,t_0)$ with $0<|s|<1$, and projects by $(s,t_0)\mapsto(s^2,t_0)$. Its source is connected, as is seen by exhausting the punctured disk times the affine line by products of closed annuli and disks with integral affinoid algebras. On the anticanonical slice $q=x^2$ the cover splits into the two sections $s=\pm x$. One can thus have separate labels in the logarithmic family even when they form one atom on the multiplicative base.

\subsection{A family with trivial monodromy}\label{sec:centralatoms}
For the centrally symmetric del Pezzo varieties of Section~\ref{sec:example} the entire primitive cover can be split. In dimension four, for instance, the two orbits of cardinality two have isomorphic stabilizers and could in principle be exchanged by monodromy. To distinguish their sheets we use the grading of the quantum product.

\begin{proposition}\label{prop:centralatoms}
For the centrally symmetric del Pezzo variety of dimension $2d$, $d\ge1$, let the full fan group act. The primitive cover is constant as a cover with group action on the entire nonarchimedean fixed base. There are $(d+1)(d+2)/2$ local equivariant Hodge atoms, each of covering degree one. Write $m=2d+1$. For each $d+1\le k\le m$ there is one atom with eigenspace dimension $\binom{m}{k}$ and there are $(2k-m-1)/2$ atoms with eigenspace dimension $2\binom{m}{k}$, counted with these labels if dimensions coincide.
\end{proposition}
\begin{proof}
The character lattice of the divisor torus consists of the integral relations among the rays. Write a relation on the opposite pairs as $(b_i+c,b_i)$, since the only relation among the $v_i$ is their sum. Permuting the pairs gives coinvariant coordinates $(B,c)$ for $B=\sum_i b_i$. Inversion sends these to $(B+mc,-c)$. Thus the full coinvariant lattice is $\Z^2/\Z(m,-2)$. Since $m$ is odd, the anticanonical degree $2B+mc$ identifies this lattice with $\Z$. The entire fixed divisor torus has a unique coordinate $x$ with $q^\beta=x^{c_1\cdot\beta}$. Its valuation domain is $0<|x|<1$. The fixed base, including the invariant higher inputs and the unit line, is connected.

Let $e_i$ denote a homogeneous basis vector of degree $2i$, and use the global frame $e'_i=x^{-i}e_i$, suppressing multiplicity indices. Write $\eta_p$ for the parameters of degree $2p$ with $p\ge2$. A contribution of degree $\beta$ to the $e_k$ coefficient of $e_i\star e_j$, with further inputs of half-degrees $p_1,\ldots,p_l$, satisfies the dimension equation
\[
             c_1\cdot\beta=i+j-k+\sum_{a=1}^l(p_a-1).
\]
Hence in the primed frame the structure constants are power series in $u_p=x^{p-1}\eta_p$ alone. Their coefficients are rational. For prescribed input multiplicities the anticanonical degree is fixed, admitting only finitely many effective curve classes. These formal series define analytic functions on the open unit polydisc since the constant field is trivially valued. All allowed fixed parameters have $|u_p|<1$. The unit coordinate drops from the product. Subtracting its scalar contribution from the Euler element and dividing by $x$ likewise gives an element over this power series ring, with constant term $c_1$ in the normalized small algebra.

At $u=0$ the structure constants in this frame are those of the small product with each Novikov monomial set to one. Its toric presentation sends the divisor of each ray to the corresponding Laurent monomial, hence their sum $c_1$ to $\sum_i(y_i+y_i^{-1})$ \cite[Proposition~3.3]{OT}, \cite[\S1.7]{MM}. This identification respects the fan permutations. The monotone small algebra for this entire family was proved semisimple in \cite[Proposition~1.6.1]{MM}. The equations in Section~\ref{sec:example} give its primitive characters over $\overline{\mathbb Q}$. Each special idempotent lifts uniquely in the finite free algebra over the complete power series ring on the invariant $u$-coordinates. Indeed the linearization of $e^2=e$ at its reduction is multiplication by $2e-1$, an involution. The lifts are orthogonal and sum to one by uniqueness and form a basis by reduction. Their coefficients, being constants in $\overline{\mathbb Q}$ at each power of $u$, converge on the same open polydisc. Pulling back to the full fixed base gives a simultaneous splitting with the original permutation action.

We check that distinct orbits have different normalized Euler values throughout this base. At $u=0$ the orbit with a majority of $k$ coordinates equal to $r$ has value $j(r+r^{-1})$, where $j=2k-m$ is positive and odd and $r^j=(-1)^{m-k}$. For fixed $j$, equality of two values means that their roots form the same inverse pair. If $r$ is nonreal, $r^2$ has odd order $a>1$ and $r+r^{-1}=r^{-1}(1+r^2)$ is an algebraic unit. In fact squaring permutes the primitive $a$th roots, so cancelling the products of $1-z$ against the products of $1-z^2$ gives $\prod_z(1+z)=1$. For real $r$ the factor is $\pm2$. Equality for two nonreal roots with different $j$ would make the positive rational $j/j'$ an algebraic unit. Two real roots of equal value also force $j=j'$. In the mixed case the same unit argument would make one odd integer twice another. Thus the constant terms separate all distinct orbits. Differences with nonzero constant term remain nonzero at every allowed $u$ by the ultrametric inequality.

There is one real root for each $j$ and there are $(j-1)/2$ nonreal inverse pairs. The group permutes the majority set transitively and simultaneous inversion exchanges the two roots of each nonreal pair. This gives the stated eigenspace dimensions. Summing $(j+1)/2$ over the positive odd numbers $j\le m$ gives the number of separate sheets.
\end{proof}

For the degree-six surface this gives three atoms with eigenspace dimensions $1,2,3$. For the fourfold there are six, with dimensions $1,2,2,5,10,10$. Even the two isomorphic two-element orbits lie on separate components. The ordinary exceptional collection in this family and its fan action are known \cite[Proposition~4.12]{BDM}. See also Castravet--Tevelev \cite[Theorem~6.6]{CTI}. The relation between the three surface blocks and the small spectrum is discussed in \cite[Remark~1.6]{ESS}. Proposition~\ref{prop:centralatoms} computes the degrees on the full fixed quantum base.

\subsection{Categories on the orbit cover}
For a component $C$ of $\widetilde U=P/G$, let $p_C\colon P_C=P\times_{P/G}C\to C$ be its inverse image. The finite étale algebra $(p_C)_*\mathcal O_{P_C}$ has a canonical $G$-action. Its perfect modules form a family whose fibre at a geometric point is the category of perfect complexes on a transitive $G$-set $O$. Monodromy can exchange only isomorphic transitive $G$-sets. For an atom of covering degree $d$ with $|O|=m$, a geometric base fibre has $d$ eigenvalues in that component, each with eigenspace dimension $m$ and invariant dimension one.

Whenever a generic complex fixed parameter carries a collection realizing the individual Gamma columns as in Proposition~\ref{prop:blocktransport}, Corollary~\ref{prop:stabilizers} identifies its individual orbit blocks, with their $G$-actions, with the complex models of these same finite sets after a choice of the label comparison above on the anticanonical component. This describes their abstract equivariant categories. To identify embedded subcategories of $D^b\mathrm{Coh}(X)$ under continuation one must also compare the phase-ordered mutations. Compatibility with the global equivalence of Hodge atoms further involves blowups and projective bundles as in \cite[\S2.5]{CKK}.

\pdfbookmark[0]{Appendices and references}{backmatter}
\appendix
\section{Truncating the mirror}\label{app:boundary}

The order in which we cut off the base and the fibres matters.
To make the field point out along $|w|=R$ we shall add a large
multiple $\kappa$ of base area. We must therefore choose $R$
without knowing how large $\kappa$ will be. We use $F=W^{-1}(R)$,
the primitive $\lambda$ of the logarithmic metric and the plane
primitives $\alpha_c$ of Proposition~\ref{prop:compactpair}.

\begin{proof}[Proof of Proposition~\ref{prop:compactpair}]
\emph{A uniform bound on the critical set.}
Outside the cutoff support the new primitive is $-d\Psi\circ J$ for $\Psi=\Phi+\kappa|W|^2/4$. All its critical points there lie in a compact set independent of $\kappa\ge0$. Indeed at an escaping sequence of critical points the logarithmic and angular differentials, in the notation of Lemma~\ref{lem:rayest}, give
\[
         d\phi_{u/r}=-b\,\overline{(W/A)} B_r,
                    \qquad b=\kappa A^2/(2r)\ge0.
\]
Pass to a limit $S=\lim W/A=\sum b_i$. The scalar multiplying $B_r$ stays bounded since $B\ne0$. If $S=0$, pairing the limiting equation with $e$ gives $2\phi(e)=0$. If $S\ne0$, $b$ has a finite nonnegative subsequential limit and the same pairing gives $2\phi(e)=-\lim b\,h_\Delta(e)|S|^2\le0$. This proves the compact bound without first bounding the coefficient of $|W|^2$.

Enlarge that compact set to contain the cutoff support and choose $R$ above all its image moduli, uniformly for the family. Thus $F$ is a fibre of the original ray potential for every parameter. Cut it at a regular level $L'$ of $\Phi$ above the threshold of Lemma~\ref{lem:rayest}. The resulting $F_0$ has outward fibre Liouville field. That field is the projection of $\nabla\Phi$, of norm $O(1+r)$. Its complete flow identifies $F$ with the completion of $F_0$, since $\Phi$ is proper and increases strictly beyond the level. In complex dimension one $F_0=F$ is a finite set.

\smallskip
\noindent\emph{A product at the fibre boundary.}
For the horizontal boundary we need an exterior trivialization over the whole disk $|w|\le R$, including its critical values. Use radial transport from $R$ in a larger disk centred there, writing $w-R=\rho e^{i\vartheta}$. A lift starting sufficiently far out moves logarithmic distance less than one. Indeed as long as it remains within this distance, its speed over the bounded segment is exponentially small in its initial $r$, by Lemma~\ref{lem:rayest}. Reverse transport gives the same bound. Consequently transport identifies an exterior of $F$ times the disk with a neighbourhood of the entire end over the disk, through the common holomorphic submersion. All finite-order derivatives of the lifted unit vectors are bounded by a polynomial in $r$ times $e^{-\delta r}$. To see this, differentiate the metric dual of $d\operatorname{Re}W$ or $d\operatorname{Im}W$ divided by its squared length. Each derivative of $W$ is $O(A)$, the denominator is bounded below by a constant times $A^2$, and the metric and its inverse have polynomial derivative bounds by homogeneity. Differentiating the radial flow equation gives the same estimates for its displacement from the identity.

In these coordinates the pulled-back primitive has the form
\[
                     \lambda_F+dQ+b_0\,d\vartheta .
\]
Here $Q$ is its integral along the lifted radius. Subtracting $dQ$ fixes its vertical restriction by exact transport and kills its radial component. The remaining base one-form is smooth in Cartesian coordinates at the origin. Pairing the radial horizontal vector with the angular vector gives the positive horizontal area, so $\partial_\rho b_0>0$ on the punctured disk. Its area density at the origin is positive as well. Let $\gamma$ be an invariant cutoff on the reference fibre, one sufficiently far out and zero on a compact core containing $F_0$ and near the inner boundary of the trivialization. The radial construction of \cite[Lemma~2.2]{Kea}, in the relative form needed here, replaces $\lambda$ by
\[
  \lambda_s=\lambda_F+\big((1-s\gamma)b_0+s\gamma\rho^2/2\big)d\vartheta
                     +d\big((1-s\gamma)Q\big),\qquad 0\le s\le1.
\]
This extends by the original primitive on the core. Each $d\lambda_s$ has the same vertical restriction and positive horizontal area. In its top exterior power the radial derivative of the angular coefficient is $(1-s\gamma)\partial_\rho b_0+s\gamma\rho$ and all its fibre derivatives disappear. The base pullback $\kappa\pi_y^*d\alpha_0$ preserves this positivity, also on the regular core by the bracket calculation and at a critical point by $d\pi_y=0$. The primitives on $F$ restrict exactly to $\lambda_F$.

\smallskip
\noindent\emph{The two boundary faces.}
Extend the function $\Phi|_F$ from the exterior product, constantly along the base, to a smooth invariant exhaustion $l$ over the closed disk. For $L$ large truncate by $|\pi_y|\le R$, $l\le L$. This is a common domain because the functions agree off the compact cutoff support, on which the base inequality is strict. Take $L$ above $L'$ and the values of $l$ on the compact set chosen at the start of the proof, and sufficiently large that the horizontal face lies wholly in the product chart with $\gamma=1$. There $\Lambda_s=\lambda_s+\kappa\pi_y^*\alpha_0$ differs from
\[
                     \lambda_F+s\alpha_R+\kappa\alpha_0
\]
by a one-form $\epsilon_s$ whose norm and first derivatives decay exponentially times a polynomial in $r$. Indeed $Q$ and its derivatives have this bound by the radial integral and the flow estimates. In Cartesian coordinates the remaining base covector is evaluated on transported base vectors, themselves exponentially small, before subtracting $dQ$. Use the fibre metric times the Euclidean base metric for these estimates.

The product Liouville field is the sum of the fibre gradient and the base field $(w-sR/(s+\kappa))/2$. For $\kappa\ge1$ its norm is $O(1+r)$ and the inverse product two-form is uniformly bounded. Subtracting the two Liouville equations bounds the error in the field by a constant times $\|\epsilon_s\|+(1+r)\|d\epsilon_s\|$. Lemma~\ref{lem:rayest} gives $dl(Z_F)\ge a^2r^2$ on the horizontal face. On the exterior vertical face the product field increases $|w|^2$ at rate at least $R^2/2$. Thus increasing $L$ if necessary yields outwardness on the horizontal face, and the exterior vertical estimate holds past a fixed compact set, uniformly in $s$ and $\kappa\ge1$. On the remaining compact portion of $|w|=R$, the horizontal two-form and primitive for $\lambda_s$ have bounded coefficients, uniformly in $s$. Adding $\kappa d\alpha_0$ and $\kappa\alpha_0$ on those planes makes the projected field tend uniformly to $w/2$. Now fix $\kappa$ large. Round the corners using a smooth maximum of the face functions. Both outward derivatives are positive there, and the rounding avoids that compact set and misses $F_0$ over $w=R$. This gives the actual boundary inclusion with its fixed primitive.

\smallskip
\noindent\emph{The two endpoints of the deformation.}
At $s=0$ the Liouville field is complete. On the end decompose $\nabla\Phi$ into its vertical part and its orthogonal horizontal part. If $B_0=\|\nabla\operatorname{Re}W\|^2$, the horizontal metric for $\Lambda_0$ is multiplied by $1+\kappa B_0$, and the vertical metric is unchanged. The extra horizontal term in $\nabla\Psi$ for this new metric has norm at most $\kappa|W|\sqrt{B_0}/(2(1+\kappa B_0))$. Since $|W|=O(A)$ and $\sqrt{B_0}\ge c A$ on the end, the full field is $O(1+r)$. Outside the rounded domain, $\Psi$ is proper and increases strictly under this field by the initial compact critical-point bound. Every backward trajectory therefore reaches the boundary in finite time. This identifies the completion with all of $T$. Along the straight small parameter homotopy to $W$ the primitive differences $\kappa(\pi_y^*\alpha_0-W^*\alpha_0)$ have compact support in the interior. Moser transport is exact and fixed near the boundary. At an invariant parameter all choices in the homotopy and the resulting field are invariant.

Finally $s=1$ gives the product primitive near the horizontal face. On the unrounded domain subtract $\pi_y^*(\alpha_R+\kappa\alpha_0)$ from $\Lambda_1$. The resulting primitive is exactly $\lambda_F$ on that collar and retains the symplectic form on each regular fibre. Near a critical point the subtracted base two-form in $d\lambda-\pi_y^*d\alpha_R$ vanishes at the point and is of type $(1,1)$ in the holomorphic Morse chart. The form is therefore Kähler on a smaller chart. These are the compact exact Lefschetz conditions of \cite[Definitions~2.12--2.17]{McL} at a Morse parameter when each critical fibre contains a single critical point. If several critical points share a value the construction retains all their individual Morse germs in the same fibre.
\end{proof}

\section{The ends of the thimbles}\label{app:halfplane}
For the morphism calculation of
Proposition~\ref{prop:diskhoms} we need all the outgoing ends
in a single product with a half-plane. The obstruction to a
product around the whole base circle is monodromy. We concentrate
it in the short arc between the marked page and the first end.
Before choosing the disks we also need compatible Morse charts.
We use the conventions for the total primitive in
Proposition~\ref{prop:compactpair}.

\begin{lemma}\label{lem:charts}
One may arrange, equivariantly, that the projection has standard
quadratic charts with standard total symplectic form near the Morse
points, and product primitive $\lambda_F+(1+\kappa b)\alpha_0$
at the fibre boundary. Here $b$ is a radial cutoff, zero near all
critical values and one near the outer circle. The restricted
primitive on $F_0$ is unchanged.
\end{lemma}

\begin{proof}
Average a local holomorphic chart, composed in each summand with the inverse tangent action, to linearize the stabilizer. The quadratic jet is a nondegenerate invariant complex quadratic form. In an invariant Hermitian metric the associated antilinear operator is complex conjugation times a positive diagonal matrix in a unitary Takagi basis. Its antiunitary polar factor is therefore a real structure. On the fixed real subspace the quadratic form is positive definite. Real orthonormal coordinates for that form give $q=\sum z_i^2$ with real orthogonal stabilizer action. To remove the terms $h$ of order at least three, solve $d(q+th)(v_t)=-h$. The gradient entries of $q+th$ are coordinates near zero, uniformly for $0\le t\le1$. In them $h$ is a sum of the entries times functions of order at least two, by integration along radii. Average the resulting holomorphic field and integrate on a smaller ball.

After subtracting the constant, linear and pluriharmonic quadratic terms from the Taylor polynomial, an invariant potential $P$ for the local Kähler form has positive Hermitian quadratic term. Let $P_0$ give the standard form, proportional to $|z|^2$. Replace $P$ by $P+t\chi(P_0-P)$ in each of the disjoint charts. Choose the radial cutoff $\chi$ equal to one near zero and zero outside the chart, with $|r\chi'|+|r^2\chi''|$ small by taking a long transition in $\log r$. Since $P_0-P=O(r^2)$ and $d(P_0-P)=O(r)$, the cutoff errors in the Levi form are smaller than the uniform positive lower bound of the convex combination. This gives a deformation through invariant primitives by adding $d^c(t\chi(P_0-P))$ to the fibrewise construction before the base-area addition.

In the added base term use $\kappa b(|w|)\alpha_0$ with $b$ nondecreasing, zero on a disk containing the Morse charts and one on an outer annulus. This changes the primitive through nonnegative additions of base area, preserves the outward estimates and makes the \emph{total} form standard at each centre.

On the product horizontal collar, $\alpha_R-\alpha_0=df$ with $f(R)=0$. Subtract $d(\nu f(\pi))$ using a fibre cutoff $\nu$ equal to one near the face and supported so far out that all the vanishing paths lift inside the unmodified part. This is possible by compactness of the disk traces for the finitely many chosen paths, or by the product connection in this collar. There the resulting product primitive is $\lambda_F+(1+\kappa b)\alpha_0$. The marked fibre retains its restricted primitive, and the compact vertical-face errors are bounded before increasing $\kappa$.

In the separated fibration of Lemma~\ref{lem:samedisks} we now subtract $(\pi')^*((1+\kappa b)\alpha_0)$ to obtain the fibrewise primitive. This gives $\lambda_F$ on the horizontal collar. Near each Morse centre $b=0$ and the subtracted area is of type $(1,1)$ and vanishes at the centre, so the fibrewise form is Kähler on a smaller chart. On all radial ends $b=1$. The radial change of base coordinate $w\mapsto\sqrt{1+\kappa b(|w|)}\,w$ makes the exterior base primitive standard. We keep the old coordinate through the annular interpolation below.
\end{proof}

\begin{lemma}\label{lem:halfplane}
For each separated presentation the completion admits, after
exact identifications and deformation, a Liouville embedding of
$F\times\{\Re w\ge0\}$ with the marked core at the upper imaginary
end. Outside a compact set each thimble is the cylindrical
representative of an exact compact fibre slice times an interior
ray, in terminal-angle order. The identifications preserve the
isomorphism classes of the disks.
\end{lemma}

\begin{proof}
\noindent\emph{The outer annulus.} On a short annulus $R_0\le r\le R$ trivialize in the radial direction by parallel transport for a separated presentation $\pi'$, with total primitive $\Lambda$. This trivialization follows each disk in its radial collar. Set $K=1+\kappa$ and $\Theta=\Lambda-K(\pi')^*\alpha_0$. Let $\zeta(r)$ be smooth and nondecreasing, equal to $r$ near $R_0$ and to $R$ near $R$. Write $j_s$ for the substitution of $\zeta_s(r)=(1-s)r+s\zeta(r)$ for $r$ in this trivialization. On the annulus replace $\Lambda$ by
\[
                         j_s^*\Theta+K(\pi')^*\alpha_0.
\]
The fibre form is constant in these radial coordinates and $d\Theta$ pairs the radial vector with each vertical vector to zero. If $a$ denotes the original horizontal area coefficient relative to $r\,dr\wedge d\theta$, the new coefficient is
\[
              K+\zeta_s'(r)\frac{\zeta_s(r)}{r}
                              \big(a(\zeta_s(r))-K\big).
\]
For the original map $a-K$ is uniformly bounded independently of $K$ because adding base area preserves the connection. Choose the annulus and cutoff first, then $K$ large enough for positivity there. For this fixed $K$, sufficiently small splitting times preserve strict positivity by smooth dependence of radial transport on the compact annulus. There are finitely many refinements. The tangential primitive at $r=R$ and the horizontal product collar stay fixed, including the corner rounding. The radial substitution takes each terminal collar into itself, where the primitive vanishes on the disk. Thus the disks remain Lagrangian with Legendrian ends. Identify the completed collars by boundary point and Liouville time. Exact Moser transport in the compact part then gives an exact isotopy of the disks with fixed cylindrical ends avoiding the stop, hence identical objects up to isomorphism \cite[Remark~2.30]{GPS}.

\smallskip
\noindent\emph{Concentrating the monodromy.}
At $s=1$ continue the primitive as $\beta+p\,d\theta$, $p=Kr^2/2$, where $\beta$ is pulled back from the bundle on the outer circle. Attach the product fibre end as well. On the universal cover of the circle use the kernel of $d\beta$ for angular transport, starting at the reference fibre at $\theta=0$. Thus $d\beta=\omega_F$, and
\[
       \beta=\lambda_F+dG,\qquad
       G(\theta,x)=\int_0^\theta\beta(\partial_\vartheta)(\vartheta,x)\,d\vartheta .
\]
This follows by differentiating along the fibre, using $\beta|_{TF}=\lambda_F$ at $\theta=0$. The integral fixes the constant on every fibre component and is zero on the product fibre end. If $\mathfrak m$ is the monodromy, $k(x)=G(2\pi,x)$ satisfies $\mathfrak m^*\lambda_F-\lambda_F=dk$ and
$G(\theta+2\pi,x)=k(x)+G(\theta,\mathfrak m x)$. To flatten the primitive away from a short angular interval, choose $G_0=\rho(\theta)k(x)$ on one strip, with $\rho$ zero near zero and one near $2\pi$, extending by this same relation. Smoothness at the seam uses constancy of $\rho$ near both ends. Then $D=G_0-G$ descends to the circle bundle and has compact fibre support.

Change the primitive by $d(\chi_P(p)D)$, with $\chi_P$ zero up to a large $P$ and one beyond $2P$. The two-form is fixed. The tails of the geometric disks are products $V_i\times\{\theta_i\}\times[P,\infty)$ with $V_i$ compact exact vanishing spheres. To keep a disk cylindrical through the change, subtract the differential of an extension of the \emph{function} $\chi_P(p)D(\theta_i,x)$ on its tail, cut off in the fibre and in angle away from the marked ray. This preserves the primitive on the disk, also on the transition in $p$. For a zero-dimensional vanishing sphere the two restriction constants may differ. Outward Liouville flow identifies the resulting cylindrical representative with the usual cylindrization for the new uncorrected primitive \cite[\S7.2, (7.7)--(7.9)]{GPS}.

To check the stop under this identification, write the primitive as $p\,d\theta+\lambda_F+dg$ in angular transport coordinates. Its Liouville field satisfies $\dot p=p+\partial_\theta g$ and $\dot\theta=-\partial_p g$. All angular derivatives of the corrections are bounded on a fundamental strip. Take $P$ large so $\dot p\ge p/2$ in the region of change. Before it, outwardness at the original base boundary persists because $\partial_\theta G$ is independent of $p$. The fibre end is a product. These estimates give complete outward flows from a common compact carrier, whose conjugacy identifies the primitives strictly. On the reference ray $G(0,x)=G_0(0,x)=0$, all disk cutoffs vanish, $\dot\theta=0$, and the vertical field is exactly $Z_F$. Its core is invariant in both directions. The stop is therefore the same core of $F_0$. Applying the same conjugacy throughout the interpolation transports the cylindrical disks by an exact cylindrical isotopy. The calculation below can be made in the resulting flat model.

\medskip
\noindent\emph{A half-plane containing the outgoing paths.}
Write $0<\theta_1<\cdots<\theta_{|S|}$ for the small terminal angles. Choose $0<a<\theta_1$ and put the transition of $\rho$ strictly inside $(0,a)$. In the angular trivialization based backwards at $2\pi$, the primitive at large base radius is exactly $\lambda_F+p\,d\theta$ on a neighbourhood of $[a,2\pi]$. Indeed the fibre primitive after the transition on the original strip is $\mathfrak m^*\lambda_F$. The backwards trivialization removes this pullback and crosses the seam where the new potential is zero. It is important to put the positive-real stop at the \emph{upper} end of the right half-plane in \cite[\S8.6]{GPS}.

Let $f$ be an increasing circle diffeomorphism carrying $[-\pi/2,\pi/2]$ to $[a,2\pi]$ in this lift. The map $(p,\theta)\mapsto(p/f'(\theta),f(\theta))$ preserves $p\,d\theta$ and takes rays to rays. To place also the finite part of the half-plane in the exterior chart, first apply a compactly supported Hamiltonian translation. In Cartesian coordinates take $Cy\,\chi(y/T)\psi(x/T)$ with the sign translating by $+C$ along the real axis, with both cutoffs one on $[-1,1]$ and zero outside $[-2,2]$. Choose $C$ large compared with the inner radius of the chart times $\sqrt{\max f'}$. The time-one displacement is bounded by a constant times $C$, independently of $T$. For $T$ sufficiently large the half-disk of radius $T/2$ is translated by $+C$. Points outside it stay at large radius and change angle by $O(C/T)$, within the available angular margin. Composing with the polar map gives a proper embedding $j$ of the closed right half-plane into the chart. Its upper boundary end maps to the marked ray and all the thimble tails lie on the images of interior rays. The primitive difference is $j^*\alpha_0-\alpha_0=dh$ for a compactly supported function $h$, by compact Hamiltonian isotopy.

On a noncompact fibre a correction compactly supported in the base alone would not give the required Liouville embedding at total-space infinity. Extend $h\circ j^{-1}$ from the closed image to a smooth compactly supported function $h'$ of the target base, using a collar of its boundary. In the product fibre end subtract $d(\nu h'(\pi'))$, where $\nu$ is zero on a large compact fibre set and one past a larger level. The resulting difference on the product half-plane chart is the differential of $(1-\nu)h$, compactly supported in the total space. In fibre-end coordinates $I\alpha_F$ the added fibre covector is a multiple of $dI$, so evaluating the Liouville equation on the fibre Reeb field still gives $\dot I=I$. The change vanishes near a compact carrier with base radius above the support of $h'$ and fibre radius below the support of $\nu$. Fibre radial growth and the unchanged base growth beyond that support identify completions by their outward flows. The fibre cutoff can be placed beyond all the disks over the compact base support. Around their tails and the marked core the previous primitives and cylindrical identifications persist. For a finite fibre the product correction already has compact support.
\end{proof}

\section{A Weinstein structure for the prescribed disks}\label{app:handles}

In Theorem~\ref{thm:diskgeneration} we need a handle
decomposition with prescribed cocores. We also need to locate a
linking disk at the page before attaching any critical handle.
The first requirement determines the primitive along the
thimbles. The second requires a product over a strip reaching
from the inner disk to the marked page.

\begin{lemma}\label{lem:handlemodel}
After separation as in Lemma~\ref{lem:samedisks}, the completed
pair and its disks admit the following presentation, up to
deformation and exact identification. The paths are radial from
$c_i=e^{i\theta_i}$ to infinity. For large $K$ the primitive is
$\vartheta+K\pi^*\alpha_0$, with $\vartheta|_{TD_i}=0$ and with
$\vartheta$ standard near every Morse point. Over a disk about
zero and a strip around the marked ray it is a product with a
Weinstein fibre. A sublevel in this product completes to
$F\times\C$. Above it the only critical points are the Morse
centres, all of index $n$ and value one. On each outgoing disk
$|\pi|^2$ increases strictly along the Liouville field away
from the centre.
\end{lemma}

\begin{proof}
We use the completed fibration of Appendix~\ref{app:halfplane}
with the cylindrical representatives of its disks. We need the
flat angular chart near the marked ray, before embedding the
half-plane. A symplectic connection on the regular region can
have curvature. To make a product we pull back by a contraction
in the base, adding enough base area to allow the contraction
to drop rank.

\medskip
\noindent\emph{Making the product.}
Enclose each path in a thin closed region formed by a disk about its starting point and a strip along the path widening to a small angular sector on its radial end. Take the regions disjoint from one another and from the marked direction at infinity. In a large base disk $B_R$ remove the interiors of these regions. The remainder $M$ is a disk with corners disjoint from every path. Enlarge it slightly across its edges and beyond the outer circle, and smooth to obtain an open disk $V$ avoiding all the paths. Contract $V$ to $q_0=R$ on the marked ray by a smooth contraction $h_t$ fixing $q_0$. For a cutoff $\chi$ supported in $V$ and equal to one on a neighbourhood of $M$, put $k_s(w)=h_{s\chi(w)}(w)$, extended by the identity. Thus $k_s$ changes points only through regular values, fixes the paths with their neighbourhoods, and $k_1=q_0$ near $M$.

Let $\Lambda$ be the flat-end primitive, adapted to the individual disks, and $\Theta=\Lambda-\pi^*\alpha_0$, using the base coordinate in which the plane primitive is standard. On the product fibre end and in the product chart at $q_0$ we have $\Theta=\lambda_F$. Choose a nonnegative plane area form $\omega_b$ allowing zeros, zero on disks about the critical values and standard outside slightly larger disks disjoint from $\overline V$. Choose a primitive $\beta$ vanishing on the smaller disks and equal to $\alpha_0+c\,d\theta$ near infinity. Indeed the constant $2\pi c$ is the integral of $\omega_b-d\alpha_0$. After removing this period the remaining difference on the end is exact, as are the restrictions on the inner disks. Cutoffs of these exact corrections give the required primitive. At large $R$ its angular coefficient is positive.

On the pullback
\[
 E_s=\{(w,x):w\in B_R,\ \pi(x)=k_s(w)\},\qquad \pi_s(w,x)=w,
\]
take the primitive $\operatorname{pr}_E^*\Theta+\pi_s^*(\alpha_0+A\beta)$ and truncate in the product fibre end. Since $\pi$ is a submersion where $k_s$ changes and $k_s$
is the identity near each critical point, the pullback remains
smooth even at $s=1$. Horizontal lifting along $s\mapsto k_s(w)$ identifies the truncated family, by the identity near the paths and in product coordinates near the page. A small neighbourhood of $q_0$ stays in its product chart for all $s$ by compactness.

The new horizontal lift of $v$ is $(v,\widetilde{dk_s(v)})$. Its horizontal area form is $d\alpha_0+A\omega_b+k_s^*((d\Theta)_{\rm hor})$. On the changed compact part the last term is bounded independently of $A$ and on the fibre end it vanishes. Thus a single large $A$ gives positive area even when $dk_s$ drops rank. Elsewhere one has added nonnegative base area, leaving the standard critical charts intact. On the horizontal face the fibre field is outward. On the vertical face the primitive on the angular lift has the positive summand $A\beta(\partial_\theta)$ and the remaining terms are uniformly bounded. At $s=0$ first turn on $A\beta$, whose angular contribution at $R$ is nonnegative throughout. The disks stay Lagrangian and conical, since the added base primitive vanishes on the radial tails. The far radial momentum is now $p+A(p+c)$ for $p=|w|^2/2$. This increasing change of radial coordinate preserves the page direction and fibre core.

The interpolation in $k_s$ keeps the disk neighbourhoods, the page germ and the horizontal product collar fixed under these identifications. Relative contact isotopy on the remainder of the compact boundary, followed by compact Moser transport, identifies the completed pairs and their disks. Here the contact conformal factor is absorbed by translation in Liouville time on the collars before applying Moser, and the transports may be fixed on the unchanged neighbourhoods. At the endpoint freeze radial transport on a short outer annulus as in Lemma~\ref{lem:halfplane}, resampling the term from $\Theta$ and retaining $\alpha_0+A\beta$. The horizontal curvature and its resampled error are uniformly bounded there independently of $A$, since base addition preserves the connection. Choose $A$ at the outset to dominate this bound as well. The outer middle and its edge collars are already products, since $k_1$ is constant there on an open neighbourhood. In that part freezing preserves $\lambda_F$ and the product extends over the infinite middle. On each disk the radial substitution and collar identification again preserve the cylindrical representative.

\medskip
\noindent\emph{A Weinstein primitive adapted to the disks.}
Straighten the separated paths to radial rays $r e^{i\theta_i}$, $r\ge1$, moving their caps into $r>3/4$ and keeping their angles at infinity. This uses a compactly supported orientation-preserving base diffeomorphism. Prescribe translations and rotations on path tubes near their starts and the identity near an outer circle. The complementary regions, slit along those tubes, are disks. Their boundary identifications extend over collars and then across the disks. Such a postcomposition preserves fibres and horizontal transport on corresponding paths. Rotations at the centres are absorbed by unitary scalar changes in the quadratic charts. The disk $r\le2/3$ and a corridor about the entire marked ray now have the same product fibre. The projection, again denoted by $\pi$, is $c_i+\sum_jz_j^2$ in a standard chart, with $c_i=e^{i\theta_i}$.

Subtract a base one-form equal to the base part of the total primitive on a slightly smaller product disk and corridor, equal to its base part at infinity, and zero near the centres. These prescriptions agree on overlaps and extend by cutoffs. Write $\vartheta$ for the difference. On a smaller Morse ball a local exact change gives $\vartheta=\lambda_{\rm std}=\sum_j(x_jdy_j-y_jdx_j)/2$. Choose a generic Weinstein fibre primitive $\lambda_F^W=\lambda_F+dg$ with $g$ compactly supported. Indeed the strictly plurisubharmonic fibre exhaustion has no critical points beyond a compact level. Perturb it to Morse on the interior, keeping the regular collar, and pull the new forms back by compactly supported exact Moser transport. The resulting primitive differs by the differential of a compactly supported function. A finite fibre needs no perturbation. Add $d(\chi g)$ using a base cutoff equal to one on $r\le0.55$ and on a smaller marked corridor and supported inside the product. The complete page ribbon follows the change of its restricted primitive, away from the links of the disks at infinity \cite[Example~3.11]{GPS}.

\smallskip
\noindent\emph{Making the field tangent.}
The restriction of $\vartheta$ to each disk is exact since base area restricts to zero and the disk is contractible. It already vanishes near the centre, where the disk is a rotated real plane. Normalize its primitive to zero there and subtract the differential of a tubular extension cut off near the disk. Use disjoint tubes away from the smaller product disk and marked corridor. On a radial tail the fibre slice is compact and the gauge can be chosen independent of $p$, with compact fibre support. This allows both restriction constants on a zero-dimensional slice. We have obtained
\[
  \vartheta|_{TD_i}=0,\qquad \vartheta=\lambda_{\rm std}
                     \quad\text{near each critical point}.
\]
On the smaller product disk and the marked corridor, $\vartheta=\lambda_F^W$. Use $\Lambda_K=\vartheta+K\pi^*\alpha_0$ for large $K$. To deform to it, first add the large base term, then interpolate the subtractions. On regular compact sets the curvature errors and angular covectors are bounded independently of $K$. In the Morse charts the subtracted base form was zero. The connection and fibre forms are preserved.

At large base radius the angular gauges have bounded derivatives with compact fibre support, giving strictly positive radial growth. The product fibre end still has $\dot I=I$ in its symplectization coordinate. These estimates give complete convex enlargements. On the far disk collars the initial and final adapted primitives vanish along disk tangents, as do all base forms along radial tangents. The disks thus persist as exact cylindrical objects during this deformation.

\medskip
\noindent\emph{The critical levels.}
Set $H=|\pi|^2$ and $\iota_{Z_K}d\Lambda_K=\Lambda_K$. On compact regular subsets with $r$ bounded away from zero the projected field tends to $w/2$ by the horizontal two-plane formula. Hence $dH(Z_K)>0$ there for large $K$. The product fibre end gives the same bound for bounded base radii away from zero. At base infinity $\dot p=p+O(1/K)$ in the flat angular charts. Close to a critical point write $w=c+q(z)$ with $q=\sum_j z_j^2$, and put $a=4|z|^2$. On the standard horizontal complex line $d\pi$ is conformal of scale $\sqrt a$. The standard Liouville field is half the radial field on the $z$-coordinates, so its projection is $q$. The new projection is the average of $q$ and $w/2$ with weights $1$ and $Ka$. Thus
\[
                  dH(Z_K)=
           \frac{2\operatorname{Re}(\bar w q)+Ka|w|^2}{1+Ka}.
\]
Here $|q|\le|z|^2$ and $|w|$ is bounded away from zero. For fixed large $K$ the right side is bounded below by a positive multiple of $|z|^2$ in a small ball off its centre. At the centre $Z_K=0$ and $H$ has index $n=\dim_\C X$ by its quadratic part $2\operatorname{Re}(\bar c q)$. After rotation to $c=1$, the linear part of the added primitive is $K\,d\operatorname{Im}q/2$.

To get a proper Weinstein function, choose a nonnegative radial function $h_\infty(I)$ on the product fibre end, zero on a large compact fibre part, nondecreasing and eventually linear and unbounded. Choose the fibre Lyapunov function $h_0\ge0$ for $\lambda_F^W$ to have critical values below $1/100$, to agree with $h_\infty$ far out, and to be uniformly close to it. Indeed one can add $\varepsilon$ times a shifted Morse Lyapunov function to $h_\infty$ on the compact region, extend increasingly along the collar until $h_\infty'>0$, and cut off the summand where this derivative is bounded below. With a radial base cutoff $\rho$ equal to one near zero and zero for $r\ge1/3$, put
\[
                         \Phi=H+h_\infty+\rho(r)(h_0-h_\infty).
\]
This is proper and near zero is a product Weinstein function. On the transition its fibre derivative is a convex combination of nonnegative derivatives, and the cutoff error is dominated by $dH(Z_K)=r^2$ there for small $\varepsilon$. Elsewhere $dh_\infty(Z_K)\ge0$ by the product fibre-end equation. At the centres the preceding quadratic bound gives the gradient-like inequality since both $dH$ and $Z_K$ are $O(|z|)$. The critical points besides the centres are the fibre critical points over zero, all of index at most $n-1$. The centres all have value one, so no trajectory connects two distinct centres.

\smallskip
\noindent\emph{The incoming page.}
The sublevel $\Phi\le1/5$ lies inside $r<0.55$ with primitive $\lambda_F^W+K\alpha_0$. Its completion is the entire stabilization $F\times\C$ because the same product exhaustion extends throughout that product, with no critical values above $1/5$, so backward flow from outside reaches the level. Truncate $F$ above its core and below the start of $h_\infty$. The product of this truncation with $w=\sqrt{1/5}$ is the incoming page ribbon. On the whole marked corridor $Z_K=(Z_F^W,w/2)$, and forward flow preserves the reference direction and identifies the incoming with the original stopped core. Every point in that corridor with nonzero base radius flows outward at its fixed angle. The stable attaching spheres of the critical points miss the corridor.
\end{proof}

\end{document}